\documentclass[pdflatex,sn-mathphys-num]{sn-jnl}

\usepackage{graphicx}%
\usepackage{amsmath,amssymb,amsfonts}%
\usepackage{mathtools}%
\usepackage{mathrsfs}%
\usepackage{bm}%
\usepackage{physics}%
\usepackage[title]{appendix}%
\usepackage{xcolor}%

\theoremstyle{thmstyleone}%
\newtheorem{mainthm}{Theorem}%
\newtheorem{maincor}[mainthm]{Corollary}%
\newtheorem{thm}{Theorem}[section]%
\newtheorem{prop}[thm]{Proposition}%
\newtheorem{lem}[thm]{Lemma}%
\newtheorem{cor}[thm]{Corollary}%

\theoremstyle{thmstylethree}%
\newtheorem{dfn}[thm]{Definition}%

\theoremstyle{thmstyletwo}%
\newtheorem{ex}[thm]{Example}%
\newtheorem{rmk}[thm]{Remark}%

\newcommand{\N}{\mathbb N}
\newcommand{\R}{\mathbb R}
\newcommand{\C}{\mathbb C}
\newcommand{\1}{\bm 1}
\newcommand{\RK}[1]{\lvert #1\rvert_{\mathrm{RK}}}
\newcommand{\RKinf}[2]{(#1\wedge #2)_{\mathrm{RK}}}
\newcommand{\conv}{\operatorname{conv}}
\newcommand{\cone}{\operatorname{cone}}
\newcommand{\vspan}{\operatorname{span}}
\newcommand{\inter}{\operatorname{int}}

\newcommand{\clww}[1]{\overline{#1}^{w*}}

\newcommand{\defby}{\overset{\mathrm{def}}{\iff}}
\newcommand{\Cmin}{C_{\mathrm{min}}}
\newcommand{\Cmax}{C_{\mathrm{max}}}
\newcommand{\Smin}{S_{\mathrm{min}}}
\newcommand{\Smax}{S_{\mathrm{max}}}

\begin{document}

\title[Every pair of non-classical systems is entangleable]{Every pair of non-classical systems is entangleable: Barker's conjecture in infinite dimensions}

\author*[1]{\fnm{Shun} \sur{Umekawa}}\email{umeshun2003@g.ecc.u-tokyo.ac.jp}
\affil*[1]{\orgdiv{Department of Physics}, \orgname{The University of Tokyo}, \orgaddress{5-1-5 Kashiwanoha, Kashiwa, Chiba 277-8574, Japan}}
\author[2]{\fnm{Koki} \sur{Ono}}\email{ono-koki667@g.ecc.u-tokyo.ac.jp}
\affil[2]{\orgdiv{Department of Basic Science}, \orgname{The University of Tokyo}, \orgaddress{3-8-1 Komaba, Meguro-ku, Tokyo 153-8902, Japan}}
\author[3]{\fnm{Junxuan} \sur{Wen}}\email{wen@noneq.t.u-tokyo.ac.jp}
\affil[3]{\orgdiv{Department of Applied Physics}, \orgname{The University of Tokyo}, \orgaddress{7-3-1 Hongo, Bunkyo-ku, Tokyo 113-8656, Japan}}

\abstract{%
Understanding the physical and mathematical origins of entanglement is a fundamental problem in the foundations of quantum theory.
We show that, within the framework of general probabilistic theories, any pair of non-classical systems admits entanglement, even in infinite dimensions.
More precisely, for two Archimedean order unit spaces, the minimal and maximal tensor products coincide if and only if at least one of the two state spaces is a Choquet simplex.
Mathematically, this statement is known as Barker's conjecture, which had previously been settled only in finite dimensions by Aubrun, Lami, Palazuelos and Pl\'avala.
We prove it in full generality.
Moreover, entanglement can always be detected by an entangled effect and an entangled state, both of rank 3.
Taking one of the systems to be a finite-dimensional quantum system, we also show that the minimal and maximal operator system structures (OMIN and OMAX) on an Archimedean order unit space coincide only when its state space is a Choquet simplex, which answers an open question in operator system theory.
The proof rests on two ingredients: the non-additivity of the Riesz--Kantorovich formula when extended to general ordered vector spaces, and the existence of the nonlocal phenomenon of steering in a generalized form that allows post-selection.}

\keywords{Entanglement, General probabilistic theories, Barker's conjecture, Archimedean order unit spaces, Tensor products of cones, Operator systems}

\maketitle

\section{Introduction}\label{sec:intro}

Entanglement is one of the most prominent features distinguishing quantum theory from classical theory~\cite{Horodecki2009}.
From a foundational point of view, it fundamentally overturns our intuitive picture of nature: entanglement leads to violations of Bell inequalities, through which local realism has been refuted experimentally~\cite{Bell1964,Aspect1982,Brunner2014}.
From the perspective of quantum information science, entanglement is a resource for information processing.
Protocols such as quantum teleportation~\cite{Bennett1993} and quantum key distribution~\cite{Ekert1991} consume entanglement to accomplish tasks that are classically impossible~\cite{Horodecki2009}.
Entanglement thus plays a central role in both the foundations and the applications of quantum theory, and identifying the structure from which it arises is a fundamental problem in the foundations of physics.

To understand the nature of entanglement, it is essential to study it independently of the specific structure of quantum theory.
A suitable framework is provided by general probabilistic theories (GPTs)~\cite{Ludwig1964,Davies1970,Gudder1973,Plavala2023}.
GPTs rest only on minimal operational requirements and include all physical theories that make probabilistic predictions of measurement outcomes, such as classical and quantum theory.
An analysis within the framework of GPTs is therefore independent of the mathematical details of any particular theory and can isolate the structure responsible for a given physical phenomenon.
Indeed, several features considered typical of quantum theory have turned out to originate not from quantumness but from non-classicality.
For example, the impossibility of universal broadcasting~\cite{Barnum2007,Kuramochi2020b} and the existence of incompatible measurements~\cite{Plavala2016,Kuramochi2020a} are common to all non-classical systems.

The same is true of entanglement in finite dimensions: every locally tomographic composite of two systems admits entanglement if and only if both systems are non-classical~\cite{Aubrun2021,Aubrun2022}.
However, while the no-broadcasting theorem and the existence of incompatible measurements have been extended to infinite-dimensional systems by Kuramochi~\cite{Kuramochi2020b,Kuramochi2020a}, the universality of entangleability for non-classical systems is known only in finite dimensions.
Importantly, this restriction matters when GPTs are used to describe physical systems.
The most promising area in which a theory beyond quantum theory may be needed is quantum gravity, which has also been studied within GPTs~\cite{Muller2012,Galley2022}; since the gravitational field has infinitely many degrees of freedom, phenomena beyond quantum theory are expected to appear especially in infinite-dimensional systems.
Moreover, entanglement is precisely the phenomenon used to probe the nature of gravity: the generation of entanglement through gravity has been proposed as a witness of the non-classicality of the gravitational field~\cite{Bose2017,Marletto2017,Galley2022}.
It is therefore indispensable to deal with infinite-dimensional systems in order to determine whether entanglement is a universal consequence of non-classicality.

Mathematically, the entangleability of GPT systems is formulated as follows.
A GPT system is specified either by an Archimedean order unit (AOU) space describing the system's effects or by a compact convex subset of a locally convex space describing the system's states.
Here an AOU space is a triple consisting of a real vector space \(A\), a positive cone \(A_+\subseteq A\) and an order unit \(\1\in A_+\), subject to certain axioms.
The state space of an AOU space is a compact convex set, and conversely, the continuous affine functions on a compact convex set form an AOU space.
By Kadison's representation theorem~\cite{Kadison1951}, this correspondence is one-to-one between compact convex sets and complete AOU spaces, so the two descriptions are equivalent.
For example, a classical system (in the broad sense) is one whose state space is a Choquet simplex, and a quantum system is one whose effect space is the self-adjoint part of a unital C\(^*\)-algebra.
The state space of a composite of two GPT systems is not uniquely determined; it lies between the minimal tensor product, the closed convex hull of the product states, and the maximal tensor product, which consists of all normalized functionals that are positive on product effects.
A state in the maximal but not in the minimal tensor product is called entangled, and two systems are called entangleable if the two tensor products differ.
In terms of effects, this means that the cone generated by products of positive elements (after Archimedeanization) differs from the cone of all elements that are positive on product states.

The same problem has also been studied in convex analysis with purely mathematical motivations.
Namioka and Phelps formulated it and showed that the two tensor products coincide if at least one of the state spaces is a Choquet simplex, and that they differ if one of them is a square and the other is not a Choquet simplex~\cite{Namioka1969}.
Barker later posed, as a major open problem in the theory of cones, the question of characterizing when the minimal and maximal tensor products of cones coincide~\cite{Barker1976,Barker1981}.
Although Barker's original work concerned finite-dimensional cones, the problem, including the infinite-dimensional case, is now known as Barker's conjecture~\cite{Musat2025}.
This conjecture asserts that the two tensor products coincide only in the case covered by Namioka and Phelps, namely when at least one of the state spaces is a Choquet simplex.
The conjecture remained open for a long time.
Special cases were settled first, such as a finite-dimensional cone paired with its dual~\cite{Barker1975}, pairs of three-dimensional cones~\cite{Aubrun2019}, pairs of polyhedral cones~\cite{Aubrun2019}, the case where one of the systems is a quantum system of sufficiently large dimension relative to that of the other system~\cite{Passer2018,Aubrun2019}, and certain pairs in which one of the cones is strictly convex or smooth~\cite{VanDobbenDeBruyn2020}.
Barker's original conjecture for finite-dimensional cones was finally settled by Aubrun, Lami, Palazuelos and Pl\'avala~\cite{Aubrun2021}.
Their proof is specific to finite dimensions, and they remark that infinite-dimensional cones would require a different approach~\cite{Aubrun2021}.
In infinite dimensions, Musat and R\o rdam recently proved the conjecture for the case in which both systems are quantum systems described by unital C\(^*\)-algebras: the minimal and maximal tensor products coincide only if at least one of the C\(^*\)-algebras is commutative~\cite{Musat2025}.
Barker's conjecture for general, infinite-dimensional compact convex sets, however, has remained open.

The case in which one of the two systems is quantum also arises in the theory of operator systems.
An operator system is a self-adjoint unital subspace of a C\(^*\)-algebra~\cite{Arveson1969}, and Choi and Effros showed that an operator system is equivalently described by an AOU space \(A\) together with a sequence of cones \(C_n\) in \(M_n(A_{\C})\), \(n\in\N\), satisfying certain axioms~\cite{Choi1977}, where \(A_{\C}\) denotes the complexification of \(A\).
An AOU space always admits an operator system structure, but not a unique one in general, and Paulsen, Todorov and Tomforde showed that there are a minimal such structure \(\mathrm{OMIN}(A)\) and a maximal one \(\mathrm{OMAX}(A)\)~\cite{Paulsen2011}.
If the state space \(S(A)\) is a Choquet simplex, the operator system structure on \(A\) is unique~\cite{Davidson2024}.
The converse is known in finite dimensions~\cite{Passer2018,Aubrun2021}, while in infinite dimensions it is stated to be an open problem in the survey by Davidson and Kennedy~\cite{Davidson2024}.
Since the \(n\)-th level cones of \(\mathrm{OMIN}(A)\) and \(\mathrm{OMAX}(A)\) can be regarded as the positive cones of the minimal and maximal tensor products of \(A\) with the \(n\)-level quantum system \(M_n(\C)_h\), the space of \(n\times n\) Hermitian matrices, this problem is precisely Barker's conjecture with one quantum factor; physically, it asks whether every non-classical GPT system can be entangled with a finite-dimensional quantum system.

In this paper we prove Barker's conjecture for general AOU spaces, including the infinite-dimensional case.

\begin{mainthm}[Barker's conjecture; Theorem~\ref{thm:Barker}]\label{thm:main-Barker}
    Two AOU spaces \(A\) and \(B\) are entangleable if and only if neither of the state spaces \(S(A)\) and \(S(B)\) is a Choquet simplex.
\end{mainthm}

Physically, this means that every locally tomographic composite of two non-classical GPT systems contains an entangled state or an entangled effect.
Thus, like the impossibility of universal broadcasting and the existence of incompatible measurements, entangleability is shared by all non-classical systems, including infinite-dimensional ones.
Moreover, entanglement can always be detected by an entangled effect of rank \(3\) together with an entangled state of rank \(3\) (Theorem~\ref{thm:rank-three}), whereas it is never detected by effects or states of rank at most \(2\) (Proposition~\ref{prop:rank-two-decomposition}).
This means that entanglement between non-classical systems already appears in an essentially three-dimensional part no matter how large the systems are.
Taking one of the systems to be the qubit \(M_2(\C)_h\), we also settle the OMIN--OMAX problem in infinite dimensions.

\begin{maincor}[Corollary~\ref{cor:omin-omax}]\label{cor:main-omin-omax}
    For an AOU space \(A\), the following are equivalent.
    \begin{enumerate}
        \item[(i)] The state space \(S(A)\) is a Choquet simplex.
        \item[(ii)] \(\mathrm{OMIN}(A)=\mathrm{OMAX}(A)\).
        \item[(iii)] For some \(n\geq2\), the \(n\)-th level cones of \(\mathrm{OMIN}(A)\) and \(\mathrm{OMAX}(A)\) coincide.
    \end{enumerate}
\end{maincor}

In particular, if \(S(A)\) is not a simplex, entanglement already appears at the second level, that is, in the composite with a qubit.

We now outline the proof of Theorem~\ref{thm:main-Barker}.
The ``only if'' part is due to Namioka and Phelps~\cite{Namioka1969}, so it suffices to prove the ``if'' part, that is, that any two non-classical systems are entangleable.
The finite-dimensional proof~\cite{Aubrun2021} does not extend to our setting.
It shows that every non-classical cone admits a three-dimensional configuration, called a \emph{kite--square sandwiching}, from which an entangled element is obtained by an explicit computation.
The existence of this configuration is derived from the facial structure of a finite-dimensional convex body, using interior points, dimensions of faces and a degree argument on the sphere, none of which is available for a compact convex set in infinite dimensions.

We therefore take a different approach.
Our proof rests on two ingredients.
First, we introduce the Riesz--Kantorovich (RK) modulus of a linear functional \(\ell\) on an ordered vector space \((V,V_+)\), defined by
\[
    \RK{\ell}(v)=\sup_{-v\leq v'\leq v}\ell(v')\qquad(v\in V_+).
\]
The name comes from the Riesz--Kantorovich formula~\cite{Riesz1940,Kantorovich1940}, which says that this is the modulus \(|\ell|\) of \(\ell\) if \(V\) is a vector lattice.
Its extension to ordered vector spaces that are not lattices has also been studied in general equilibrium theory in mathematical economics~\cite{Aliprantis2000,Aliprantis2007}.
In general, \(\RK{\ell}\) is concave but not additive.
If \(V\) is an AOU space, \(\RK{\ell}\) is additive on the interior \(\inter V_+\) for every \(\ell\in V^*\) if and only if the system is classical (Proposition~\ref{prop:additivity}), and non-classicality manifests itself as curvature of \(\RK{\ell}\) (Lemma~\ref{lem:Delta}).

The second ingredient is a generalization of steering.
When two parties share a state, each choice of measurement by one party determines a family of conditional states of the other system.
Steering is the phenomenon in which the families for different choices of measurement cannot be explained by a common local hidden state model~\cite{Wiseman2007,Uola2020}.
This phenomenon requires entanglement and has also been studied in GPTs~\cite{Barnum2013,Stevens2014,Jencova2018}.
In this paper we consider steering under post-selection by an effect \(b\) of one of the systems, which we call generalized steering (Definition~\ref{def:steering}).
The absence of generalized steering means that, for any two positive decompositions of \(b\), the corresponding two families of conditional states admit a common hidden-variable decomposition.

The proof is by contradiction.
We first show that if entanglement is never detected by an effect and a state of rank \(3\), then no state of rank \(3\) causes generalized steering (Proposition~\ref{lem:compatibility}).
This is the only form in which the assumption enters the rest of the argument.
In the absence of generalized steering, the non-classicality of one system forces the RK moduli of the other system to be Fr\'echet differentiable and bounds their curvature from above (Propositions~\ref{lem:differentiability} and~\ref{prop:exponential-convexity}).
Combining these bounds with the non-classicality of each system itself, we can choose sequences of positive functionals \(\rho_n^A,\sigma_n^A\in A^*_+\), \(\rho_n^B,\sigma_n^B\in B^*_+\) and functionals \(\delta_n^A\in A^*\), \(\delta_n^B\in B^*\) such that, for sufficiently large \(n\), the state
\[
    \rho_n^A\otimes\rho_n^B+\sigma_n^A\otimes\sigma_n^B+\tfrac12\delta_n^A\otimes\delta_n^B
\]
of rank \(3\) causes generalized steering, which is a contradiction (Section~\ref{subsec:proof-main}).

The paper is organized as follows.
Section~\ref{sec:AOU} reviews AOU spaces and the definition of classical systems, and Section~\ref{sec:entanglement} introduces composite systems and entangleability and states the main theorem.
Section~\ref{sec:RK} introduces the RK modulus.
Section~\ref{sec:proof} proves the main theorem; an outline of the proof is given in Section~\ref{subsec:sketch}.
Section~\ref{sec:omin-omax} applies the result to the OMIN--OMAX problem, and Section~\ref{sec:conclusion} contains concluding remarks.

\section{AOU spaces}\label{sec:AOU}
In this section we recall the framework used throughout the paper.
In a GPT, a physical system is specified by its states and its effects~\cite{Plavala2023}.
A state \(\rho\) describes how the system is prepared, and an effect \(e\) represents an outcome of a measurement: when the measurement is performed on the system, this outcome occurs with probability \(e(\rho)\in[0,1]\).
If the system is prepared in a state \(\rho_1\) with probability \(p\) and in a state \(\rho_2\) with probability \(1-p\), its state is the convex combination \(p\rho_1+(1-p)\rho_2\), and the outcome occurs with probability \(e(p\rho_1+(1-p)\rho_2)=p\,e(\rho_1)+(1-p)\,e(\rho_2)\).
Thus the states form a convex set, and effects are affine functions on it.
The effects span a real vector space of affine functions, ordered pointwise, and the unit effect \(\1\), which takes the value \(1\) on every state, is an order unit of this space.
Accordingly, we describe a GPT system by an Archimedean order unit (AOU) space~\cite{Kuramochi2020a,Kuramochi2020b}, and its states by the positive linear functionals that take the value \(1\) at \(\1\).
Most of the material is standard, and we refer to~\cite{Alfsen1971} for details.

\begin{dfn}[Archimedean order unit space]
    Let \(V\neq \{0\}\) be a real vector space and \(V_+\subset V\) a subset satisfying
    \begin{equation}
        \begin{aligned}
            V_+ + V_+\subseteq V_+,
            \qquad \R_+V_+\subseteq V_+,
            \qquad V_+\cap (-V_+)=\{0\}.
        \end{aligned}
    \end{equation}
    The pair \((V,V_+)\) is called an ordered vector space, with the order defined by \(x\leq y \defby y-x\in V_+\).
    If, moreover, \(\1\in V_+\) satisfies, for every \(v\in V\),
    \begin{align}
        \exists r\in\R_+ \quad &\mathrm{s.t.} \quad -r\1\leq v \leq r\1,\\
        \forall \varepsilon>0,\; v\leq \varepsilon\1 &\implies v\leq 0,
    \end{align}
    then \((V,V_+,\1)\) is called an Archimedean order unit (AOU) space, and the order unit norm on \(V\) is defined by
    \begin{equation}
        \norm{v}\coloneqq \inf\{r>0 \mid -r\1\leq v \leq r\1\}.
    \end{equation}
    An AOU space complete with respect to this norm is called an order unit Banach (OUB) space.
\end{dfn}
The completion of an AOU space with respect to the order unit norm is an OUB space, whose positive cone is the closure of the original positive cone.
The state space of a GPT system is defined as follows.
\begin{dfn}[State space]
    For an AOU space \(\mathcal V\coloneqq(V,V_+,\1)\) we set
    \begin{align}
        V^*_+&\coloneqq \{\rho\in V^* \mid \rho(V_+)\subseteq\R_+\},\\
        S(\mathcal V)&\coloneqq \{\rho\in V^*_+ \mid \rho(\1)=1\},
    \end{align}
    where \(V^*\) is the continuous dual of \(V\) with respect to the order unit norm.
    Then \((V^*,V^*_+)\) is an ordered vector space, whose order we also denote by \(\le\), and the state space \(S(\mathcal V)\) is a weak\(^*\) compact convex set.
\end{dfn}
Elements of \([0,\1]\) are called effects and elements of \(S(\mathcal V)\) states.
For an effect \(e\) and a state \(\rho\), the number \(\rho(e)\) is the probability of the outcome \(e\) in the state \(\rho\).
Elements of \(V_+\) and \(V^*_+\) are called unnormalized effects and unnormalized states, respectively, since \(v/\norm{v}\) is an effect and \(\rho/\norm{\rho}=\rho/\rho(\1)\) is a state for nonzero \(v\in V_+\) and \(\rho\in V^*_+\).
In what follows we omit ``unnormalized'' and simply speak of effects and states.

In the GPT literature a system is often specified instead by its state space, a compact convex set, with effects given by affine functions on it.
Kadison's representation theorem shows that the two descriptions are equivalent.
For a nonempty compact convex subset \(S\) of a locally convex Hausdorff space, let \(A(S)\) be the space of real-valued continuous affine functions on \(S\), and set
\begin{equation}
 A_+(S)\coloneqq\{f\in A(S)\mid f(S)\subseteq\R_+\},\qquad \1_S:\rho\mapsto 1.
\end{equation}
Then \(\mathcal{A}(S)\coloneqq (A(S),A_+(S),\1_S)\) is an OUB space.
\begin{prop}[Kadison's representation theorem~\cite{Kadison1951}]\label{prop:Kadison}
    Let \(S\) be a compact convex set and \(\mathcal V\) an AOU space. Then
    \begin{equation}
        S(\mathcal{A}(S))\simeq S, \qquad \mathcal{A}(S(\mathcal V))\simeq \overline{\mathcal V},
    \end{equation}
    where the former is an affine homeomorphism, the latter is a unital order isomorphism, and \(\overline{\mathcal V}\) is the completion of \(\mathcal V\).
    Hence compact convex sets and OUB spaces are in one-to-one correspondence.
    Moreover, \(S(\mathcal V)\simeq S(\overline{\mathcal V})\).
\end{prop}

In classical probability theory, every state has a unique decomposition into pure states; quantum state spaces do not have this property.
This property is formalized by the notion of a Choquet simplex, a compact convex set \(S\) in which every point is the barycenter of a unique maximal probability measure, which is equivalent to the dual space \(A(S)^*\) being a lattice~\cite{Alfsen1971}.
Maximal measures generalize probability measures concentrated on the pure states, and coincide with them when \(S\) is metrizable.
\begin{dfn}[Classical system]\label{def:classical}
    An AOU space \(\mathcal V=(V,V_+,\1)\) is called classical if \(S(\mathcal V)\) is a Choquet simplex.
\end{dfn}
By Proposition~\ref{prop:Kadison}, \(\mathcal A(S(\mathcal V))\) is the completion of \(\mathcal V\), so its dual space is \(V^*\). Hence \(\mathcal V\) is classical if and only if \((V^*,\leq)\) is a lattice.
Since \(\rho\vee\sigma=\sigma+0\vee(\rho-\sigma)\) whenever the right-hand side exists, \((V^*,\leq)\) fails to be a lattice if and only if there is \(\delta\in V^*\) such that \(0\) and \(\delta\) have no least upper bound.
This is the only consequence of non-classicality that we use, in Lemmas~\ref{lem:Delta} and~\ref{cor:negative-second-derivative}.

\begin{rmk}\label{rmk:bauer}
    A Bauer simplex is a Choquet simplex whose set of extreme points is closed; a state space is a Bauer simplex if and only if the completion of the AOU space is \(C(K,\R)\) for a compact Hausdorff space \(K\)~\cite{Alfsen1971}.
    A stronger notion of classicality requires the state space to be a Bauer simplex, so that the system is described by continuous functions on a compact space, as in classical probability theory.
    Since every Bauer simplex is a Choquet simplex, Definition~\ref{def:classical} is the weaker notion of classicality.
    The two notions are distinguished by operational properties: every pair of two-outcome measurements is compatible if and only if the state space is a Choquet simplex~\cite{Plavala2016,Kuramochi2020a}, whereas universal broadcasting of states is possible if and only if the state space is a Bauer simplex~\cite{Barnum2007,Kuramochi2020b}.
    This choice is essential for Theorem~\ref{thm:Barker}: a system whose state space is a Choquet simplex but not a Bauer simplex is non-classical in the stronger sense, yet it is not entangleable with any system~\cite{Namioka1969}.
\end{rmk}

\begin{ex}\label{ex:systems}
    (a) For a unital C\(^*\)-algebra \(\mathfrak A\), we write \(\mathfrak A_h\) for its self-adjoint part and \(\mathfrak A_+\) for its cone of positive elements; in particular, \(M_n(\C)_h\) is the real vector space of complex Hermitian \(n\times n\) matrices and \(M_n(\C)_+\) is the cone of positive semidefinite matrices.
    The triple \((\mathfrak A_h,\mathfrak A_+,\1)\) is an OUB space, whose state space is the usual state space of \(\mathfrak A\).
    It is a Choquet simplex if and only if \(\mathfrak A\) is commutative.
    In the commutative case \(\mathfrak A=C(K)\) with \(K\) compact Hausdorff, the state space is the set of Radon probability measures on \(K\), and \(C(K,\R)\) is the prototypical classical system.
    In the non-commutative case, e.g.\ the qubit \(M_2(\C)_h\), whose state space is the Bloch ball, the system is non-classical.
    (b) If \(S\subset\R^2\) is a square, \(\mathcal A(S)\) is the system known as the gbit or squit~\cite{Barrett2007}; it is non-classical since a square is not a simplex.
    Namioka and Phelps showed that the square is entangleable with every non-classical system~\cite{Namioka1969}.
\end{ex}

Finally, we show that every nonzero state \(\delta\) determines an AOU space inside \(V^*\) with \(\delta\) as its order unit.
In Section~\ref{subsec:exp-curves} we apply the results of Section~\ref{sec:RK} to this AOU space.
\begin{lem}\label{lem:principal-ideal}
    Let \(\mathcal V=(V,V_+,\1)\) be an AOU space and
    \(\delta\in V^*_+\setminus\{0\}\). Set
    \begin{equation}
        I^\delta\coloneqq\bigcup_{r\geq0}[-r\delta,r\delta],
        \qquad
        I^\delta_+\coloneqq I^\delta\cap V^*_+.
    \end{equation}
    Then \((I^\delta,I^\delta_+,\delta)\) is an AOU space, and its order unit norm \(\norm{\cdot}_{\delta}\) satisfies
    \begin{equation}
        \norm{\rho}_{V^*}
        \leq\delta(\1)\norm{\rho}_\delta
        \qquad(\rho\in I^\delta).
    \end{equation}
    Moreover, \(I^\delta\) is an order ideal: if \(\rho\in I^\delta_+\), \(\sigma\in V^*_+\) and \(\sigma\leq\rho\), then \(\sigma\in I^\delta_+\).
    Finally, if \(\delta'\in\inter I^{\delta}_+\), then \(I^{\delta'}=I^{\delta}\).
\end{lem}

\begin{proof}
    Clearly \(I^\delta\) is a linear subspace, every \(\rho\in[-r\delta,r\delta]\) is the difference \((\rho+r\delta)-r\delta\) of two elements of \(I^\delta_+\), and \(\delta\) is an order unit of \(I^\delta\).
    If \(\rho\in I^\delta\) and \(\rho\leq\varepsilon\delta\) for all \(\varepsilon>0\), then \(\rho(v)\leq\varepsilon\delta(v)\) for \(v\in V_+\), so \(\rho\leq0\); hence \(\delta\) is Archimedean.
    If \(\rho\in[-r\delta,r\delta]\), the decomposition \(\rho=\frac12(r\delta+\rho)-\frac12(r\delta-\rho)\) into positive functionals gives \(\norm{\rho}_{V^*}\leq r\delta(\1)\), and taking the infimum over \(r\) gives the norm estimate.
    If \(0\leq\sigma\leq\rho\leq r\delta\), then \(\sigma\in[-r\delta,r\delta]\), which is the ideal property.
    Finally, if \(\delta'\in\inter I^\delta_+\), then \(\delta'-r^{-1}\delta\in I^\delta_+\) and \(\delta'\leq r\delta\) for large \(r\), that is, \(r^{-1}\delta\leq\delta'\leq r\delta\); hence \([-s\delta',s\delta']\subseteq[-sr\delta,sr\delta]\) and \([-s\delta,s\delta]\subseteq[-sr\delta',sr\delta']\) for all \(s\geq0\), and \(I^{\delta'}=I^\delta\).
\end{proof}

\section{Entanglement}\label{sec:entanglement}
In this section we introduce composite systems and state the main theorem.
We assume local tomography, that is, the observables of a composite of \(\mathcal A\) and \(\mathcal B\) form the algebraic tensor product \(A\otimes_{\mathrm{alg}}B\), and the unit is \(\1_A\otimes\1_B\).
Physically, this means that states of the composite are distinguished by the joint statistics of product effects \(a\otimes b\).
Local tomography fixes the vector space and the unit of the composite, but not its positive cone.
In (finite-dimensional) quantum theory, the cone is fixed by the tensor product of the underlying Hilbert spaces, whereas general GPT systems have no such underlying structure, so the composite of two GPT systems is in general not unique.
What is required of the positive cone is that it contain all products \(a\otimes b\) of effects and that every product \(\rho\otimes\sigma\) of states be a state.
Among the cones satisfying both requirements, the smallest, generated by the products of effects, defines the maximal tensor product, in which every state is admissible as long as it is positive on product effects; the largest, consisting of the elements on which all product states are positive, defines the minimal tensor product, in which only separable states are admissible (the names refer to the size of the state spaces, following the standard convention for GPTs and operator systems).
Every locally tomographic composite lies between these two extremes.
\begin{dfn}[Composite systems]\label{def:composite}
    For AOU spaces \(\mathcal{A}=(A,A_+,\1_A)\) and \(\mathcal{B}=(B,B_+,\1_B)\), set
    \begin{align}
        A_+\otimes_{\mathrm{max},0} B_+&\coloneqq \qty{\sum_{i=1}^n a_i\otimes b_i\in A\otimes_{\mathrm{alg}}B \;\biggl|\; a_i\in A_+,\,b_i\in B_+,\;n\in\N},\\
        A_+\otimes_{\mathrm{max}}B_+&\coloneqq\qty{c\in A\otimes_{\mathrm{alg}}B\;\biggl|\; \forall \varepsilon>0,\,c+\varepsilon \1_A\otimes \1_B\in A_+\otimes_{\mathrm{max},0} B_+},\\
        A_+\otimes_{\mathrm{min}}B_+&\coloneqq \qty{c\in A\otimes_{\mathrm{alg}}B \;\biggl|\; \forall \rho\in S(A),\,\forall \sigma\in S(B),\;(\rho\otimes\sigma)(c)\geq 0},
    \end{align}
    where \(A\otimes_{\mathrm{alg}}B\) is the algebraic tensor product of the vector spaces \(A\) and \(B\).
    Then \(\mathcal{A}\otimes_{\mathrm{max}} \mathcal{B}\coloneqq(A\otimes_{\mathrm{alg}}B, A_+\otimes_{\mathrm{max}} B_+, \1_A\otimes \1_B)\) and \(\mathcal{A}\otimes_{\mathrm{min}} \mathcal{B}\coloneqq(A\otimes_{\mathrm{alg}}B, A_+\otimes_{\mathrm{min}} B_+, \1_A\otimes \1_B)\) are AOU spaces, called the maximal and the minimal tensor product, respectively.
    We have \(A_+\otimes_{\mathrm{max}}B_+\subseteq A_+\otimes_{\mathrm{min}}B_+\), and elements of \(A_+\otimes_{\mathrm{min}}B_+\setminus A_+\otimes_{\mathrm{max}}B_+\) are called entangled effects.
\end{dfn}

The following proposition makes precise the description of the state spaces given at the beginning of this section: the states of the maximal tensor product are the functionals positive on product effects, and those of the minimal tensor product are the separable states, that is, limits of convex combinations of product states.
\begin{prop}[State spaces of composite systems]
    For AOU spaces \(\mathcal{A}=(A,A_+,\1_A)\) and \(\mathcal{B}=(B,B_+,\1_B)\), we have
    \begin{align}
        (A_+\otimes_{\mathrm{max}} B_+)^*&= \qty{\omega\in (A\otimes_{\mathrm{alg}}B)^{\mathrm{alg}*}\;\middle|\;\forall a\in A_+,\,\forall b\in B_+,\;\omega (a\otimes b)\geq 0},\\
        (A_+\otimes_{\mathrm{min}} B_+)^*&= \clww{\cone \qty{\rho\otimes \sigma\;\middle|\;\rho\in A_+^*,\, \sigma\in B_+^*}}\subseteq (A\otimes_{\mathrm{alg}}B)^{\mathrm{alg}*},
    \end{align}
    and
    \begin{align}
        S(\mathcal{A}\otimes_{\mathrm{max}}\mathcal{B})&= \qty{\omega\in (A_+\otimes_{\mathrm{max}} B_+)^*\;\middle|\;\omega(\1_A\otimes \1_B)=1},\\
        S(\mathcal{A}\otimes_{\mathrm{min}}\mathcal{B})
        &=\qty{\omega\in (A_+\otimes_{\mathrm{min}} B_+)^*\;\middle|\;\omega(\1_A\otimes \1_B)=1}\\
        &= \clww{\conv\qty{\rho\otimes \sigma\;\middle|\;\rho\in S(A),\, \sigma\in S(B)}}.
    \end{align}
    Here \(^{\mathrm{alg}*}\) denotes the algebraic dual, and the closures are taken in the weakest topology making \(\omega\mapsto\omega(a\otimes b)\) continuous for all \(a\in A_+\), \(b\in B_+\).
    We have \((A_+\otimes_{\mathrm{min}} B_+)^*\subseteq (A_+\otimes_{\mathrm{max}} B_+)^*\), and elements of \((A_+\otimes_{\mathrm{max}} B_+)^*\setminus (A_+\otimes_{\mathrm{min}} B_+)^*\) are called entangled states.
\end{prop}
The first identity holds because a functional positive on \(A_+\otimes_{\mathrm{max},0}B_+\) is positive on its Archimedean closure \(A_+\otimes_{\mathrm{max}}B_+\), and the second is the bipolar theorem.

If the minimal and maximal tensor products coincide, the composite system is uniquely determined and has only separable states and separable effects.
If they differ, every composite system between them has an entangled state or an entangled effect.
We therefore define entangleability of a pair of GPT systems as follows.
\begin{dfn}[Entangleability]\label{def:entangleable}
    AOU spaces \(\mathcal{A},\mathcal{B}\) are called entangleable if they satisfy the following equivalent conditions:
    \begin{enumerate}
        \item[(i)] there is an entangled effect \(c\in A_+\otimes_{\mathrm{min}}B_+\setminus A_+\otimes_{\mathrm{max}}B_+\);
        \item[(ii)] there is an entangled state \(\omega\in S(\mathcal{A}\otimes_{\mathrm{max}}\mathcal{B})\setminus S(\mathcal{A}\otimes_{\mathrm{min}}\mathcal{B})\).
    \end{enumerate}
\end{dfn}

\begin{ex}\label{ex:quantum-composite}
    Let \((M_n(\C)_h,M_n(\C)_+,\1_n)\) and \((M_m(\C)_h,M_m(\C)_+,\1_m)\) be finite-dimensional quantum systems with \(n,m\geq2\), where \(\1_n\) denotes the \(n\times n\) identity matrix.
    Among their composites as AOU spaces, the standard composition rule of quantum theory is defined through the tensor product \(\C^n\otimes\C^m\) of the underlying Hilbert spaces: under the real linear isomorphism \(M_n(\C)_h\otimes_{\mathrm{alg}}M_m(\C)_h\cong M_{nm}(\C)_h\) given by the Kronecker product, the positive cone of the composite is \(M_{nm}(\C)_+\).
    This cone lies strictly between the maximal and the minimal tensor cones:
    \begin{equation}
        M_n(\C)_+\otimes_{\mathrm{max}}M_m(\C)_+\subsetneq M_{nm}(\C)_+\subsetneq M_n(\C)_+\otimes_{\mathrm{min}}M_m(\C)_+ .
    \end{equation}
    In particular, two finite-dimensional quantum systems are entangleable, and the standard composite has both entangled states and entangled effects.
\end{ex}

The main result of this paper, stated as Theorem~\ref{thm:main-Barker} in the Introduction, is the following.
\begin{thm}[Barker's conjecture]\label{thm:Barker}
    AOU spaces \(\mathcal{A},\mathcal{B}\) are entangleable if and only if neither \(\mathcal{A}\) nor \(\mathcal{B}\) is classical.
\end{thm}
If \(\mathcal{A}\) or \(\mathcal{B}\) is classical, then they are not entangleable by~\cite{Namioka1969}, so what has to be shown is the converse.
Physically, Theorem~\ref{thm:Barker} shows that entanglement is not peculiar to quantum theory but is shared by all non-classical systems, including infinite-dimensional ones.
A stronger statement about the ranks of effects and states detecting entanglement is given in Theorem~\ref{thm:rank-three} in Section~\ref{sec:proof}.

\section{Riesz--Kantorovich modulus}\label{sec:RK}
In this section we introduce the Riesz--Kantorovich (RK) modulus \(\RK{\ell}\) of a linear functional \(\ell\) on an ordered vector space \((V,V_+)\) and collect its basic properties.
The RK modulus is the main tool of the proof.
It extends the Riesz--Kantorovich formula for the modulus \(|\ell|\), which is stated for vector lattices, to general ordered vector spaces.
In general, \(\RK{\ell}\) is only concave; for a system described by an AOU space, the RK moduli are additive if and only if the system is classical (Proposition~\ref{prop:additivity}).
The main point of this section is that non-classicality of a system is reflected in a quantitative failure of additivity, namely a quadratic lower bound on the curvature of a suitable RK modulus (Lemma~\ref{lem:Delta}).
In the proof of Barker's conjecture (Theorem~\ref{thm:Barker}), the RK modulus is used both for AOU spaces and for their duals and order ideals of the duals (Lemma~\ref{lem:principal-ideal}).

\begin{dfn}[Riesz--Kantorovich modulus]\label{def:RK}
    For a linear functional \(\ell\in V^{\mathrm{alg}*}\) on an ordered vector space \((V,V_+)\), set
    \begin{equation}
        \RK{\ell}(v)\coloneqq \sup_{v'\in[-v,v]} \ell(v')\geq0 \qquad (v\in V_+).
    \end{equation}
    We call \(\RK{\ell}\) the Riesz--Kantorovich (RK) modulus of \(\ell\).
    The function \(\RK{\ell}\) is concave, monotone and positively homogeneous.
\end{dfn}
If \(V\) is a vector lattice, \(\RK{\ell}(v)\) coincides with the Riesz--Kantorovich formula~\cite{Riesz1940,Kantorovich1940} for the modulus \(|\ell|(v)\), and \(\RK{\ell}\) is additive.
The notation \(\RK{\ell}\) reflects this; the subscript RK is a reminder that \(\RK{\ell}\) is in general not additive.
For an AOU space \((V,V_+,\1)\), the unit ball of \(V\) is \([-\1,\1]\), so \(\RK{\rho}(\1)=\norm{\rho}\) for every \(\rho\in V^*\).
By definition and the symmetry of intervals about the origin,
\[
    \RK{\ell_1+\ell_2}\leq \RK{\ell_1}+\RK{\ell_2},
    \qquad \RK{-\ell}=\RK{\ell},
    \qquad \RK{t\ell}=|t|\RK{\ell}\quad(t\in\R).
\]
Moreover, concavity and positive homogeneity imply that \(\RK{\ell}\) is superadditive: \(\RK{\ell}(v_1)+\RK{\ell}(v_2)\leq \RK{\ell}(v_1+v_2)\) (\(v_1,v_2\in V_+\)).
Equality holds if \(V\) is a vector lattice, or if \(V\) is a classical AOU space and \(v_1,v_2\in\inter V_+\) (Proposition~\ref{prop:additivity}).

We introduce a name for the situation in which a pair of positive functionals bounds a functional from above and below.
\begin{dfn}\label{def:dominate}
    Let \((V,V_+)\) be an ordered vector space and \(\rho,\sigma,\delta\in V^{\mathrm{alg}*}\).
    We say that the pair \((\rho,\sigma)\) \emph{dominates} \(\delta\) if
    \[
        \rho,\sigma\geq\delta,-\delta,
    \]
    that is, if \(\rho\pm\delta\) and \(\sigma\pm\delta\) are nonnegative on \(V_+\).
    In this case \(\rho\) and \(\sigma\) are positive.
\end{dfn}

For elements of the dual of an AOU space, the RK modulus is expressed by positive decompositions.
For a quantum system and \(v=\1\), this is the familiar fact that the trace norm of a self-adjoint operator \(X\) is the minimum of \(\tr P+\tr N\) over all decompositions \(X=P-N\) with \(P,N\geq0\), attained by the Jordan decomposition.
In general, the minimizing decomposition depends on \(v\), and its uniqueness is one of the issues of Section~\ref{subsec:frechet}.
\begin{prop}
\label{prop:base-norm}
    Let \((V,V_+,\1)\) be an AOU space. For every \(\rho\in V^*\), \(\RK{\rho}\) is finite, and for every \(v\in \inter V_+\),
    \begin{equation}
        \RK{\rho}(v)=\min \{\rho_+(v)+\rho_-(v) \mid \rho_+,\rho_-\in V_+^*,\;\rho_+-\rho_-=\rho\}.
    \end{equation}
\end{prop}

\begin{proof}
    The inequality \(\leq\) is elementary; the existence of a minimizing decomposition follows from a description of the dual unit ball for the order unit \(v\) by the Hahn--Banach theorem.
    First, for \(v\in V_+\) we have
    \([-v,v]\subseteq[-\norm{v}\1,\norm{v}\1]\), hence
    \[
        0\leq \RK{\rho}(v)\leq\norm{\rho}\norm{v}<\infty,
    \]
    so \(\RK{\rho}\) is finite.
    Fix \(v\in\inter V_+\) in what follows.

    Next, let \(\rho=\rho_+-\rho_-\) with \(\rho_+,\rho_-\in V_+^*\).
    For every \(x\in[-v,v]\),
    \[
        \rho(x)=\rho_+(x)+\rho_-(-x)
        \leq\rho_+(v)+\rho_-(v).
    \]
    Taking the supremum over \(x\in[-v,v]\) gives
    \[
        \RK{\rho}(v)\leq\rho_+(v)+\rho_-(v).
    \]

    Finally, we show that a decomposition attaining equality exists.
    If \(\rho=0\), take \(\rho_+=\rho_-=0\); assume \(\rho\neq 0\).
    Since \(v\in \inter V_+\), we have \(v\geq p\1\) for some \(p>0\), and
    \(v\) is also an Archimedean order unit, with order unit norm
    \[
        \norm{x}_v\coloneqq\inf\{r>0\mid-rv\leq x\leq rv\}.
    \]
    Since \(p\1\leq v\leq\norm{v}\1\), this norm is equivalent to \(\norm{\cdot}\), so \(V^*\) and its weak\(^*\) topology are unchanged.
    The unit ball of this norm is \([-v,v]\), so
    \[
        \RK{\varphi}(v)=\sup_{\norm{x}_v\leq1}|\varphi(x)|
        \qquad(\varphi\in V^*).
    \]
    Let
    \[
        S_v\coloneqq\{\sigma\in V_+^*\mid\sigma(v)=1\}
        =\left\{\frac{\sigma}{\sigma(v)}\;\middle|\;\sigma\in S(\mathcal V)\right\}
    \]
    be the state space for this order unit.
    Since \(\sigma(v)\geq p>0\), the right-hand side is a continuous image of a weak\(^*\) compact set,
    so \(S_v\) is weak\(^*\) compact.
    Since the order of an AOU space is determined by positive functionals,
    \begin{equation}\label{eq:base-norm-state-norm}
        \norm{x}_v=\sup_{\sigma\in S_v}|\sigma(x)|.
    \end{equation}

    We claim that
    \begin{equation}\label{eq:base-norm-dual-ball}
        \{\varphi\in V^*\mid \RK{\varphi}(v)\leq1\}
        =\conv\bigl(S_v\cup(-S_v)\bigr).
    \end{equation}
    If \(\varphi\) belonged to the left-hand side but not to the right-hand side,
    then, since the right-hand side is a weak\(^*\) compact convex set (the convex hull of two weak\(^*\) compact convex sets), the Hahn--Banach separation theorem would give \(x\in V\) with
    \[
        \varphi(x)>
        \sup_{\sigma\in S_v}|\sigma(x)|
        =\norm{x}_v,
    \]
    where the last equality is \eqref{eq:base-norm-state-norm}.
    But \(\RK{\varphi}(v)\leq1\) gives
    \[
        \varphi(x)\leq|\varphi(x)|\leq\norm{x}_v,
    \]
    a contradiction.
    The reverse inclusion follows from the inequality \(\RK{\varphi}(v)\leq\varphi_+(v)+\varphi_-(v)\) shown above, applied to \(\varphi_+=t\sigma_+\), \(\varphi_-=(1-t)\sigma_-\) with \(\sigma_\pm\in S_v\).

    Since \(\rho\neq0\), we have \(\RK{\rho}(v)>0\), and applying
    \eqref{eq:base-norm-dual-ball} to \(\rho/\RK{\rho}(v)\) gives
    \(t\in[0,1]\) and \(\sigma_+,\sigma_-\in S_v\) with
    \[
        \frac{\rho}{\RK{\rho}(v)}
        =t\sigma_+-(1-t)\sigma_- .
    \]
    Setting
    \[
        \rho_+\coloneqq t\RK{\rho}(v)\sigma_+,
        \qquad
        \rho_-\coloneqq(1-t)\RK{\rho}(v)\sigma_-,
    \]
    we have \(\rho_+,\rho_-\in V_+^*\), \(\rho_+-\rho_-=\rho\), and
    \[
        \rho_+(v)+\rho_-(v)
        =t\RK{\rho}(v)+(1-t)\RK{\rho}(v)
        =\RK{\rho}(v).
    \]
    Hence the lower bound is attained.
\end{proof}

The next lemma states that, for \(\delta\in V^*\), the minimal norm of \(\sigma\in V^*_+\) with \(\delta+\sigma\in V^*_+\) is given by the RK modulus.
The implication (ii)\(\Rightarrow\)(i) is used in Section~\ref{subsec:proof-main} to replace asymptotic inequalities on effects by inequalities with positive error terms of vanishing norm.
\begin{lem}\label{lem:positive-correction}
    For an AOU space \((V,V_+,\1)\) and \(\delta\in V^*\), we have
    \begin{equation}\label{eq:positive-correction-norm}
        \min\qty{\norm{\sigma}\;\middle|\;\sigma\in V^*_+,\;\delta+\sigma\in V^*_+}
        =\sup_{0\leq v\leq\1}\bigl(-\delta(v)\bigr)
        =\frac{\RK{\delta}(\1)-\delta(\1)}2 .
    \end{equation}
    Moreover, for every sequence \(\delta_n\in V^*\) the following are equivalent.
    \begin{enumerate}
        \item[(i)]
        There is a sequence \(\sigma_n\in V^*_+\) with
        \(\delta_n+\sigma_n\in V^*_+\) for all \(n\) and
        \(\norm{\sigma_n}\to0\).
        \item[(ii)]
        For every sequence \(v_n\in[0,\1]\),
        \[
            \limsup_{n\to\infty}\bigl(-\delta_n(v_n)\bigr)\leq0 .
        \]
    \end{enumerate}
\end{lem}

\begin{proof}
    Since \(v\mapsto\1-2v\) is a bijection from \([0,\1]\) onto \([-\1,\1]\),
    \[
            \sup_{0\leq v\leq\1}\bigl(-\delta(v)\bigr)
            =\frac12\left(\sup_{-\1\leq v\leq\1}\delta(v)-\delta(\1)\right)
            =\frac{\RK{\delta}(\1)-\delta(\1)}2,
    \]
    the last equality being the definition of \(\RK{\delta}\).

    For every \(\sigma\in V^*_+\) with \(\delta+\sigma\in V^*_+\) and every \(0\leq v\leq\1\),
    \[
        -\delta(v)\leq\sigma(v)\leq\sigma(\1)=\norm{\sigma}.
    \]
    Hence the supremum in \eqref{eq:positive-correction-norm} is at most the norm of every such \(\sigma\).

    On the other hand, applying Proposition~\ref{prop:base-norm} to \(\1\in\inter V_+\), we find
    \(\delta_+,\delta_-\in V^*_+\) with
    \[
        \delta=\delta_+-\delta_-,
        \qquad
        (\delta_++\delta_-)(\1)=\RK{\delta}(\1).
    \]
    Evaluating both identities at \(\1\) and subtracting gives
    \[
        \norm{\delta_-}=\delta_-(\1)
        =\frac{\RK{\delta}(\1)-\delta(\1)}2 .
    \]
    With \(\sigma=\delta_-\) we have
    \(\delta+\sigma=\delta_+\in V^*_+\) and \(\norm{\sigma}\) equals the supremum, so the minimum exists and equals it.
    This proves \eqref{eq:positive-correction-norm}.

    We now prove the equivalence.
    Suppose a sequence \(\sigma_n\) as in (i) exists.
    For every sequence \(v_n\in[0,\1]\),
    \[
        -\delta_n(v_n)\leq\sigma_n(v_n)
        \leq\sigma_n(\1)=\norm{\sigma_n}\longrightarrow0,
    \]
    so (ii) holds.

    Conversely, assume (ii).
    By \eqref{eq:positive-correction-norm}, choose for each \(n\)
    \(\sigma_n\in V^*_+\) with
    \[
        \delta_n+\sigma_n\in V^*_+,
        \qquad
        \norm{\sigma_n}
        =\sup_{0\leq v\leq\1}\bigl(-\delta_n(v)\bigr).
    \]
    By the definition of the supremum, for each \(n\geq1\) we can choose
    \(v_n\in[0,\1]\) with
    \[
        \norm{\sigma_n}-\frac1n<-\delta_n(v_n).
    \]
    Applying (ii) to this sequence,
    \[
        0\leq\limsup_{n\to\infty}\norm{\sigma_n}
        \leq\limsup_{n\to\infty}\left(-\delta_n(v_n)+\frac1n\right)\leq0 .
    \]
    Therefore \(\norm{\sigma_n}\to0\), and (i) holds.
\end{proof}

Since \(\RK{\ell}\) is concave, its second differences along a segment are nonpositive.
We measure the curvature of the RK modulus by the normalized second difference, which vanishes identically when \(\RK{\ell}\) is additive.
\begin{dfn}\label{def:Delta}
    Let \((V,V_+)\) be an ordered vector space, and let
    \(\ell\in V^{\mathrm{alg}*}\),
    \(v\in V_+\) and \(u\in[-v,v]\) satisfy
    \(0<\RK{\ell}(v)<\infty\). Set
    \begin{equation}
        \Delta_{\ell,v,u}(t)
        \coloneqq
        1-\frac{\RK{\ell}(v+tu)
                +\RK{\ell}(v-tu)}
                {2\RK{\ell}(v)}
        \qquad(t\in[-1,1]).
    \end{equation}
\end{dfn}

For \(|t|\leq1\) we have
\(0\leq v\pm tu\leq2v\), so
\(\RK{\ell}(v\pm tu)\) is finite.
Moreover, \(\Delta_{\ell,v,u}\) is an even function.

Let \((V,V_+,\1)\) be an AOU space and \(\delta\in V^*_+\setminus\{0\}\), and let \(I^\delta\subseteq V^*\) be the order ideal of Lemma~\ref{lem:principal-ideal}.
For \(v\in V\), the norm estimate in Lemma~\ref{lem:principal-ideal} shows that the restriction of
\(v\in(V^*)^*\) to \(I^\delta\) belongs to \((I^\delta)^*\).
Moreover, by Lemma~\ref{lem:principal-ideal}, \([-\rho,\rho]_{V^*}=[-\rho,\rho]_{I^\delta}\) for \(\rho\in I^\delta_+\), so
for any linear extension \(\tilde{\ell}\in (V^*)^{\mathrm{alg}*}\) of \(\ell\in(I^\delta)^*\) we have
\(\RK{\tilde{\ell}}(\rho)=\RK{\ell}(\rho)\) for all \(\rho\in I^\delta_+\).

In the next lemma, non-classicality produces a lower bound on curvature.
This lower bound appears first as strict superadditivity of the RK modulus \(\RK{v_0}\) on the ordered vector space \(V^*\) (with \(v_0\in V\) regarded as a functional on \(V^*\)), and then, at a suitable point \(\rho_0\) of the segment between \(\rho_1\) and \(\rho_2\), as a quadratic lower bound on its curvature.
\begin{lem}\label{lem:Delta}
    Let \(\mathcal V=(V,V_+,\1)\) be a non-classical AOU space. Then:
    \begin{enumerate}
        \item[(i)] there are \(\rho_1,\rho_2\in V^*_+\) and \(v_0\in V\) with
        \begin{equation}\label{eq:strict-superadditivity}
            \RK{v_0}(\rho_1)+\RK{v_0}(\rho_2)<\RK{v_0}(\rho_1+\rho_2);
        \end{equation}
        \item[(ii)] there are \(v_0\in V\), \(\rho_0\in V^*_+\),
        \(\delta_0\in[-\rho_0,\rho_0]\) and
        \(\lambda>0\) such that
        \begin{equation}
        \label{eq:lowerbound_of_Delta}
            0<\RK{v_0}(\rho_0)<\infty,
            \qquad
            \Delta_{v_0,\rho_0,\delta_0}(t)\geq\lambda t^2
            \qquad(t\in[-1,1]).
        \end{equation}
    \end{enumerate}
\end{lem}

\begin{proof}
    We first show that the failure of the lattice property implies the failure of the Riesz decomposition property \([0,\rho_1+\rho_2]=[0,\rho_1]+[0,\rho_2]\), and separate the resulting element by Hahn--Banach to obtain (i).
    For (ii), we maximize a quadratically corrected version of \(t\mapsto \RK{v_0}((1+t)\rho_1+(1-t)\rho_2)\); the strict superadditivity forces the maximum to lie in the interior, where the correction gives the quadratic bound.

    By non-classicality \(V^*\) is not a lattice, so there is
    \(\delta\in V^*\) such that \(0\) and \(\delta\) have no least upper bound.
    Applying Proposition~\ref{prop:base-norm} with \(v=\1\) and using
    \(\RK{\delta}(\1)=\norm{\delta}\), take a decomposition
    \[
        \delta=\delta_+-\delta_-,
        \qquad
        \delta_+,\delta_-\in V^*_+,
        \qquad
        \delta_+(\1)+\delta_-(\1)=\norm{\delta}.
    \]
    If \(0\leq\rho\leq\delta_+,\delta_-\), then
    \[
        \begin{aligned}
            \norm{\delta}
            &\leq\norm{\delta_+-\rho}+\norm{\delta_--\rho}\\
            &=\delta_+(\1)+\delta_-(\1)-2\rho(\1)\\
            &=\norm{\delta}-2\norm{\rho},
        \end{aligned}
    \]
    so \(\rho=0\).

    Suppose now that
    \[
        [0,\rho_1+\rho_2]=[0,\rho_1]+[0,\rho_2]
    \]
    for all \(\rho_1,\rho_2\in V^*_+\).
    Then for every \(\rho\in V^*\) with \(\rho\geq0,\delta\) we have
    \(\delta_+\in[0,\rho+\delta_-]\), so we can decompose
    \[
        \delta_+=\sigma_1+\sigma_2,
        \qquad
        \sigma_1\in[0,\rho],
        \qquad
        \sigma_2\in[0,\delta_-].
    \]
    Since \(0\leq\sigma_2\leq\delta_+,\delta_-\),
    the argument above gives \(\sigma_2=0\), hence \(\delta_+\leq\rho\).
    On the other hand \(\delta_+\geq0,\delta\), so
    \(\delta_+\) is the least upper bound of \(0\) and \(\delta\), a contradiction.

    Hence there are \(\rho_1,\rho_2\in V^*_+\) and
    \(\sigma\in[0,\rho_1+\rho_2]\) with
    \[
        \sigma\notin[0,\rho_1]+[0,\rho_2].
    \]
    Setting \(\sigma'\coloneqq2\sigma-\rho_1-\rho_2\) and using
    \([-\rho,\rho]=2[0,\rho]-\rho\), we get
    \[
        \sigma'\in[-\rho_1-\rho_2,\rho_1+\rho_2],
        \qquad
        \sigma'\notin[-\rho_1,\rho_1]+[-\rho_2,\rho_2].
    \]

    By the weak\(^*\) closedness of \(V^*_+\) and the Banach--Alaoglu theorem, \([-\rho_1,\rho_1]+[-\rho_2,\rho_2]\) is a weak\(^*\) compact convex set.
    By the Hahn--Banach separation theorem there is \(v_0\in V\) with
    \[
        \max_{\sigma\in[-\rho_1,\rho_1]+[-\rho_2,\rho_2]}\sigma(v_0)
        <\sigma'(v_0).
    \]
    Therefore
    \[
        \RK{v_0}(\rho_1)+\RK{v_0}(\rho_2)
        <\sigma'(v_0)
        \leq \RK{v_0}(\rho_1+\rho_2),
    \]
    which proves (i).

    We next prove (ii). Set
    \[
        \begin{aligned}
            \rho(t)&\coloneqq(1+t)\rho_1+(1-t)\rho_2
            \qquad(t\in[-1,1]),\\
            m&\coloneqq \RK{v_0}(\rho_1)-\RK{v_0}(\rho_2),\\
            \varepsilon&\coloneqq
            \frac{\RK{v_0}(\rho_1+\rho_2)-\RK{v_0}(\rho_1)-\RK{v_0}(\rho_2)}{2}>0 .
        \end{aligned}
    \]
    Since \(0\leq\rho(t)\leq2(\rho_1+\rho_2)\),
    \[
        \mathcal{K}\coloneqq
        \bigl\{(t,\sigma)\in[-1,1]\times V^*
        \bigm|-\rho(t)\leq\sigma\leq\rho(t)\bigr\}
    \]
    is a closed subset of the compact set \([-1,1]\times[-2(\rho_1+\rho_2),\,2(\rho_1+\rho_2)]\), hence compact.
    Therefore the continuous function
    \[
        (t,\sigma)\longmapsto \sigma(v_0)-mt+\varepsilon t^2
    \]
    attains its maximum on \(\mathcal{K}\),
    and so does
    \[
        G(t)\coloneqq \RK{v_0}(\rho(t))-mt+\varepsilon t^2
    \]
    at some \(t_0\in[-1,1]\).
    On the other hand,
    \[
        \begin{aligned}
        G(0)&=\RK{v_0}(\rho_1+\rho_2),\\
        G(1)=G(-1)&=\frac{\RK{v_0}(\rho_1+\rho_2)+\RK{v_0}(\rho_1)+\RK{v_0}(\rho_2)}{2}<\RK{v_0}(\rho_1+\rho_2),
        \end{aligned}
    \]
    so \(|t_0|<1\).

    Set \(r\coloneqq1-|t_0|>0\).
    If \(|h|\leq r\), then \(t_0\pm h\in[-1,1]\), and
    \(G(t_0+h)+G(t_0-h)\leq2G(t_0)\) gives
    \[
        \RK{v_0}(\rho(t_0+h))+\RK{v_0}(\rho(t_0-h))
        +2\varepsilon h^2
        \leq2\RK{v_0}(\rho(t_0)).
    \]
    Set
    \[
        \rho_0\coloneqq\rho(t_0),
        \qquad
        \delta_0\coloneqq r(\rho_1-\rho_2).
    \]
    Then
    \[
        \rho_0\pm\delta_0=\rho(t_0\pm r)\geq0,
    \]
    so \(\delta_0\in[-\rho_0,\rho_0]\).
    Taking \(h=r\) in the inequality above and using \(\RK{v_0}\geq0\), we obtain
    \[
        \RK{v_0}(\rho_0)\geq\varepsilon r^2>0 .
    \]

    Finally, for every \(t\in[-1,1]\), taking \(h=rt\) and using
    \(\rho(t_0\pm rt)=\rho_0\pm t\delta_0\), we get
    \[
        \RK{v_0}(\rho_0+t\delta_0)+\RK{v_0}(\rho_0-t\delta_0)
        +2\varepsilon r^2t^2
        \leq2\RK{v_0}(\rho_0).
    \]
    Hence, with \(\lambda\coloneqq\varepsilon r^2/\RK{v_0}(\rho_0)>0\),
    \[
        \Delta_{v_0,\rho_0,\delta_0}(t)\geq\lambda t^2
        \qquad(t\in[-1,1]).
    \]
\end{proof}

The failure of additivity characterizes non-classicality, both for the RK moduli of elements of \(V^*\) on \(V\) and for those of elements of \(V\) on \(V^*\).
\begin{prop}\label{prop:additivity}
    For an AOU space \(\mathcal V=(V,V_+,\1)\), the following are equivalent.
    \begin{enumerate}
        \item[(i)] \(\mathcal V\) is classical.
        \item[(ii)] For every \(\rho\in V^*\), \(\RK{\rho}\) is additive on \(\inter V_+\).
        \item[(iii)] For every \(v\in V\), regarded as a functional on \(V^*\), \(\RK{v}\) is additive on \(V^*_+\).
    \end{enumerate}
    In this case, \(\RK{\rho}(v)=|\rho|(v)\) for \(\rho\in V^*\) and \(v\in\inter V_+\), where \(|\rho|=\rho\vee(-\rho)\) is the modulus in the lattice \(V^*\).
\end{prop}

\begin{proof}
    (i)\(\Rightarrow\)(ii):
    Suppose that \(V^*\) is a lattice, and let \(\rho\in V^*\) and \(v\in\inter V_+\).
    If \(\rho=\rho_+-\rho_-\) with \(\rho_+,\rho_-\in V^*_+\), then \(\rho_+\geq\rho\vee0\) and \(\rho_-\geq(-\rho)\vee0\), so \(\rho_++\rho_-\geq\rho\vee0+(-\rho)\vee0=|\rho|\), with equality for \(\rho_+=\rho\vee0\) and \(\rho_-=(-\rho)\vee0\).
    Hence \(\RK{\rho}(v)=|\rho|(v)\) by Proposition~\ref{prop:base-norm}, and this is additive in \(v\).

    (ii)\(\Rightarrow\)(i):
    Let \(\rho\in V^*\).
    Since \(\RK{\rho}\) is additive and positively homogeneous on \(\inter V_+\), and every element of \(V\) is a difference of two elements of \(\inter V_+\), \(\RK{\rho}\) extends uniquely from \(\inter V_+\) to a linear functional \(\mu\) on \(V\).
    On \(\inter V_+\) we have \(\mu=\RK{\rho}\geq\rho,-\rho\) and \(\mu\geq0\); applying these inequalities to \(v+\varepsilon\1\) with \(v\in V_+\) and letting \(\varepsilon\downarrow0\), we see that they hold on \(V_+\).
    In particular, \(\mu\in V^*_+\).
    If \(\sigma\in V^*\) satisfies \(\sigma\geq\rho,-\rho\), then for \(v\in\inter V_+\) and \(v'\in[-v,v]\),
    \[
        \rho(v')=\rho\left(\frac{v+v'}2\right)-\rho\left(\frac{v-v'}2\right)
        \leq\sigma\left(\frac{v+v'}2\right)+\sigma\left(\frac{v-v'}2\right)=\sigma(v),
    \]
    so \(\mu(v)=\RK{\rho}(v)\leq\sigma(v)\), and hence \(\mu\leq\sigma\) as above.
    Therefore \(\mu\) is the least upper bound of \(\rho\) and \(-\rho\).
    Since \(\rho\in V^*\) is arbitrary and \(\rho\vee\sigma=\frac12\bigl(\rho+\sigma+(\rho-\sigma)\vee(\sigma-\rho)\bigr)\), \(V^*\) is a lattice.

    (i)\(\Rightarrow\)(iii):
    If \(V^*\) is a lattice, the Riesz--Kantorovich formula on the vector lattice \(V^*\) shows that \(\RK{v}\) is additive on \(V^*_+\).

    (iii)\(\Rightarrow\)(i) is the contrapositive of Lemma~\ref{lem:Delta}~(i).
\end{proof}
Note that \(V\) itself need not be a lattice for a classical system: if \(S(\mathcal V)\) is a Choquet simplex but not a Bauer simplex, \(V\) is not a lattice, but the RK moduli in Proposition~\ref{prop:additivity} are additive.

\begin{ex}\label{ex:qubit-RK}
    If \(\mathcal V=C(K,\R)\), then \(V^*\) is the space of signed Radon measures, \([-\rho,\rho]=\{g\rho\mid -1\leq g\leq 1\}\) for \(\rho\geq0\), and \(\RK{v}(\rho)=\int_K|v|\,d\rho\) is additive in \(\rho\); hence \(\Delta_{v,\rho,\delta}\equiv0\).

    Let \(\mathcal V=M_n(\C)_h\) be a finite-dimensional quantum system, and identify \(V^*\) with \(M_n(\C)_h\) by the trace.
    For an invertible \(\rho\geq0\), every \(\sigma\in[-\rho,\rho]\) is of the form \(\rho^{1/2}X\rho^{1/2}\) with \(-\1_n\leq X\leq \1_n\), so
    \[
        \RK{v}(\rho)=\sup_{-\1_n\leq X\leq \1_n}\operatorname{tr}\bigl(X\rho^{1/2}v\rho^{1/2}\bigr)=\norm{\rho^{1/2}v\rho^{1/2}}_1 .
    \]
    Similarly, \(\RK{\rho}(v)=\norm{v^{1/2}\rho v^{1/2}}_1\) for \(\rho\in V^*\) and invertible \(v\geq0\).
    For the qubit \(n=2\), take \(v=\sigma_x\), \(\rho_1=\op{0}{0}\) and \(\rho_2=\op{1}{1}\).
    Then \(\RK{\sigma_x}(\rho_1)=\RK{\sigma_x}(\rho_2)=0\) while \(\RK{\sigma_x}(\rho_1+\rho_2)=\norm{\sigma_x}_1=2\), which is the strict superadditivity of Lemma~\ref{lem:Delta}~(i).
    Along the segment through \(\1_2\) in the direction \(\sigma_z\),
    \[
        \RK{\sigma_x}(\1_2+t\sigma_z)=2\sqrt{1-t^2},
        \qquad
        \Delta_{\sigma_x,\1_2,\sigma_z}(t)=1-\sqrt{1-t^2}\geq\tfrac12t^2,
    \]
    so (ii) holds with \(\lambda=\frac12\).
    We shall return to this example in Remark~\ref{rmk:qubit-sharp}.
\end{ex}

Finally, we state a general lemma for finding a point where the second derivative is negative, when the RK modulus is \(C^{1,1}_{\mathrm{loc}}\) along lines.
\begin{lem}\label{lem:negative-second-derivative}
    Let \((V,V_+,\1)\) be an AOU space and \(\rho\in V^*\), and assume that
    the restriction of \(\RK{\rho}\) to every line through an interior point is
    \(C^{1,1}_{\mathrm{loc}}\).
    If \(v,u\in V\) satisfy
    \begin{equation}\label{eq:strict-midpoint}
        v-u,v+u\in\inter V_+,
        \qquad
        \RK{\rho}(v)>
        \frac{\RK{\rho}(v+u)+\RK{\rho}(v-u)}{2},
    \end{equation}
    then there are
    \[
        v_0\in\{v+tu:-1<t<1\},
        \qquad
        u_0\in[-v_0,v_0]
    \]
    such that
    \begin{equation}\label{eq:general-negative-second-derivative}
        \RK{\rho}(v_0)>0,
        \qquad
        \left.\frac{d^2}{dt^2}\RK{\rho}(v_0+tu_0)\right|_{t=0}<0 .
    \end{equation}
\end{lem}

\begin{proof}
    Set
    \[
        g(t)\coloneqq \RK{\rho}(v+tu)
        \qquad(-1\leq t\leq1).
    \]
    Since \(v-u,v+u\in\inter V_+\) and the interior is convex and open,
    \(g\) is defined on an open interval containing \([-1,1]\) and is
    \(C^{1,1}_{\mathrm{loc}}\) by assumption.
    Since \(g'\) is Lipschitz continuous on \([-1,1]\), it is absolutely continuous,
    and by Rademacher's theorem \(g''\) exists almost everywhere.
    Integrating by parts (\(g'\) is absolutely continuous),
    \[
        \begin{aligned}
            \int_0^1(1-t)g''(t)\,dt&=g(1)-g(0)-g'(0),\\
            \int_{-1}^0(1+t)g''(t)\,dt&=g(-1)-g(0)+g'(0).
        \end{aligned}
    \]
    Adding these and using \eqref{eq:strict-midpoint},
    \[
        \int_{-1}^1(1-|t|)g''(t)\,dt
        =g(1)+g(-1)-2g(0)<0 .
    \]
    Hence there is
    \(t_0\in(-1,1)\) at which \(g''(t_0)\) exists and is negative.
    Set
    \[
        \varepsilon\coloneqq1-|t_0|>0,
        \qquad
        v_0\coloneqq v+t_0u,
        \qquad
        u_0\coloneqq\varepsilon u .
    \]
    Since \(t_0\pm\varepsilon\in[-1,1]\),
    \[
        v_0\pm u_0=v+(t_0\pm\varepsilon)u\in\inter V_+,
    \]
    so \(u_0\in[-v_0,v_0]\).
    Moreover,
    \[
        \left.\frac{d^2}{dt^2}\RK{\rho}(v_0+tu_0)\right|_{t=0}
        =\varepsilon^2g''(t_0)<0 .
    \]
    By \eqref{eq:strict-midpoint}, \(\rho\neq0\), and since
    \(v_0\) is an order unit, \(\RK{\rho}(v_0)>0\).
\end{proof}

\section{Proof of Barker's conjecture}\label{sec:proof}
Throughout this section, \(\mathcal{A}=(A,A_+,\1_A)\) and \(\mathcal{B}=(B,B_+,\1_B)\) are AOU spaces, and we write \(\Cmax\coloneqq A_+\otimes_{\mathrm{max}}B_+\), \(\Cmin\coloneqq A_+\otimes_{\mathrm{min}}B_+\), \(\Cmax^*\coloneqq (A_+\otimes_{\mathrm{max}}B_+)^*\), \(\Cmin^*\coloneqq (A_+\otimes_{\mathrm{min}}B_+)^*\), \(\Smax\coloneqq S(\mathcal{A}\otimes_{\mathrm{max}}\mathcal{B})\) and \(\Smin\coloneqq S(\mathcal{A}\otimes_{\mathrm{min}}\mathcal{B})\).
Superscripts \(A,B\) indicate elements of \(A^*\) and \(B^*\), respectively (for example \(\rho^A\in A^*\), \(\delta^B\in B^*\)).
Elements of \(A\) and \(B\) are denoted by \(a\), \(b\), etc.

\subsection{Outline of the proof}\label{subsec:sketch}
We prove Theorem~\ref{thm:rank-three}, which strengthens Theorem~\ref{thm:Barker}: if \(\mathcal A\) and \(\mathcal B\) are both non-classical, entanglement is detected by an effect and a state of rank \(3\).
Since effects and states of rank at most \(2\) are separable (Proposition~\ref{prop:rank-two-decomposition}), we assume that entanglement is never detected by an effect and a state of rank at most \(3\), and derive a contradiction.
The argument is symmetric in \(\mathcal A\) and \(\mathcal B\), and every step below holds with the roles of the two systems exchanged.

\paragraph{Strategy.}
We study the RK modulus \(\RK{\delta^B}\) of a functional \(\delta^B\in B^*\) along two kinds of curves in \(\inter B_+\): along a line, \(F(t)=\RK{\delta^B}(b+th)\), and along an \emph{exponential curve}, \(G(z)=\RK{\delta^B}(e^zb_1+e^{-z}b_2)\) with \(b_1,b_2\in B_+\) (Definition~\ref{def:f-G}).
If \(\mathcal B\) is classical, \(\RK{\delta^B}\) is additive on \(\inter B_+\) and \(F\) is affine for all \(\delta^B,b,h\); if \(\mathcal B\) is non-classical, \(F\) is concave but not affine for some \(\delta^B,b,h\) (Proposition~\ref{prop:additivity}).
Under the assumption, the non-classicality of one system implies the upper bound \(-F''\leq F\) for the RK moduli of the other.
Combining this bound with the non-classicality of both systems, we find sequences of \(\delta^B\) and \((b_1,b_2)\) for which the functions \(G:\R\to\R\) converge pointwise to a positive constant, and similarly on the \(\mathcal A\) side.
From the functionals obtained in this way we construct a state of rank \(3\) that contradicts the assumption.
The proof proceeds in four steps.

\paragraph{Step 1: from entanglement to steering (Section~\ref{subsec:steering}).}
We first use the assumption to derive a condition that involves only states.
If entanglement is never detected by an effect and a state of rank at most \(3\), then no state of rank at most \(3\) causes generalized steering, that is, steering under post-selection by an effect (Definition~\ref{def:steering}, Proposition~\ref{lem:compatibility}).
We call this condition \eqref{assumption}; from this point on the assumption is used only in this form, each time applied to an explicit state of rank at most \(3\) built from functionals on \(\mathcal A\) and \(\mathcal B\).

\paragraph{Step 2: differentiability of the RK modulus (Section~\ref{subsec:frechet}).}
By Proposition~\ref{prop:base-norm}, \(\RK{\delta^B}(b)\) is the minimum of \((\rho^B+\sigma^B)(b)\) over all decompositions \(\delta^B=\rho^B-\sigma^B\) with \(\rho^B,\sigma^B\in B^*_+\).
If the minimizing decomposition is unique, \(\RK{\delta^B}\) is differentiable at \(b\) with derivative \(\rho^B+\sigma^B\).
Uniqueness follows from a quantitative statement: if \((\rho^B,\sigma^B)\) dominates a functional \(\eta^B\in B^*\) (Definition~\ref{def:dominate}) and the Riesz--Kantorovich (RK) infimum \(\RKinf{\rho^B}{\sigma^B}(b)\) (Definition~\ref{def:eta}) is small, then \(\eta^B\) is small (Lemma~\ref{cor:norm-bound}).
Indeed, the average \((\rho^B,\sigma^B)\) of two minimizing decompositions of \(\delta^B\) satisfies \(\RKinf{\rho^B}{\sigma^B}(b)=0\) and dominates half of their difference, which therefore vanishes.
If \(\mathcal B\) is classical, the quantitative statement is immediate, since \(\abs{\eta^B}\leq\rho^B\wedge\sigma^B\) in the lattice \(B^*\).
In general, we prove it by applying \eqref{assumption} to states of rank at most \(3\) built from \(\rho^B,\sigma^B,\eta^B\) and from the curvature that non-classicality of \(\mathcal A\) provides on the \(\mathcal A\) side (Lemmas~\ref{lem:Delta} and~\ref{lem:comparison}).
The same statement also shows that \(\RK{\delta^B}\) is Fr\'echet differentiable on \(\inter B_+\) with locally Lipschitz derivative (Proposition~\ref{lem:differentiability} and Lemma~\ref{lem:uniform-estimates}).

\paragraph{Step 3: an upper bound on the curvature (Section~\ref{subsec:exp-curves}).}
Next we show that \(-F''\leq F\) along every line on the \(\mathcal B\) side (Lemma~\ref{lem:second-derivative-coefficient}).
By the identity \(F''=G''-G\) (Lemma~\ref{lem:exp-identity}), this is equivalent to the convexity of \(G\) along every exponential curve (Proposition~\ref{prop:exponential-convexity}).
The proof is by contradiction.
If \(-F''>F\) at some point on the \(\mathcal B\) side, then applying \eqref{assumption} to suitable states of rank at most \(3\) shows the following: let \(I\subseteq A^*\) be the order ideal generated by the functional \(\rho_0^A\) of Lemma~\ref{lem:Delta}; then, for \(\ell\in I^*\) and \(\rho_1^A,\rho_2^A\in I_+\) with \(\rho_1^A+\rho_2^A\in\inter I_+\), the function \(G(z)=\RK{\ell}(e^z\rho_1^A+e^{-z}\rho_2^A)\) satisfies \(G''\geq cG\) almost everywhere with a constant \(c>0\) independent of \(\ell,\rho_1^A,\rho_2^A\) (Lemmas~\ref{lem:two-point-decomposition}--\ref{lem:exp-diff-ineq}).
On the other hand, from the curvature given by Lemma~\ref{lem:Delta} for \(\mathcal A\) we construct such functions that do not satisfy this inequality (proof of Lemma~\ref{lem:second-derivative-coefficient}).

\paragraph{Step 4: the contradiction (Section~\ref{subsec:proof-main}).}
By the non-classicality of \(\mathcal B\) and the differentiability shown in Step~2, there are \(\delta^B,b,h\) with \(F''(0)<0\) (Lemma~\ref{cor:negative-second-derivative}).
From these and the convexity of Step~3, we construct \(\delta_n^B\in B^*\) and decompositions \(b=b_{1,n}+b_{2,n}\) such that \(\RK{\delta_n^B}(e^zb_{1,n}+e^{-z}b_{2,n})\) converges, as \(n\to\infty\), to a constant \(L_B>0\) independent of \(z\in\R\) (Lemma~\ref{lem:constant-limit-curves}).
From the derivatives of \(\RK{\delta_n^B}\) along these curves we then obtain \(\rho_n^B,\sigma_n^B\in B^*_+\) such that \(\rho_n^B(b_{1,n})\to0\), \(\sigma_n^B(b_{2,n})\to0\), \(\rho_n^B(b_{2,n}),\sigma_n^B(b_{1,n})\to L_B/2\), and \(\delta_n^B(x)^2\leq4\rho_n^B(x)\sigma_n^B(x)\) for every \(x\in B_+\) (Lemmas~\ref{lem:weighted-S-comparison}, \ref{prop:S-decomposition} and~\ref{lem:quadratic-bound}).
The same construction on the \(\mathcal A\) side gives \(\delta_n^A,\rho_n^A,\sigma_n^A\), and
\[
    \omega_n=\rho_n^A\otimes\rho_n^B+\sigma_n^A\otimes\sigma_n^B+\tfrac12\delta_n^A\otimes\delta_n^B
\]
is a state of rank at most \(3\).
Applying \eqref{assumption} to \(\omega_n\) and using the convexity of Step~3 once more, we obtain the inequality \(1\leq 27/32\), a contradiction.

\subsection{Rank}\label{subsec:rank}
We first define the rank of effects and states on a composite system and show that entanglement is never detected in rank at most \(2\).
Hence the rank \(3\) in Theorem~\ref{thm:rank-three} is optimal.

For \(c\in A_+\otimes_{\mathrm{min}} B_+\), define a positive map \(\hat{c}:B^*\to A\) by \(\hat{c}(\rho)\coloneqq(\mathrm{id}_A\otimes\rho)(c)\). The correspondence \(c\mapsto\hat{c}\) from \(A_+\otimes_{\mathrm{min}} B_+\) to positive maps \(B^*\to A\) is injective.
We define the rank of \(c\) as the rank of \(\hat{c}\), that is, the dimension of \(\hat{c}(B^*)\).
Similarly, for \(\omega\in (A_+\otimes_{\mathrm{max}} B_+)^*\), setting \(\hat{\omega}(b)\coloneqq\omega(\,\cdot\,\otimes b)\in A^*\) for \(b\in B\), the elements of \((A_+\otimes_{\mathrm{max}} B_+)^*\) correspond one-to-one to positive maps \(B\to A^*\).
We define the rank of \(\omega\) as the rank of \(\hat{\omega}\), that is, the dimension of \(\hat{\omega}(B)\).
If \(c\in A\otimes_{\mathrm{alg}}B\) is written as \(c=\sum_{k=1}^n a_k\otimes b_k\) with \(\{a_k\}\) and \(\{b_k\}\) each linearly independent, then \(\hat c(B^*)=\vspan\{a_k\}\) because \(B^*\) separates the points of \(B\), so \(\rank c\) equals the tensor rank \(n\).
Similarly, if \(\rank\omega\) is finite, it also equals the dimension of the image \(\check\omega(A)\subseteq B^*\) of the map \(\check\omega:A\to B^*\), \(\check\omega(a)\coloneqq\omega(a\otimes\,\cdot\,)\).
Hence \(\rank c\) and \(\rank\omega\) are invariant under exchanging \(\mathcal A\) and \(\mathcal B\).

Effects and states of rank at most \(2\) are separable:
\begin{prop}\label{prop:rank-two-decomposition}
    For AOU spaces \(\mathcal A,\mathcal B\), the following hold.
    \begin{enumerate}
        \item[(i)] If \(c\in\Cmin\) satisfies \(\rank c\leq2\), then \(c\in\Cmax\).
        \item[(ii)] If \(\omega\in\Cmax^*\) satisfies \(\rank\omega\leq2\), then \(\omega\in\Cmin^*\).
    \end{enumerate}
\end{prop}

\begin{proof}
    \textbf{Rank \(0\) and \(1\).}
    If \(\rank c=0\) then \(c=0\in\Cmax\), and if \(\rank\omega=0\) then \(\omega=0\in\Cmin^*\).

    If \(\rank c=1\), write \(c=a\otimes b\) (\(a\in A\), \(b\in B\)).
    Since \(c\in\Cmin\), \(\hat c(\rho^B)=\rho^B(b)a\in A_+\) for every \(\rho^B\in B^*_+\).
    Since \(b\neq0\), there is \(\rho^B\in B^*_+\) with \(\rho^B(b)\neq0\); changing the signs of \(a\) and \(b\) simultaneously if necessary, we may assume \(a\in A_+\).
    Then \(\rho^B(b)\geq0\) for all \(\rho^B\in B^*_+\), and \(b\in B_+\) by the Archimedean property.
    Hence \(c\in\Cmax\).
    Similarly, \(\omega\in\Cmin^*\) if \(\rank\omega=1\).

    \textbf{Effects of rank \(2\).}
    Set
    \[
        V_c\coloneqq\hat c(B^*),
        \qquad V_{c,+}\coloneqq V_c\cap A_+ .
    \]
    Then \(\dim V_c=2\), \(V_{c,+}\) is closed because \(A_+\) is closed, and
    \(V_{c,+}\cap(-V_{c,+})=\{0\}\).
    Moreover, \(B^*=B^*_+-B^*_+\) and the positivity of \(\hat c\) give
    \[
        V_c=\hat c(B^*_+)-\hat c(B^*_+)\subseteq V_{c,+}-V_{c,+},
    \]
    so \(\vspan(V_{c,+})=V_c\).

    Such a two-dimensional closed convex cone is generated by its two boundary rays.
    Hence we can choose a basis \(a_1,a_2\in A_+\) of \(V_c\) with
    \[
        V_{c,+}=\R_+a_1+\R_+a_2 .
    \]
    The coordinate functionals of this basis on \(V_c\) are continuous, so by the Hahn--Banach theorem there are
    \(\ell_1^A,\ell_2^A\in A^*\) with \(\ell_i^A(a_j)=\delta_{ij}\).

    Writing \(c=\sum_{k}\alpha_k\otimes\beta_k\) (\(\alpha_k\in A\), \(\beta_k\in B\)), we have
    \(\ell_i^A(\hat c(\rho^B))=\rho^B\bigl(\sum_k\ell_i^A(\alpha_k)\beta_k\bigr)\), so defining
    \[
        b_i\coloneqq \sum_k\ell_i^A(\alpha_k)\beta_k\in B
        \qquad(i=1,2)
    \]
    we get \(\ell_i^A\circ\hat c=(\rho^B\mapsto\rho^B(b_i))\).
    Since \(c\in\Cmin\), \(\hat c(B^*_+)\subseteq A_+\), so \(\hat c(\rho^B)\in V_{c,+}\) for \(\rho^B\in B^*_+\), and hence \(\rho^B(b_i)\geq0\).
    By the Archimedean property, \(b_i\in B_+\).

    Then, for every \(\rho^B\in B^*\),
    \[
        \hat c(\rho^B)
        =\ell_1^A(\hat c(\rho^B))a_1+\ell_2^A(\hat c(\rho^B))a_2
        =\rho^B(b_1)a_1+\rho^B(b_2)a_2,
    \]
    so by the injectivity of \(c\mapsto\hat c\),
    \(c=a_1\otimes b_1+a_2\otimes b_2\in \Cmax\).

    \textbf{States of rank \(2\).}
    Set
    \[
        V_\omega\coloneqq\hat\omega(B),
        \qquad V_{\omega,+}\coloneqq V_\omega\cap A^*_+ .
    \]
    As in the case of effects of rank \(2\), we can choose a basis
    \(\rho_1^A,\rho_2^A\in A^*_+\) of \(V_\omega\) with
    \[
        V_{\omega,+}=\R_+\rho_1^A+\R_+\rho_2^A .
    \]
    Writing the coordinates with respect to this basis as \(\rho_i^B(b')\), we have
    \[
        \hat\omega(b')=\rho_1^B(b')\rho_1^A+\rho_2^B(b')\rho_2^A
        \qquad(b'\in B),
    \]
    and each \(\rho_i^B:B\to\R\) is linear.
    If \(b'\in B_+\), then \(\hat\omega(b')\in V_{\omega,+}\), so
    \(\rho_i^B(b')\geq0\).
    This positivity and \(-\norm{b'}\1_B\leq b'\leq\norm{b'}\1_B\) give
    \[
        |\rho_i^B(b')|\leq\rho_i^B(\1_B)\norm{b'},
    \]
    so \(\rho_i^B\) is continuous and \(\rho_i^B\in B^*_+\).
    By the injectivity of \(\omega\mapsto \hat{\omega}\), \(\omega=\rho_1^A\otimes \rho_1^B+\rho_2^A\otimes\rho_2^B\in \Cmin^*\).
\end{proof}

In particular, if either \(c\in\Cmin\) or \(\omega\in\Cmax^*\) has rank at most \(2\), then \(\omega(c)\geq0\).
Hence detecting entanglement requires both \(c\) and \(\omega\) to have rank at least \(3\).
Conversely, we show that if both systems are non-classical, entanglement can be detected by \(c\) and \(\omega\) of rank \(3\).
\begin{thm}\label{thm:rank-three}
    Let \(\mathcal A,\mathcal B\) be non-classical AOU spaces.
    Then there are \(c\in\Cmin\) and \(\omega\in\Cmax^*\) with
    \[
        \rank c=\rank\omega=3,
        \qquad\omega(c)<0 .
    \]
    In particular, \(c\) is an entangled effect and \(\omega\) is an entangled state.
\end{thm}
\begin{rmk}\label{rmk:quantum-rank}
    For the quantum systems \((M_n(\C)_h,M_n(\C)_+,\1_n)\) and \((M_m(\C)_h,M_m(\C)_+,\1_m)\) of Example~\ref{ex:quantum-composite}, identify a functional \(\omega\) on \(M_{nm}(\C)_h\) with the matrix \(W_\omega\) satisfying \(\omega(c)=\operatorname{tr}(W_\omega c)\); then the rank of \(c\) or \(\omega\) is the tensor rank of \(c\) or \(W_\omega\).
    Every density matrix of tensor rank at most \(2\) is separable~\cite{Cariello2014}, in accordance with Proposition~\ref{prop:rank-two-decomposition}.
    If \(n,m\geq3\), there is an entangled density matrix of tensor rank \(3\)~\cite{Cariello2015}, so entangled states of rank \(3\) exist within the standard composite.
    If \(n=2\), every density matrix of tensor rank at most \(3\) is separable~\cite{Cariello2015}; hence the effect \(c\) and the state \(\omega\) of Theorem~\ref{thm:rank-three} satisfy \(c,W_\omega\in(M_2(\C)_+\otimes_{\mathrm{min}}M_m(\C)_+)\setminus M_{2m}(\C)_+\), that is, they exist for the minimal and maximal tensor products but not in the standard composite.
\end{rmk}

\subsection{Generalized steering}\label{subsec:steering}
This subsection carries out Step~1 of the outline.
We show that if no effect of rank at most \(3\) detects entanglement, then no state of rank at most \(3\) causes generalized steering, that is, steering under post-selection by an effect.
Effects of the composite system are not used in the rest of the proof of Theorem~\ref{thm:rank-three}.

Compatibility, defined below, means that two decompositions of the same element have a common refinement.
For two decompositions of the unit \(\1_A\) in \(A\), that is, for two two-outcome measurements, it is joint measurability.
\begin{dfn}[Compatibility]\label{def:compatible}
    Let \((V,V_+)\) be an ordered vector space and let \(v_1,v_2,v'_1,v'_2\in V_+\) satisfy \(v_1+v_2=v'_1+v'_2\).
    The pair \(((v_1,v_2),(v'_1,v'_2))\) is called compatible if there are \(w_{i,j}\in V_+\) \((i,j\in\{1,2\})\) such that
    \begin{equation}
        \sum_{k=1}^2 w_{i,k}=v_i,\quad \sum_{k=1}^2w_{k,j}=v'_j
        \qquad(i,j\in\{1,2\}).
    \end{equation}
\end{dfn}

\begin{dfn}[Generalized steering]\label{def:steering}
    Let \(\omega\in\Cmax^*\).
    We say that \(\omega\) causes generalized steering from \(\mathcal B\) to \(\mathcal A\) if there are \(b\in B_+\) and two positive decompositions
    \[
        b=b_1+b_2=b'_1+b'_2\qquad(b_1,b_2,b'_1,b'_2\in B_+)
    \]
    of \(b\) such that the pair \(((\hat{\omega}(b_1),\hat{\omega}(b_2)),(\hat{\omega}(b'_1),\hat{\omega}(b'_2)))\) of elements of \(A^*\) is not compatible.
    In this case we also say that \(\omega\) causes steering under post-selection by \(b\).
    Generalized steering from \(\mathcal A\) to \(\mathcal B\) is defined similarly using \(\check\omega:A\to B^*\).
\end{dfn}
\begin{rmk}\label{rmk:steering-physics}
We describe the physical interpretation of generalized steering.
Take \(q>0\) with \(b\leq q\1_B\). Then \(\{b_1/q,\,b_2/q,\,\1_B-b/q\}\) and \(\{b'_1/q,\,b'_2/q,\,\1_B-b/q\}\) are two three-outcome measurements on \(\mathcal B\) sharing the third outcome.
Post-selecting on the third outcome not occurring, they can be regarded as two two-outcome measurements, and the collection of states left on \(\mathcal A\) (the assemblage) is, up to normalization, \(\hat\omega(b_i),\hat\omega(b'_j)\).
Compatibility means precisely that there is a local hidden state model \(w_{ij}\) with hidden variable \((i,j)\).
A separable state remains separable after post-selection, so it causes no generalized steering (this also follows from Proposition~\ref{lem:compatibility}).
\end{rmk}

A state whose entanglement is not detected by any effect of rank at most \(3\) causes no generalized steering:
\begin{prop}
\label{lem:compatibility}
    Suppose \(\omega\in \Cmax^*\) satisfies \(\omega(c)\geq0\) for every \(c\in\Cmin\) with \(\rank c\leq 3\).
    Then \(\omega\) causes no generalized steering;
    that is, if \(b_1,b_2,b'_1,b'_2\in B_+\) satisfy \(b_1+b_2=b'_1+b'_2\), then the pair \(((\hat{\omega}(b_1),\hat{\omega}(b_2)),(\hat{\omega}(b'_1),\hat{\omega}(b'_2)))\) of elements of \(A^*\) is compatible.
    The same holds with \(\mathcal{A}\) and \(\mathcal{B}\) exchanged.
\end{prop}

\begin{proof}
    Compatibility means that a certain element of \((A^*)^4\) lies in a closed convex cone.
    If it does not, a separating functional is given by four elements of \(A\), which we combine with the four effects \(b_i,b'_j\) into an effect of rank at most \(3\) that is nonnegative on product states but negative on \(\omega\).

    Define \(\Phi:(A^*)^4\to(A^*)^4\) by
    \[
        \Phi:(\rho_{11},\rho_{12},\rho_{21},\rho_{22})\mapsto(\rho_{11}+\rho_{12},\,\rho_{21}+\rho_{22},\,\rho_{11}+\rho_{21},\,\rho_{12}+\rho_{22}),
    \]
    and set \(\mathcal{K}\coloneqq\Phi((A^*_+)^4)\), a convex cone.
    By the definition of compatibility, we have to show that
    \[
        y\coloneqq
        \bigl(\hat{\omega}(b_1),\hat{\omega}(b_2),
              \hat{\omega}(b'_1),\hat{\omega}(b'_2)\bigr)\in \mathcal{K}.
    \]

    We first show that \(\mathcal{K}\) is closed in the product of the weak\(^*\) topologies of \(A^*\).
    Consider a net \(x^\lambda=\Phi((\rho^\lambda_{ij}))\) with \(\rho^\lambda_{ij}\in A^*_+\) converging to \(x\in(A^*)^4\).
    Since the norm of a positive functional equals its value at the order unit \(\1_A\),
    \[
        \norm{\rho^\lambda_{ij}}
        =\rho^\lambda_{ij}(\1_A)
        \leq (\rho^\lambda_{i1}+\rho^\lambda_{i2})(\1_A)
        =x^\lambda_i(\1_A)
        \qquad (i,j\in\{1,2\}).
    \]
    The right-hand side converges to \(x_i(\1_A)\), so for sufficiently large \(\lambda\)
    the four functionals \(\rho^\lambda_{ij}\) lie in a closed ball of a common radius.
    This ball is weak\(^*\) compact by the Banach--Alaoglu theorem, and
    \(A^*_+\) is weak\(^*\) closed, so for large \(\lambda\) the \(\rho^\lambda_{ij}\) lie in a common weak\(^*\) compact set.
    Hence, along a common subnet,
    each \(\rho^\lambda_{ij}\) converges weak\(^*\) to some \(\rho_{ij}\in A^*_+\).
    By continuity of \(\Phi\), \(x=\Phi((\rho_{ij}))\in \mathcal{K}\), so \(\mathcal{K}\) is closed.

    Suppose \(y\notin \mathcal{K}\). By the Hahn--Banach separation theorem there is
    a continuous linear functional \(L\) that is nonnegative on \(\mathcal{K}\) and satisfies \(L(y)<0\).
    Since weak\(^*\) continuous linear functionals on \(A^*\) are evaluations at elements of \(A\),
    there are \(a_1,a_2,a'_1,a'_2\in A\) with
    \[
        L(\rho_1,\rho_2,\rho'_1,\rho'_2)
        =\sum_{i=1}^2 \rho_i(a_i)+\sum_{j=1}^2 \rho'_j(a'_j).
    \]
    Let \(\rho\in A^*_+\) and \(i,j\in\{1,2\}\), and apply \(L\) to the image under \(\Phi\) of the quadruple \((\rho_{11},\rho_{12},\rho_{21},\rho_{22})\) whose \((i,j)\) entry is \(\rho\) and whose other entries are zero.
    Since this image belongs to \(\mathcal{K}\), we get
    \[
        \rho(a_i+a'_j)\geq 0
        \qquad (\rho\in A^*_+,\ i,j\in\{1,2\}).
    \]

    Set
    \[
        c\coloneqq
        \sum_{i=1}^2 a_i\otimes b_i+\sum_{j=1}^2 a'_j\otimes b'_j .
    \]
    For every \(\rho\in S(\mathcal{A})\) and \(\sigma\in S(\mathcal{B})\), set
    \(m\coloneqq\min_i\rho(a_i)\) and \(m'\coloneqq\min_j\rho(a'_j)\);
    the inequality above gives \(m+m'=\min_{i,j}\rho(a_i+a'_j)\geq0\).
    Writing \(b\coloneqq b_1+b_2=b'_1+b'_2\) and using
    \(\sigma(b_i),\sigma(b'_j)\geq0\),
    \[
        (\rho\otimes\sigma)(c)
        =\sum_{i=1}^2\rho(a_i)\sigma(b_i)
         +\sum_{j=1}^2\rho(a'_j)\sigma(b'_j)
        \geq (m+m')\sigma(b)\geq0 .
    \]
    Hence \(c\in\Cmin\). Substituting \(b'_2=b_1+b_2-b'_1\),
    \[
        c=(a_1+a'_2)\otimes b_1
          +(a_2+a'_2)\otimes b_2
          +(a'_1-a'_2)\otimes b'_1,
    \]
    so \(\rank c\leq3\).
    The assumption on \(\omega\) gives \(\omega(c)\geq0\), but
    by the definition of \(c\),
    \[
        \omega(c)
        =\sum_{i=1}^2\hat{\omega}(b_i)(a_i)
         +\sum_{j=1}^2\hat{\omega}(b'_j)(a'_j)
        =L(y)<0,
    \]
    a contradiction. Therefore \(y\in \mathcal{K}\), and \(((\hat{\omega}(b_1),\hat{\omega}(b_2)),(\hat{\omega}(b'_1),\hat{\omega}(b'_2)))\) is compatible.
\end{proof}

If Theorem~\ref{thm:rank-three} fails, then by Proposition~\ref{prop:rank-two-decomposition} every \(\omega\in\Cmax^*\) of rank at most \(3\) satisfies the hypothesis of Proposition~\ref{lem:compatibility}.
Hence:
\begin{equation}
    \parbox{0.85\linewidth}{every \(\omega\in\Cmax^*\) with \(\rank\omega\leq3\) causes no generalized steering, either from \(\mathcal B\) to \(\mathcal A\) or from \(\mathcal A\) to \(\mathcal B\).}
    \tag{\(\ast\)}\label{assumption}
\end{equation}
Condition \eqref{assumption} is symmetric under exchanging \(\mathcal{A}\) and \(\mathcal{B}\).
Throughout the rest of this section, \(\mathcal A\) and \(\mathcal B\) are non-classical AOU spaces, as in Theorem~\ref{thm:rank-three}.
From now on we assume \eqref{assumption} in addition; the assumption that Theorem~\ref{thm:rank-three} fails is used only in the form \eqref{assumption}.

\subsection{Fr\'echet differentiability of the RK modulus}\label{subsec:frechet}
This subsection carries out Step~2 of the outline.
Its goal is to show that, under \eqref{assumption} and the non-classicality of \(\mathcal A\), the RK modulus \(\RK{\delta^B}\) (\(\delta^B\in B^*\)) on the \(\mathcal B\) side is Fr\'echet differentiable on \(\inter B_+\).
The key is Lemma~\ref{lem:comparison}, where \eqref{assumption} is used to bound the RK infimum \(\RKinf{\rho^B}{\sigma^B}(b)\) on the \(\mathcal B\) side (Definition~\ref{def:eta}) from below by the curvature of the RK modulus on the \(\mathcal A\) side; this curvature is nonzero because \(\mathcal A\) is non-classical (Lemma~\ref{lem:Delta}).

\begin{prop}\label{lem:differentiability}
    Assume \eqref{assumption}.
    For every \(\delta^B\in B^*\) and
    \(b\in\inter B_+\), there are unique \(\rho_b^B,\sigma_b^B\in B^*_+\) such that
    \begin{equation}\label{eq:unique-decomposition}
        \delta^B=\rho_b^B-\sigma_b^B,
        \qquad
        (\rho_b^B+\sigma_b^B)(b)=\RK{\delta^B}(b).
    \end{equation}
    Write their sum as
    \begin{equation}\label{eq:S-definition}
        S_{\delta^B}(b)\coloneqq\rho_b^B+\sigma_b^B .
    \end{equation}
    Then \(\RK{\delta^B}\) is Fr\'echet differentiable on \(\operatorname{int}B_+\) with
    \begin{equation}\label{eq:F-derivative}
        d\RK{\delta^B}(b)=S_{\delta^B}(b),
    \end{equation}
    and \(d\RK{\delta^B}\) is locally Lipschitz continuous.
\end{prop}
If \(\mathcal B\) is classical, \(\RK{\delta^B}(b)=|\delta^B|(b)\) is additive in \(b\) (Proposition~\ref{prop:additivity}), and \(\rho_b^B,\sigma_b^B\) are the positive and negative parts of \(\delta^B\) for every \(b\), so \(S_{\delta^B}(b)=|\delta^B|\) does not depend on \(b\).
In general, \(\RK{\delta^B}\) is only concave and need not be differentiable, and a minimizing decomposition need not be unique.

Just as the RK modulus generalizes the Riesz--Kantorovich formula for the modulus \(|\ell|\), the Riesz--Kantorovich formula for the infimum \(\rho\wedge\sigma\) can also be considered on general ordered vector spaces.
If \((V,V_+)\) is a vector lattice, then for positive linear functionals \(\rho,\sigma\) on \(V\) and \(v\in V_+\),
\[
    (\rho\wedge\sigma)(v)=\inf_{v'\in[0,v]}\bigl(\rho(v')+\sigma(v-v')\bigr)
\]
holds~\cite{Riesz1940,Kantorovich1940}.
For a general ordered vector space \(\rho\wedge\sigma\) need not exist, but the right-hand side always makes sense, and we give it a name as follows; for a classical AOU space it still equals \((\rho\wedge\sigma)(v)\) for \(\rho,\sigma\in V^*_+\) and \(v\in\inter V_+\) by Proposition~\ref{prop:additivity}.

\begin{dfn}[Riesz--Kantorovich infimum]\label{def:eta}
    For positive linear functionals \(\rho,\sigma\) on an ordered vector space \((V,V_+)\) and \(v\in V_+\), set
    \begin{equation}
    \begin{aligned}
        \RKinf{\rho}{\sigma}(v)
        &\coloneqq
        \inf_{v'\in[0,v]}\bigl(\rho(v')+\sigma(v-v')\bigr)\\
        &=\frac{\rho(v)+\sigma(v)-\RK{\rho-\sigma}(v)}{2},
    \end{aligned}
    \end{equation}
    and call it the Riesz--Kantorovich (RK) infimum of \(\rho\) and \(\sigma\) at \(v\).
\end{dfn}
For an AOU space \((V,V_+,\1)\), \(\rho,\sigma\in V^*_+\) and \(v\in\inter V_+\), the second expression says that \(2\RKinf{\rho}{\sigma}(v)\) is the difference between \((\rho+\sigma)(v)\) and \(\RK{\rho-\sigma}(v)\), and by Proposition~\ref{prop:base-norm} the latter is the minimum of \((\rho'+\sigma')(v)\) over all decompositions \(\rho-\sigma=\rho'-\sigma'\) with \(\rho',\sigma'\in V^*_+\).
In particular, \(\RKinf{\rho}{\sigma}(v)=0\) if and only if the pair \((\rho,\sigma)\) attains this minimum.

The next lemma is the main estimate of Step~2.
Given a pair \((\rho^B,\sigma^B)\) dominating \(\delta^B\), we build four states of rank at most \(3\).
Since they cause no generalized steering, the normalized second difference \(\Delta\) of the RK modulus on the \(\mathcal A\) side is bounded from above by the RK infimum \(\RKinf{\rho^B}{\sigma^B}(b)\).
\begin{lem}\label{lem:comparison}
    Assume \eqref{assumption}.
    Let \(\rho_0^A\in A^*_+\),
    \(\delta_0^A\in[-\rho_0^A,\rho_0^A]\), and let
    \(\ell\in (A^*)^{\mathrm{alg}*}\) be a linear functional with \(0<\RK{\ell}(\rho_0^A)<\infty\).
    If \(b\in B_+\) and a pair \((\rho^B,\sigma^B)\) dominating \(\delta^B\in B^*\) satisfy
    \(M\coloneqq\rho^B(b)+\sigma^B(b)>0\),
    then for every \(b_0\in[-b,b]\),
    \begin{equation}\label{eq:comparison}
        M\Delta_{\ell,\rho_0^A,\delta_0^A}
        \left(\frac{2|\delta^B(b_0)|}{M}\right)
        \leq2\RKinf{\rho^B}{\sigma^B}(b).
    \end{equation}
\end{lem}
That the argument of \(\Delta\) on the left-hand side lies in \([0,1]\), that is, \(2|\delta^B(b_0)|\leq M\), is shown at the beginning of the proof.

\begin{proof}
    We use the notation introduced below.
    The four states \(T_1,\dots,T_4\) differ by the exchange of \(\rho^B\) and \(\sigma^B\) and by the sign of \(\delta_0^A\).
    For each of them, \eqref{assumption} provides a common refinement of the decompositions \(b=b_1+(b-b_1)\) and \(b=\frac{b+b_0}2+\frac{b-b_0}2\).
    Summing the four refinements after suitable exchanges of indices yields positive functionals whose row sums are \(2D\rho_1^A+2(M-D)\rho_2^A\) and \(2(M-D)\rho_1^A+2D\rho_2^A\), where \(D=\rho^B(b_1)+\sigma^B(b-b_1)\), and whose column sums are \(M(\rho_0^A\pm t_0\delta_0^A)\); comparing the two by the definition of \(\RK{\ell}\) gives the claim.

    Fix \(b_0\in[-b,b]\).
    Since \((b+b_0)/2,(b-b_0)/2\in B_+\) and
    \(\rho^B,\sigma^B\geq\delta^B,-\delta^B\),
    \[
        \begin{aligned}
            2|\delta^B(b_0)|
            &\leq
            2\left|\delta^B\left(\frac{b+b_0}{2}\right)\right|
            +2\left|\delta^B\left(\frac{b-b_0}{2}\right)\right|\\
            &\leq
            (\rho^B+\sigma^B)\left(\frac{b+b_0}{2}\right)
            +(\rho^B+\sigma^B)\left(\frac{b-b_0}{2}\right)
            =M .
        \end{aligned}
    \]
    Hence
    \[
        t_0\coloneqq\frac{2\delta^B(b_0)}{M}\in[-1,1].
    \]

    For any \(\sigma_0^A\in[-\rho_0^A,\rho_0^A]\), set
    \[
        \rho_1^A\coloneqq\frac{\rho_0^A+\sigma_0^A}{2},
        \qquad
        \rho_2^A\coloneqq\frac{\rho_0^A-\sigma_0^A}{2}.
    \]
    Then
    \[
        \rho_1^A,\rho_2^A\in A^*_+,\qquad
        \rho_1^A+\rho_2^A=\rho_0^A,\qquad
        \rho_1^A-\rho_2^A=\sigma_0^A .
    \]
    Define four linear maps \(T_k:B\to A^*\) by
    \[
        \begin{aligned}
            T_1(b')&\coloneqq
            \rho^B(b')\rho_1^A+\sigma^B(b')\rho_2^A
            +\delta^B(b')\delta_0^A,\\
            T_2(b')&\coloneqq
            \sigma^B(b')\rho_1^A+\rho^B(b')\rho_2^A
            +\delta^B(b')\delta_0^A,\\
            T_3(b')&\coloneqq
            \rho^B(b')\rho_1^A+\sigma^B(b')\rho_2^A
            -\delta^B(b')\delta_0^A,\\
            T_4(b')&\coloneqq
            \sigma^B(b')\rho_1^A+\rho^B(b')\rho_2^A
            -\delta^B(b')\delta_0^A .
        \end{aligned}
    \]
    For \(b'\in B_+\),
    \[
        \rho^B(b')\rho_1^A+\sigma^B(b')\rho_2^A
        \geq|\delta^B(b')|\rho_0^A,
        \qquad
        |\delta^B(b')|\rho_0^A
        \pm\delta^B(b')\delta_0^A\geq0,
    \]
    so \(T_1\) and \(T_3\) are positive maps.
    The same estimate holds with \(\rho^B\) and \(\sigma^B\) exchanged, so
    \(T_2\) and \(T_4\) are positive as well.
    Moreover,
    \[
        T_k(B)\subseteq
        \vspan\{\rho_1^A,\rho_2^A,\delta_0^A\},
    \]
    so each \(T_k\) has rank at most \(3\).

    Take any \(b_1\in[0,b]\) and set
    \[
        D\coloneqq\rho^B(b_1)+\sigma^B(b-b_1).
    \]
    Under the identification of positive maps with states, each \(T_k\) corresponds to an element of \(\Cmax^*\) of rank at most \(3\).
    Hence, by \eqref{assumption},
    for each \(k\in\{1,2,3,4\}\), the images under \(T_k\) of the positive decompositions
    \[
        b=b_1+(b-b_1)
         =\frac{b+b_0}{2}+\frac{b-b_0}{2}
    \]
    are compatible.
    So we can choose \(\rho^{A,k}_{ij}\in A^*_+\) with
    \[
        \begin{aligned}
            \rho^{A,k}_{11}+\rho^{A,k}_{12}&=T_k(b_1),&
            \rho^{A,k}_{21}+\rho^{A,k}_{22}&=T_k(b-b_1),\\
            \rho^{A,k}_{11}+\rho^{A,k}_{21}
            &=T_k\left(\frac{b+b_0}{2}\right),&
            \rho^{A,k}_{12}+\rho^{A,k}_{22}
            &=T_k\left(\frac{b-b_0}{2}\right).
        \end{aligned}
    \]

    Now set
    \[
        \rho^A_{ij}\coloneqq
        \rho^{A,1}_{ij}+\rho^{A,2}_{3-i,j}
        +\rho^{A,3}_{i,3-j}+\rho^{A,4}_{3-i,3-j}
        \qquad(i,j\in\{1,2\}).
    \]
    The row sums are
    \[
        \begin{aligned}
            \rho^A_{11}+\rho^A_{12}
            &=(T_1+T_3)(b_1)+(T_2+T_4)(b-b_1)\\
            &=2D\rho_1^A+2(M-D)\rho_2^A,\\
            \rho^A_{21}+\rho^A_{22}
            &=(T_1+T_3)(b-b_1)+(T_2+T_4)(b_1)\\
            &=2(M-D)\rho_1^A+2D\rho_2^A,
        \end{aligned}
    \]
    and the column sums are
    \[
        \begin{aligned}
            \rho^A_{11}+\rho^A_{21}
            &=(T_1+T_2)\left(\frac{b+b_0}{2}\right)
              +(T_3+T_4)\left(\frac{b-b_0}{2}\right)\\
            &=M(\rho_0^A+t_0\delta_0^A),\\
            \rho^A_{12}+\rho^A_{22}
            &=(T_1+T_2)\left(\frac{b-b_0}{2}\right)
              +(T_3+T_4)\left(\frac{b+b_0}{2}\right)\\
            &=M(\rho_0^A-t_0\delta_0^A).
        \end{aligned}
    \]
    Since every entry is positive,
    \[
        -(\rho^A_{1j}+\rho^A_{2j})
        \leq\rho^A_{2j}-\rho^A_{1j}
        \leq\rho^A_{1j}+\rho^A_{2j}
        \qquad(j=1,2).
    \]
    Hence, by the definition and positive homogeneity of \(\RK{\ell}\),
    \[
        \begin{aligned}
            2(M-2D)\ell(\sigma_0^A)
            &=\ell\bigl(
                (\rho^A_{21}+\rho^A_{22})
                -(\rho^A_{11}+\rho^A_{12})
              \bigr)\\
            &\leq
              \RK{\ell}(\rho^A_{11}+\rho^A_{21})
              +\RK{\ell}(\rho^A_{12}+\rho^A_{22})\\
            &=M\bigl(
                \RK{\ell}(\rho_0^A+t_0\delta_0^A)
                +\RK{\ell}(\rho_0^A-t_0\delta_0^A)
              \bigr).
        \end{aligned}
    \]
    This inequality holds for every
    \(\sigma_0^A\in[-\rho_0^A,\rho_0^A]\).
    Taking \(\sigma_n^A\in[-\rho_0^A,\rho_0^A]\) with
    \(\ell(\sigma_n^A)\to \RK{\ell}(\rho_0^A)\) and passing to the limit in the inequality for each \(\sigma_n^A\), we obtain
    \[
        2(M-2D)\RK{\ell}(\rho_0^A)
        \leq M\bigl(
            \RK{\ell}(\rho_0^A+t_0\delta_0^A)
            +\RK{\ell}(\rho_0^A-t_0\delta_0^A)
        \bigr).
    \]
    Rearranging with \(\RK{\ell}(\rho_0^A)>0\),
    \[
        M\Delta_{\ell,\rho_0^A,\delta_0^A}(t_0)\leq2D .
    \]
    Since \(\Delta_{\ell,\rho_0^A,\delta_0^A}\) is even,
    \(t_0\) may be replaced by \(|t_0|\).
    Keeping \(b_0\) fixed and taking the infimum over \(b_1\in[0,b]\),
    \[
        M\Delta_{\ell,\rho_0^A,\delta_0^A}
        \left(\frac{2|\delta^B(b_0)|}{M}\right)
        \leq2\RKinf{\rho^B}{\sigma^B}(b).
    \]
\end{proof}

Combining Lemma~\ref{lem:comparison} with the quadratic lower bound of Lemma~\ref{lem:Delta}, we obtain a bound on the norm of \(\delta^B\) in terms of the RK infimum, with a constant that depends on \(b\) only through \(p\).
\begin{lem}\label{cor:norm-bound}
    Assume \eqref{assumption}.
    There is a constant \(K>0\) such that, whenever
    \(p>0\) and \(b\in B_+\) satisfy \(b\geq p\1_B\) and
    \((\rho^B,\sigma^B)\) dominates \(\delta^B\in B^*\) (Definition~\ref{def:dominate}), we have
    \begin{equation}\label{eq:norm-bound}
        \norm{\delta^B}^2
        \leq\frac{K}{p^2}
        \bigl(\rho^B(b)+\sigma^B(b)\bigr)
        \RKinf{\rho^B}{\sigma^B}(b).
    \end{equation}
\end{lem}

\begin{proof}
    Apply Lemma~\ref{lem:Delta} with \(\mathcal V=\mathcal A\) and fix
    \(\rho_0^A\in A^*_+\),
    \(\delta_0^A\in[-\rho_0^A,\rho_0^A]\),
    \(a_0\coloneqq v_0\in A\) and \(\lambda>0\) with
    \[
        0<\RK{a_0}(\rho_0^A)<\infty,
        \qquad
        \Delta_{a_0,\rho_0^A,\delta_0^A}(t)
        \geq\lambda t^2
        \qquad(t\in[-1,1]).
    \]
    Set \(K\coloneqq1/(2\lambda)\).

    Since \(\rho^B,\sigma^B\geq\delta^B,-\delta^B\), we have
    \(\rho^B,\sigma^B\in B^*_+\). Set
    \[
        M\coloneqq\rho^B(b)+\sigma^B(b)\geq0 .
    \]
    If \(M=0\), then \(b\geq p\1_B\) and positivity give
    \[
        0\leq p\rho^B(\1_B)\leq\rho^B(b)\leq M=0,
    \]
    so \(\rho^B=0\).
    Similarly \(\sigma^B=0\), and
    \(-\rho^B\leq\delta^B\leq\rho^B\) gives \(\delta^B=0\).
    Hence \eqref{eq:norm-bound} holds.

    Assume \(M>0\).
    For every \(b_0\in[-b,b]\), Lemma~\ref{lem:comparison} gives
    \[
        M\Delta_{a_0,\rho_0^A,\delta_0^A}
        \left(\frac{2|\delta^B(b_0)|}{M}\right)
        \leq2\RKinf{\rho^B}{\sigma^B}(b),
    \]
    and \eqref{eq:lowerbound_of_Delta} gives
    \[
        \frac{4\lambda|\delta^B(b_0)|^2}{M^2}
        \leq
        \Delta_{a_0,\rho_0^A,\delta_0^A}
        \left(\frac{2|\delta^B(b_0)|}{M}\right).
    \]
    Hence
    \[
        |\delta^B(b_0)|^2
        \leq K M\RKinf{\rho^B}{\sigma^B}(b)
        \qquad(b_0\in[-b,b]).
    \]

    Since the unit ball of \(B\) is \([-\1_B,\1_B]\) and \(b\geq p\1_B\),
    \[
        \begin{aligned}
            p^2\norm{\delta^B}^2
            =\sup_{b_0\in[-p\1_B,p\1_B]}
                |\delta^B(b_0)|^2
            \leq K M\RKinf{\rho^B}{\sigma^B}(b).
        \end{aligned}
    \]
    Dividing by \(p^2\) gives \eqref{eq:norm-bound}.
\end{proof}

Finally, we state uniform estimates for the derivative \(S_{\delta^B}\) of \(\RK{\delta^B}\). They are obtained in the course of the proof of Proposition~\ref{lem:differentiability} and used in Lemma~\ref{lem:weighted-S-comparison}.
\begin{lem}[Uniform estimates]\label{lem:uniform-estimates}
    Assume \eqref{assumption} and define \(S_{\delta^B}\) as in Proposition~\ref{lem:differentiability}.
    For every \(p,q,r>0\) there is a constant \(C>0\) such that, whenever
    \(\delta^B\in B^*\) and \(b,b'\in B\) satisfy
    \[
        \norm{\delta^B}\leq r,
        \qquad
        p\1_B\leq b,b'\leq q\1_B,
    \]
    we have
    \begin{equation}\label{eq:S-lipschitz}
        \norm{S_{\delta^B}(b')-S_{\delta^B}(b)}
        \leq C\norm{b'-b}
    \end{equation}
    and
    \begin{equation}\label{eq:F-remainder}
        0\leq
        \RK{\delta^B}(b)+S_{\delta^B}(b)(b'-b)-\RK{\delta^B}(b')
        \leq C\norm{b'-b}^2 .
    \end{equation}
\end{lem}

\begin{proof}[Proof of Proposition~\ref{lem:differentiability} and Lemma~\ref{lem:uniform-estimates}]
    Averaging a decomposition \(\delta^B=\rho^B-\sigma^B\) with a minimizing one produces a pair dominating half their difference, whose RK infimum at \(b\) is half of \(\RKinf{\rho^B}{\sigma^B}(b)\); Lemma~\ref{cor:norm-bound} therefore bounds the distance between the two decompositions by a multiple of \(\RKinf{\rho^B}{\sigma^B}(b)^{1/2}\).
    This gives uniqueness, and, applied to the minimizing decompositions at two points \(b,b'\), the Lipschitz estimate.

    Let \(K>0\) be the constant of Lemma~\ref{cor:norm-bound}.
    Take \(\delta^B\in B^*\) and \(b\in\operatorname{int}B_+\).
    By Proposition~\ref{prop:base-norm} there are
    \(\rho_b^B,\sigma_b^B\in B^*_+\) satisfying \eqref{eq:unique-decomposition}.

    We first compare this decomposition with an arbitrary decomposition
    \[
        \delta^B=\rho^B-\sigma^B,
        \qquad \rho^B,\sigma^B\in B^*_+ .
    \]
    Take \(p>0\) with \(b\geq p\1_B\), and set
    \[
        \begin{aligned}
            \rho_0^B\coloneqq\frac{\rho^B+\rho_b^B}{2},
            \qquad \sigma_0^B\coloneqq\frac{\sigma^B+\sigma_b^B}{2},
            \qquad \delta_0^B\coloneqq\frac{\rho^B-\rho_b^B}{2}
                         =\frac{\sigma^B-\sigma_b^B}{2}.
        \end{aligned}
    \]
    Then \(\rho_0^B,\sigma_0^B\geq\delta_0^B,-\delta_0^B\).
    Since \(\rho_0^B-\sigma_0^B=\delta^B\),
    \[
        (\rho_0^B+\sigma_0^B)(b)
        =\frac{(\rho^B+\sigma^B)(b)+\RK{\delta^B}(b)}{2},
    \]
    \[
        \begin{aligned}
            \RKinf{\rho_0^B}{\sigma_0^B}(b)
            &=\frac{(\rho_0^B+\sigma_0^B)(b)-\RK{\delta^B}(b)}{2}\\
            &=\frac{(\rho^B+\sigma^B)(b)-(\rho_b^B+\sigma_b^B)(b)}{4}\\
            &=\frac{(\rho^B-\rho_b^B)(b)}{2}.
        \end{aligned}
    \]
    Therefore Lemma~\ref{cor:norm-bound} gives
    \begin{align}\label{eq:decomposition-comparison}
        \norm{\rho^B-\rho_b^B}^2
        &\leq\frac{4K}{p^2}\bigl((\rho_0^B+\sigma_0^B)(b)\bigr)\RKinf{\rho_0^B}{\sigma_0^B}(b)\notag\\
        &=\frac{K}{p^2}\bigl((\rho^B+\sigma^B)(b)+\RK{\delta^B}(b)\bigr)(\rho^B-\rho_b^B)(b).
    \end{align}

    If also \((\rho^B+\sigma^B)(b)=\RK{\delta^B}(b)\), then
    \[
        2(\rho^B-\rho_b^B)(b)
        =(\rho^B+\sigma^B)(b)-\RK{\delta^B}(b)=0,
    \]
    so \eqref{eq:decomposition-comparison} gives \(\rho^B=\rho_b^B\).
    Since both decompositions have the same difference \(\delta^B\), also \(\sigma^B=\sigma_b^B\);
    this proves uniqueness.

    We next prove Lemma~\ref{lem:uniform-estimates}.
    Fix \(p,q,r>0\), and let
    \(\norm{\delta^B}\leq r\) and
    \(p\1_B\leq b,b'\leq q\1_B\).
    Comparing the decompositions of \(\delta^B\) attaining the minimum at \(b\) and at \(b'\),
    \[
        (\rho_{b'}^B-\rho_b^B)(b)\geq0,
        \qquad
        (\rho_{b'}^B-\rho_b^B)(b')\leq0 .
    \]
    Indeed, minimality at \(b\) gives
    \((\rho_{b'}^B+\sigma_{b'}^B)(b)
      \geq(\rho_b^B+\sigma_b^B)(b)\), and
    \(\sigma_{b'}^B-\sigma_b^B=\rho_{b'}^B-\rho_b^B\) yields the first inequality;
    the second follows similarly from minimality at \(b'\).
    Hence
    \[
        \begin{aligned}
            0\leq(\rho_{b'}^B-\rho_b^B)(b)
            &\leq(\rho_{b'}^B-\rho_b^B)(b-b')\\
            &\leq\norm{\rho_{b'}^B-\rho_b^B}\norm{b-b'} .
        \end{aligned}
    \]

    Since \(S_{\delta^B}(b)\in B^*_+\),
    \[
        p\norm{S_{\delta^B}(b)}
        =pS_{\delta^B}(b)(\1_B)
        \leq S_{\delta^B}(b)(b)
        =\RK{\delta^B}(b)
        \leq q\RK{\delta^B}(\1_B)
        =q\norm{\delta^B}
        \leq qr .
    \]
    Similarly \(\norm{S_{\delta^B}(b')}\leq qr/p\).
    Therefore
    \[
        \begin{aligned}
            (\rho_{b'}^B+\sigma_{b'}^B)(b)+\RK{\delta^B}(b)
            &=S_{\delta^B}(b')(b)+S_{\delta^B}(b)(b)\\
            &\leq q\bigl(\norm{S_{\delta^B}(b')}
                          +\norm{S_{\delta^B}(b)}\bigr)\\
            &\leq\frac{2q^2r}{p}.
        \end{aligned}
    \]
    Substituting these into \eqref{eq:decomposition-comparison} (with \(\rho^B=\rho_{b'}^B\), \(\sigma^B=\sigma_{b'}^B\)) gives
    \[
        \norm{\rho_{b'}^B-\rho_b^B}^2
        \leq\frac{2Kq^2r}{p^3}
        \norm{\rho_{b'}^B-\rho_b^B}\norm{b'-b}.
    \]
    If \(\rho_{b'}^B=\rho_b^B\) the following estimate is trivial;
    otherwise, dividing by \(\norm{\rho_{b'}^B-\rho_b^B}\),
    \[
        \norm{\rho_{b'}^B-\rho_b^B}
        \leq\frac{2Kq^2r}{p^3}\norm{b'-b}.
    \]
    Since
    \[
        S_{\delta^B}(b')-S_{\delta^B}(b)
        =2(\rho_{b'}^B-\rho_b^B),
    \]
    setting \(C\coloneqq4Kq^2r/p^3\) gives
    \eqref{eq:S-lipschitz}.

    Moreover, minimality at \(b\) and \(b'\) gives
    \[
        \bigl(S_{\delta^B}(b)-S_{\delta^B}(b')\bigr)(b)\leq0,
        \qquad
        \bigl(S_{\delta^B}(b)-S_{\delta^B}(b')\bigr)(b')\geq0 .
    \]
    Therefore, using \eqref{eq:S-lipschitz},
    \[
        \begin{aligned}
            0&\leq
            \RK{\delta^B}(b)+S_{\delta^B}(b)(b'-b)-\RK{\delta^B}(b')\\
            &=\bigl(S_{\delta^B}(b)-S_{\delta^B}(b')\bigr)(b')\\
            &\leq\bigl(S_{\delta^B}(b)-S_{\delta^B}(b')\bigr)(b'-b)\\
            &\leq C\norm{b'-b}^2 .
        \end{aligned}
    \]
    This is \eqref{eq:F-remainder}, which proves Lemma~\ref{lem:uniform-estimates}.

    Finally, fix \(\delta^B\in B^*\) and \(b\in\operatorname{int}B_+\).
    Take \(r>\norm{\delta^B}\), and choose a sufficiently small neighbourhood \(U\) of \(b\) and \(p,q>0\) with \(p\1_B\leq b,b'\leq q\1_B\) for all \(b'\in U\).
    On this neighbourhood, \eqref{eq:F-remainder} gives, for \(b'\neq b\),
    \[
        \frac{\bigl|\RK{\delta^B}(b')-\RK{\delta^B}(b)
                    -S_{\delta^B}(b)(b'-b)\bigr|}{\norm{b'-b}}
        \leq C\norm{b'-b}\longrightarrow0
        \qquad(b'\to b).
    \]
    Hence \(\RK{\delta^B}\) is Fr\'echet differentiable and \eqref{eq:F-derivative} holds.
    Local Lipschitz continuity follows immediately from \eqref{eq:S-lipschitz}.
\end{proof}

\subsection{The RK modulus along exponential curves}\label{subsec:exp-curves}
This subsection carries out Step~3 of the outline.
We consider the RK modulus on the \(\mathcal B\) side along exponential curves \(z\mapsto e^zb_1+e^{-z}b_2\) and show that, under \eqref{assumption} and the non-classicality of \(\mathcal A\), it is convex (Proposition~\ref{prop:exponential-convexity}).
By positive homogeneity, convexity along these curves is equivalent to the curvature bound \(-F''\leq F\) along lines (Lemma~\ref{lem:exp-identity}).
The strategy is as follows.
If the RK modulus on the \(\mathcal B\) side has a point with negative second derivative along some line, then \eqref{assumption} bounds from above the curvature of the RK modulus on the \(\mathcal A\) side (on an order ideal of \(A^*\)) (Lemmas~\ref{lem:uniform-Delta} and~\ref{lem:regularity-from-Delta}).
Applying this along exponential curves on the \(\mathcal A\) side, we conversely bound the curvature on the \(\mathcal B\) side from above (Lemma~\ref{lem:second-derivative-coefficient}).

\begin{dfn}\label{def:f-G}
    Let \((V,V_+,\1)\) be an AOU space and \(\rho\in V^*\).
    For \(v\in\inter V_+\) and \(u\in V\), set
    \begin{equation}
        F_{\rho,v,u}(t)\coloneqq \RK{\rho}(v+tu)
        \qquad(\text{for those \(t\) with } v+tu\in \inter V_+).
    \end{equation}
    For \(v_1,v_2\in V_+\) with \(v_1+v_2\in\inter V_+\), set
    \begin{equation}
        G_{\rho,v_1,v_2}(z)\coloneqq \RK{\rho}(e^zv_1+e^{-z}v_2)
        \qquad(z\in\R).
    \end{equation}
    Since \(e^zv_1+e^{-z}v_2\geq e^{-|z|}(v_1+v_2)\), the function \(G_{\rho,v_1,v_2}\) is defined on all of \(\R\).
\end{dfn}
We use these with \(V=B\), \(\rho=\delta^B\in B^*\) (\(F_{\delta^B,b,h}\), \(G_{\delta^B,b_1,b_2}\)),
with \(V=A\), \(\rho=\delta^A\in A^*\),
and with \(V\) the order ideal \(I^{\rho_0^A}\) of \(A^*\) and \(\rho=\ell\in(I^{\rho_0^A})^*\) (\(F_{\ell,\rho^A,\delta^A}\), \(G_{\ell,\rho_1^A,\rho_2^A}\)); in the last case the elements of \(V\) are themselves functionals on \(A\).
By positive homogeneity,
\[
    G_{\rho,v_1,v_2}(z)=e^{-z}F_{\rho,v_1+v_2,v_1}(e^{2z}-1).
\]
For \(V=B\), Proposition~\ref{lem:differentiability} shows that \(F_{\delta^B,b,h}\) is differentiable with \(F_{\delta^B,b,h}'(t)=S_{\delta^B}(b+th)(h)\),
and the local Lipschitz continuity of \(S_{\delta^B}\) shows that \(F_{\delta^B,b,h}\) is \(C^{1,1}_{\mathrm{loc}}\).
Hence \(G_{\delta^B,b_1,b_2}\) is also \(C^{1,1}_{\mathrm{loc}}\).

Second derivatives along lines and along exponential curves are related by the following identity.
\begin{lem}\label{lem:exp-identity}
    Let \((V,V_+,\1)\) be an AOU space, \(\rho\in V^*\), and \(v_1,v_2\in V_+\) with \(v_1+v_2\in\inter V_+\).
    For \(z\in\R\), set
    \[
        v\coloneqq e^zv_1+e^{-z}v_2,
        \qquad
        u\coloneqq e^zv_1-e^{-z}v_2 .
    \]
    Then \(u\in[-v,v]\), and for \(|t|<1\),
    \begin{equation}\label{eq:exponential-curve-identity}
        F_{\rho,v,u}(t)=\sqrt{1-t^2}\,G_{\rho,v_1,v_2}(z+\operatorname{arctanh}t).
    \end{equation}
    In particular, \(G_{\rho,v_1,v_2}''(z)\) exists if and only if \(F_{\rho,v,u}''(0)\) exists, and then
    \begin{equation}\label{eq:exp-second-derivative}
        F_{\rho,v,u}''(0)=G_{\rho,v_1,v_2}''(z)-G_{\rho,v_1,v_2}(z).
    \end{equation}
\end{lem}

\begin{proof}
    Since \(v+u=2e^zv_1\) and \(v-u=2e^{-z}v_2\) are positive, \(u\in[-v,v]\).
    For \(|t|<1\), writing
    \(\operatorname{arctanh}t=\frac12\log\frac{1+t}{1-t}\), we have
    \[
        \sqrt{1-t^2}\,e^{\operatorname{arctanh}t}=1+t,
        \qquad
        \sqrt{1-t^2}\,e^{-\operatorname{arctanh}t}=1-t .
    \]
    Since \(v+tu=(1+t)e^zv_1+(1-t)e^{-z}v_2\), positive homogeneity gives \eqref{eq:exponential-curve-identity}.
    Since \(\operatorname{arctanh}\) is a smooth diffeomorphism from \((-1,1)\) onto \(\R\) and \(\sqrt{1-t^2}\) is smooth and positive near \(t=0\),
    the existence of the second derivative at \(t=0\) is equivalent to that at \(z\).
    If \(G_{\rho,v_1,v_2}''(z)\) exists,
    the second derivative of the right-hand side at \(t=0\) is
    \[
        \begin{aligned}
            &\left.\frac{d^2}{dt^2}\qty(\sqrt{1-t^2}\,G_{\rho,v_1,v_2}(z+\operatorname{arctanh}t))\right|_{t=0}\\
            &\qquad =\left.\frac{d}{dt}\qty(\frac{-t}{\sqrt{1-t^2}}\,G_{\rho,v_1,v_2}(z+\operatorname{arctanh}t)+\frac{1}{\sqrt{1-t^2}}\,G'_{\rho,v_1,v_2}(z+\operatorname{arctanh}t))\right|_{t=0}\\
            &\qquad =\left.\qty(\frac{-1}{(1-t^2)^{\frac{3}{2}}}\,G_{\rho,v_1,v_2}(z+\operatorname{arctanh}t)+\frac{1}{(1-t^2)^{\frac{3}{2}}}\,G''_{\rho,v_1,v_2}(z+\operatorname{arctanh}t))\right|_{t=0}\\
            &\qquad =G_{\rho,v_1,v_2}''(z)-G_{\rho,v_1,v_2}(z).
        \end{aligned}
    \]
\end{proof}

The goal of this subsection is the following.
\begin{prop}\label{prop:exponential-convexity}
    Assume \eqref{assumption}.
    For every \(\delta^B\in B^*\) and
    \(b_1,b_2\in B_+\) with \(b_1+b_2\in\inter B_+\),
    \(G_{\delta^B,b_1,b_2}\) is a convex function on \(\R\).
    The same holds with \(\mathcal A\) and \(\mathcal B\) exchanged.
\end{prop}

\begin{rmk}\label{rmk:qubit-sharp}
    For a classical system, \(G_{\rho,v_1,v_2}(z)=e^z|\rho|(v_1)+e^{-z}|\rho|(v_2)\) is convex, and \(F''_{\rho,v,u}\equiv0\).
    For the qubit of Example~\ref{ex:qubit-RK}, with \(\ell=\sigma_x\), \(v_1=\op{0}{0}\) and \(v_2=\op{1}{1}\),
    \[
        G_{\sigma_x,v_1,v_2}(z)=\norm{\operatorname{diag}(e^{z/2},e^{-z/2})\,\sigma_x\,\operatorname{diag}(e^{z/2},e^{-z/2})}_1=\norm{\sigma_x}_1=2
    \]
    is constant, and correspondingly \(F_{\sigma_x,\1_2,\sigma_z}(t)=2\sqrt{1-t^2}\) satisfies \(-F''(0)=F(0)\).
    Thus the qubit attains equality in Lemma~\ref{lem:second-derivative-coefficient} below.
    In the proof of Theorem~\ref{thm:rank-three}, we construct exponential curves along which the RK moduli on both sides converge to constants, as for the qubit, and obtain a contradiction by applying \eqref{assumption} to a state of rank \(3\) built from them.
\end{rmk}

We first state a lemma valid for general AOU spaces;
it will be applied to \(\mathcal{B}\) and to order ideals of \(A^*\).
\begin{lem}\label{lem:two-point-decomposition}
    Let \((V,V_+,\1)\) be an AOU space, and let
    \(\delta\in V^*\), \(v\in\inter V_+\), \(u\in[-v,v]\) be such that
    \(F_{\delta,v,u}\) is \(C^1\) near \(t=0\) and
    \(F_{\delta,v,u}'\) is differentiable at \(t=0\).

    Then, for each sufficiently small \(\varepsilon>0\), there are
    \(\rho_\varepsilon,\sigma_\varepsilon\in V^*_+\) and \(\delta_\varepsilon\in V^*\), constructed explicitly in the proof, such that
    \[
        \rho_\varepsilon-\sigma_\varepsilon=\delta,
        \qquad
        (\rho_\varepsilon,\sigma_\varepsilon)\ \text{dominates}\ \delta_\varepsilon,
    \]
    and, as \(\varepsilon\downarrow0\),
    \begin{equation}\label{eq:M-epsilon-expansion}
        \begin{aligned}
            M_\varepsilon
            &\coloneqq(\rho_\varepsilon+\sigma_\varepsilon)(v)\\
            &=\frac12\Bigl(
                F_{\delta,v,u}(\varepsilon)
                +F_{\delta,v,u}(-\varepsilon)
                -\varepsilon\bigl(
                    F_{\delta,v,u}'(\varepsilon)
                    -F_{\delta,v,u}'(-\varepsilon)
                \bigr)\Bigr)\\
            &=F_{\delta,v,u}(0)-\frac{1}{2}F_{\delta,v,u}''(0)\varepsilon^2+o(\varepsilon^2)
        \end{aligned}
    \end{equation}
    and
    \begin{equation}\label{eq:delta-epsilon-direction}
        \begin{aligned}
            2\delta_\varepsilon(u)
            &=\frac12\bigl(
                F_{\delta,v,u}'(\varepsilon)
                -F_{\delta,v,u}'(-\varepsilon)
              \bigr)\\
            &=F_{\delta,v,u}''(0)\varepsilon+o(\varepsilon).
        \end{aligned}
    \end{equation}
\end{lem}

\begin{proof}
    We take minimizing decompositions of \(\delta\) at the two points \(v\pm\varepsilon u\).
    Their average is a decomposition of \(\delta\) whose RK infimum at \(v\) is of second order in \(\varepsilon\), and half their difference is a functional of first order in \(\varepsilon\) dominated by the average; the first variation of \(\RK{\delta}\) at the two points determines both.

    If \(0<\varepsilon<1\), then
    \(v\pm\varepsilon u\geq(1-\varepsilon)v\), so
    \(v\pm\varepsilon u\in\inter V_+\).
    Hence by Proposition~\ref{prop:base-norm} we can take \(\rho_\varepsilon^{\pm},\sigma_\varepsilon^{\pm}\in V^*_+\) with
    \[
        \begin{aligned}
            \delta
            &=\rho_\varepsilon^{\pm}-\sigma_\varepsilon^{\pm},\\
            (\rho_\varepsilon^{\pm}+\sigma_\varepsilon^{\pm})
            (v\pm\varepsilon u)
            &=F_{\delta,v,u}(\pm\varepsilon).
        \end{aligned}
    \]
    Set
    \[
        \begin{aligned}
            \rho_\varepsilon
            \coloneqq\frac{\rho_\varepsilon^{+}+\rho_\varepsilon^{-}}2,
            \qquad \sigma_\varepsilon
            \coloneqq\frac{\sigma_\varepsilon^{+}+\sigma_\varepsilon^{-}}2,
            \qquad \delta_\varepsilon
            \coloneqq\frac{\rho_\varepsilon^{+}-\rho_\varepsilon^{-}}2
             =\frac{\sigma_\varepsilon^{+}-\sigma_\varepsilon^{-}}2 .
        \end{aligned}
    \]
    By definition,
    \(\rho_\varepsilon-\sigma_\varepsilon=\delta\), \(\rho_\varepsilon\pm\delta_\varepsilon=\rho_\varepsilon^{\pm}\geq0\) and \(\sigma_\varepsilon\pm\delta_\varepsilon=\sigma_\varepsilon^{\pm}\geq0\).

    Fix \(\varepsilon\) sufficiently small.
    By Proposition~\ref{prop:base-norm}, near \(t=0\),
    \[
        F_{\delta,v,u}(t)
        \leq(\rho_\varepsilon^{\pm}+\sigma_\varepsilon^{\pm})(v+tu),
    \]
    with equality at \(t=\pm\varepsilon\).
    Hence the difference between the right- and left-hand sides attains its minimum \(0\) at \(t=\pm\varepsilon\),
    where its derivative vanishes.
    Therefore
    \[
        \begin{aligned}
            (\rho_\varepsilon^{\pm}+\sigma_\varepsilon^{\pm})(u)
            &=F_{\delta,v,u}'(\pm\varepsilon),\\
            (\rho_\varepsilon^{\pm}+\sigma_\varepsilon^{\pm})(v)
            &=(\rho_\varepsilon^{\pm}+\sigma_\varepsilon^{\pm})(v\pm \varepsilon u)\mp\varepsilon(\rho_\varepsilon^{\pm}+\sigma_\varepsilon^{\pm})(u)\\
            &=F_{\delta,v,u}(\pm\varepsilon)\mp\varepsilon F_{\delta,v,u}'(\pm\varepsilon).
        \end{aligned}
    \]
    Adding the second identity for \(+\varepsilon\) and \(-\varepsilon\) and dividing by \(2\)
    gives the second line of \eqref{eq:M-epsilon-expansion}.

    Moreover,
    \[
        \begin{aligned}
            2\delta_\varepsilon(u)
            &=\frac12\Bigl(
                (\rho_\varepsilon^{+}+\sigma_\varepsilon^{+})(u)
                -(\rho_\varepsilon^{-}+\sigma_\varepsilon^{-})(u)
              \Bigr)\\
            &=\frac12\bigl(
                F_{\delta,v,u}'(\varepsilon)
                -F_{\delta,v,u}'(-\varepsilon)
              \bigr),
        \end{aligned}
    \]
    which is the first equality in \eqref{eq:delta-epsilon-direction}.

    Finally, since \(F_{\delta,v,u}'\) is differentiable at \(t=0\),
    \[
        \begin{aligned}
            F_{\delta,v,u}'(t)
            &=F_{\delta,v,u}'(0)+F_{\delta,v,u}''(0)t+o(t),\\
            F_{\delta,v,u}(t)
            &=F_{\delta,v,u}(0)+F_{\delta,v,u}'(0)t+\frac{1}{2}F_{\delta,v,u}''(0)t^2+o(t^2),
        \end{aligned}
    \]
    so
    \[
        \begin{aligned}
            F_{\delta,v,u}(\varepsilon)+F_{\delta,v,u}(-\varepsilon)
            &=2F_{\delta,v,u}(0)+F_{\delta,v,u}''(0)\varepsilon^2+o(\varepsilon^2),\\
            F_{\delta,v,u}'(\varepsilon)-F_{\delta,v,u}'(-\varepsilon)
            &=2F_{\delta,v,u}''(0)\varepsilon+o(\varepsilon).
        \end{aligned}
    \]
    Substituting these into the identities above gives the expansions in
    \eqref{eq:M-epsilon-expansion} and \eqref{eq:delta-epsilon-direction}.
\end{proof}

\begin{dfn}[Curved triple]\label{def:curved-triple}
    Let \((V,V_+,\1)\) be an AOU space. A triple \((\delta,v,u)\) of \(\delta\in V^*\), \(v\in\inter V_+\) and \(u\in[-v,v]\) is called a curved triple if \(F_{\delta,v,u}''(0)\) exists and
    \begin{equation}\label{eq:curved-triple}
        F_{\delta,v,u}(0)>0,\qquad F_{\delta,v,u}''(0)<0 .
    \end{equation}
\end{dfn}

The next two lemmas show that negative curvature at one point on the \(\mathcal B\) side gives an upper bound on the curvature on the \(\mathcal A\) side.
We use Lemma~\ref{lem:comparison} again: at a curved triple on the \(\mathcal B\) side, the decompositions of Lemma~\ref{lem:two-point-decomposition} have small RK infimum, so the right-hand side of \eqref{eq:comparison} is small, and this bounds the normalized second differences \(\Delta\) on the \(\mathcal A\) side from above.
\begin{lem}\label{lem:uniform-Delta}
    Assume \eqref{assumption}.
    Let \(\rho_0^A\in A^*_+\) be as in Lemma~\ref{lem:Delta} applied to \(\mathcal A\),
    and fix a curved triple \((\delta^B,b,h)\) with \(\delta^B\in B^*\), \(b\in\inter B_+\) and \(h\in[-b,b]\).
    For every
    \[
        C>
        -\frac{F_{\delta^B,b,h}(0)}{F_{\delta^B,b,h}''(0)}
    \]
    there is \(t_*\in(0,1]\) such that
    \begin{equation}\label{eq:uniform-Delta}
        \frac{2}{t^2}\Delta_{\ell,\rho^A,\delta^A}(t)<C
    \end{equation}
    for all \(0<t<t_*\) and all \(\ell,\rho^A,\delta^A\) with
    \[
        \ell\in(I^{\rho_0^A})^*,
        \qquad
        \rho^A\in\inter I^{\rho_0^A}_+,
        \qquad
        \delta^A\in[-\rho^A,\rho^A],
        \qquad
        \RK{\ell}(\rho^A)>0 .
    \]
    Here the interior is taken with respect to the order unit norm of \(I^{\rho_0^A}\),
    and \(t_*\) does not depend on \(\ell,\rho^A,\delta^A\).
\end{lem}

\begin{proof}
    By Proposition~\ref{lem:differentiability},
    \(F_{\delta^B,b,h}\) is \(C^1\) near \(t=0\).
    For the fixed \(\delta^B,b,h\), take
    \(\rho_\varepsilon^B,\sigma_\varepsilon^B,
    \delta_\varepsilon^B,M_\varepsilon\) as in Lemma~\ref{lem:two-point-decomposition}.
    Since \(\rho_\varepsilon^B-\sigma_\varepsilon^B=\delta^B\),
    \[
        2\RKinf{\rho_\varepsilon^B}{\sigma_\varepsilon^B}(b)
        =\rho_\varepsilon^B(b)+\sigma_\varepsilon^B(b)-\RK{\rho_\varepsilon^B-\sigma_\varepsilon^B}(b)
        =M_\varepsilon-F_{\delta^B,b,h}(0).
    \]
    Set, using \eqref{eq:delta-epsilon-direction},
    \[
        t_\varepsilon
        \coloneqq\frac{2|\delta_\varepsilon^B(h)|}{M_\varepsilon}
        =\frac{
            |F_{\delta^B,b,h}'(\varepsilon)
             -F_{\delta^B,b,h}'(-\varepsilon)|
        }{2M_\varepsilon}.
    \]
    Since \(\rho_\varepsilon^B,\sigma_\varepsilon^B
    \geq\delta_\varepsilon^B,-\delta_\varepsilon^B\) and
    \(h\in[-b,b]\), Lemma~\ref{lem:comparison} gives
    \(0\leq t_\varepsilon\leq1\).

    Take \(\ell,\rho^A,\delta^A\) satisfying the conditions of the statement.
    By the coincidence of order intervals noted after Definition~\ref{def:Delta},
    extending \(\ell\) linearly to \(\tilde\ell\in(A^*)^{\mathrm{alg}*}\) gives
    \(\RK{\tilde\ell}=\RK{\ell}\) on \(I^{\rho_0^A}_+\).
    Applying Lemma~\ref{lem:comparison} to
    \(\tilde\ell,\rho^A,\delta^A\) and
    \(\rho_\varepsilon^B,\sigma_\varepsilon^B,
    \delta_\varepsilon^B\) with \(b_0=h\), we obtain
    \begin{equation}\label{eq:uniform-Delta-comparison}
        M_\varepsilon
        \Delta_{\ell,\rho^A,\delta^A}(t_\varepsilon)
        \leq M_\varepsilon-F_{\delta^B,b,h}(0).
    \end{equation}

    On the other hand, the expansions in Lemma~\ref{lem:two-point-decomposition} give
    \[
        \begin{aligned}
            M_\varepsilon
            &=F_{\delta^B,b,h}(0)
              -\frac12 F_{\delta^B,b,h}''(0)\varepsilon^2
              +o(\varepsilon^2),\\
            2\delta_\varepsilon^B(h)
            &=F_{\delta^B,b,h}''(0)\varepsilon+o(\varepsilon).
        \end{aligned}
    \]
    Since \(F_{\delta^B,b,h}(0)>0\) and
    \(F_{\delta^B,b,h}''(0)<0\),
    \begin{equation}\label{eq:t-epsilon-limit}
        \frac{t_\varepsilon}{\varepsilon}
        \longrightarrow
        \frac{-F_{\delta^B,b,h}''(0)}{F_{\delta^B,b,h}(0)}>0
        \qquad(\varepsilon\downarrow0).
    \end{equation}
    Hence
    \[
            \frac{
                2\bigl(M_\varepsilon-F_{\delta^B,b,h}(0)\bigr)
            }{M_\varepsilon t_\varepsilon^2}
            =\frac{
                2\bigl(M_\varepsilon-F_{\delta^B,b,h}(0)\bigr)
                /\varepsilon^2
            }{M_\varepsilon(t_\varepsilon/\varepsilon)^2}
            \longrightarrow
            \frac{F_{\delta^B,b,h}(0)}{-F_{\delta^B,b,h}''(0)} .
    \]
    Therefore, choosing \(\varepsilon_*>0\) sufficiently small, we have for all \(0<\varepsilon\leq\varepsilon_*\)
    \[
        t_\varepsilon>0,
        \qquad
        \frac{
            2\bigl(M_\varepsilon-F_{\delta^B,b,h}(0)\bigr)
        }{M_\varepsilon t_\varepsilon^2}<C .
    \]

    By the expression for \(M_\varepsilon\) in Lemma~\ref{lem:two-point-decomposition} and the \(C^1\) property of \(F_{\delta^B,b,h}\),
    \(t_\varepsilon\) is continuous for \(0<\varepsilon\leq\varepsilon_*\),
    and by \eqref{eq:t-epsilon-limit} it extends continuously to \(\varepsilon=0\) with value \(0\).
    Setting
    \[
        t_*\coloneqq t_{\varepsilon_*}\in(0,1],
    \]
    the intermediate value theorem gives, for every \(0<t<t_*\), some
    \(\varepsilon\in(0,\varepsilon_*)\) with \(t=t_\varepsilon\).
    Using this \(\varepsilon\) in
    \eqref{eq:uniform-Delta-comparison},
    \[
        \frac{2}{t^2}\Delta_{\ell,\rho^A,\delta^A}(t)
        \leq
        \frac{
            2\bigl(M_\varepsilon-F_{\delta^B,b,h}(0)\bigr)
        }{M_\varepsilon t_\varepsilon^2}
        <C,
    \]
    which is \eqref{eq:uniform-Delta}.
    The expressions for \(M_\varepsilon,t_\varepsilon\) and the choice of
    \(\varepsilon_*\) depend only on the fixed
    \(\delta^B,b,h\) and \(C\), so
    \(t_*\) does not depend on \(\ell,\rho^A,\delta^A\).
\end{proof}

\begin{lem}\label{lem:regularity-from-Delta}
    Assume \eqref{assumption}, and fix the same
    \(\rho_0^A,\delta^B,b,h\) as in Lemma~\ref{lem:uniform-Delta}.
    Then, for every \(\ell\in(I^{\rho_0^A})^*\),
    the restriction of \(\RK{\ell}\) to every line through an interior point of \(I^{\rho_0^A}_+\) is
    \(C^{1,1}_{\mathrm{loc}}\).
    Moreover, for
    \[
        \rho^A\in\inter I^{\rho_0^A}_+,
        \qquad
        \delta^A\in[-\rho^A,\rho^A]
    \]
    such that \(F''_{\ell,\rho^A,\delta^A}(0)\) exists, we have
    \begin{equation}\label{eq:second-derivative-bound}
        -F''_{\ell,\rho^A,\delta^A}(0)
        \leq -\frac{F_{\delta^B,b,h}(0)}{F_{\delta^B,b,h}''(0)}F_{\ell,\rho^A,\delta^A}(0).
    \end{equation}
    Here the interior is taken with respect to the order unit norm of \(I^{\rho_0^A}\).
\end{lem}

\begin{proof}
    The uniform bound of Lemma~\ref{lem:uniform-Delta} says that the second differences of \(\RK{\ell}\) along a line are \(O(\varepsilon^2)\), locally uniformly; together with concavity this gives \(C^{1,1}\) regularity, and passing to the limit gives the bound on the second derivative.

    The claim is trivial for \(\ell=0\), so assume \(\ell\neq0\).
    Fix \(\rho^A\in\inter I^{\rho_0^A}_+\) and \(\delta^A\in I^{\rho_0^A}\).
    By Lemma~\ref{lem:principal-ideal}, \(I^{\rho^A+t\delta^A}=I^{\rho^A_0}\), so \(F_{\ell,\rho^A,\delta^A}(t)\) equals the norm of \(\ell\) in the dual of the AOU space \(I^{\rho^A+t\delta^A}\), and \(F_{\ell,\rho^A,\delta^A}(t)>0\) since \(\ell\neq 0\).
    Fix any compact interval \([t_-,t_+]\) in the domain.
    Since the domain is an open interval, for sufficiently small \(\varepsilon_0>0\) we have, for all \(t\in[t_-,t_+]\),
    \[
        \begin{aligned}
            \rho^A+(t\pm\varepsilon_0)\delta^A
            \in\inter I^{\rho_0^A}_+,
            \qquad \varepsilon_0\delta^A
            \in[-(\rho^A+t\delta^A),\rho^A+t\delta^A].
        \end{aligned}
    \]
    By monotonicity and positive homogeneity of \(\RK{\ell}\) and the definition of the order unit norm,
    \[
        F_{\ell,\rho^A,\delta^A}(t)\leq \RK{\ell}(\rho_0^A)\norm{\rho^A+t\delta^A}_{\rho_0^A},
    \]
    so \(F_{\ell,\rho^A,\delta^A}\) is bounded on this interval.

    Fix
    \[
        C>-\frac{F_{\delta^B,b,h}(0)}{F_{\delta^B,b,h}''(0)}
    \]
    and take \(t_*\) as in Lemma~\ref{lem:uniform-Delta}.
    Using the evenness of \(\Delta\) and applying
    \eqref{eq:uniform-Delta} to
    \(\ell,\rho^A+t\delta^A,\varepsilon_0\delta^A\), we get, for \(0<|\varepsilon|<\varepsilon_0t_*\),
    \[
        \begin{aligned}
            0
            &\leq 2F_{\ell,\rho^A,\delta^A}(t)
                  -F_{\ell,\rho^A,\delta^A}(t+\varepsilon)
                  -F_{\ell,\rho^A,\delta^A}(t-\varepsilon)\\
            &=2F_{\ell,\rho^A,\delta^A}(t)
              \Delta_{\ell,\rho^A+t\delta^A,\varepsilon_0\delta^A}
              (\varepsilon/\varepsilon_0)\\
            &\leq\frac{C}{\varepsilon_0^2}
                  F_{\ell,\rho^A,\delta^A}(t)\varepsilon^2,
        \end{aligned}
    \]
    where the first inequality is the concavity of \(\RK{\ell}\).
    Hence, setting
    \[
        C_1\coloneqq
        \frac{C}{\varepsilon_0^2}\RK{\ell}(\rho_0^A)
        \max_{t\in[t_-,t_+]}\norm{\rho^A+t\delta^A}_{\rho_0^A},
    \]
    we have for all \(t\) in the interval
    \begin{equation}\label{eq:line-second-difference}
        0\leq
        2F_{\ell,\rho^A,\delta^A}(t)
        -F_{\ell,\rho^A,\delta^A}(t+\varepsilon)
        -F_{\ell,\rho^A,\delta^A}(t-\varepsilon)
        \leq C_1\varepsilon^2 .
    \end{equation}

    Next, by Proposition~\ref{prop:base-norm}, choose for each \(t\)
    \(\ell_{+,t},\ell_{-,t}\in (I^{\rho_0^A})^*_+\) with
    \[
        \begin{aligned}
            \ell&=\ell_{+,t}-\ell_{-,t},\\
            (\ell_{+,t}+\ell_{-,t})(\rho^A+t\delta^A)
            &=F_{\ell,\rho^A,\delta^A}(t).
        \end{aligned}
    \]
    By the same proposition,
    \[
        \begin{aligned}
            F_{\ell,\rho^A,\delta^A}(t+\varepsilon)
            &\leq(\ell_{+,t}+\ell_{-,t})(\rho^A+(t+\varepsilon)\delta^A)\\
            &=F_{\ell,\rho^A,\delta^A}(t)
              +\varepsilon(\ell_{+,t}+\ell_{-,t})(\delta^A).
        \end{aligned}
    \]
    Hence \(F_{\ell,\rho^A,\delta^A}(t)\pm\varepsilon(\ell_{+,t}+\ell_{-,t})(\delta^A)-F_{\ell,\rho^A,\delta^A}(t\pm\varepsilon)\) is nonnegative for both signs, and their sum equals the middle expression in \eqref{eq:line-second-difference}; so each is at most \(C_1\varepsilon^2\):
    \[
        0\leq
        F_{\ell,\rho^A,\delta^A}(t)
        \pm\varepsilon(\ell_{+,t}+\ell_{-,t})(\delta^A)
        -F_{\ell,\rho^A,\delta^A}(t\pm\varepsilon)
        \leq C_1\varepsilon^2 .
    \]
    Therefore
    \[
        \left|
            \frac{F_{\ell,\rho^A,\delta^A}(t+\varepsilon)-F_{\ell,\rho^A,\delta^A}(t)}
                 {\varepsilon}
            -(\ell_{+,t}+\ell_{-,t})(\delta^A)
        \right|
        \leq C_1|\varepsilon| .
    \]
    Letting \(\varepsilon\to0\), \(F_{\ell,\rho^A,\delta^A}\) is differentiable with
    \[
        F_{\ell,\rho^A,\delta^A}'(t)=(\ell_{+,t}+\ell_{-,t})(\delta^A),
    \]
    and the estimate above reads
    \begin{equation}\label{eq:line-quadratic-remainder}
        0\leq
        F_{\ell,\rho^A,\delta^A}(t)
        +\varepsilon F_{\ell,\rho^A,\delta^A}'(t)
        -F_{\ell,\rho^A,\delta^A}(t+\varepsilon)
        \leq C_1\varepsilon^2 .
    \end{equation}

    Let \(t\in(t_-,t_+)\) and take \(\varepsilon\) with \(t+\varepsilon\in[t_-,t_+]\).
    Applying \eqref{eq:line-quadratic-remainder} to
    \((t,\varepsilon)\) and \((t+\varepsilon,-\varepsilon)\)
    and adding,
    \[
        0\leq
        \varepsilon\bigl(
            F_{\ell,\rho^A,\delta^A}'(t)-F_{\ell,\rho^A,\delta^A}'(t+\varepsilon)
        \bigr)
        \leq2C_1\varepsilon^2 .
    \]
    Hence, for sufficiently close points,
    \[
        |F_{\ell,\rho^A,\delta^A}'(t+\varepsilon)-F_{\ell,\rho^A,\delta^A}'(t)|
        \leq2C_1|\varepsilon|,
    \]
    and the derivative is locally Lipschitz continuous.
    Since \([t_-,t_+]\) was arbitrary,
    \(F_{\ell,\rho^A,\delta^A}\) is \(C^{1,1}_{\mathrm{loc}}\).

    Finally, let \(\delta^A\in[-\rho^A,\rho^A]\) and suppose
    \(F_{\ell,\rho^A,\delta^A}''(0)\) exists.
    By the second-order expansion,
    \[
        \begin{aligned}
            F_{\ell,\rho^A,\delta^A}(t)+F_{\ell,\rho^A,\delta^A}(-t)
            &=2F_{\ell,\rho^A,\delta^A}(0)
            +F_{\ell,\rho^A,\delta^A}''(0)t^2+o(t^2).
        \end{aligned}
    \]
    Therefore
    \[
        \begin{aligned}
            \frac{2}{t^2}\Delta_{\ell,\rho^A,\delta^A}(t)
            &=\frac{
                2F_{\ell,\rho^A,\delta^A}(0)
                -F_{\ell,\rho^A,\delta^A}(t)-F_{\ell,\rho^A,\delta^A}(-t)
            }{t^2F_{\ell,\rho^A,\delta^A}(0)}\\
            &\longrightarrow
            -\frac{F_{\ell,\rho^A,\delta^A}''(0)}{F_{\ell,\rho^A,\delta^A}(0)}
            \qquad(t\downarrow0).
        \end{aligned}
    \]
    By Lemma~\ref{lem:uniform-Delta}, \eqref{eq:uniform-Delta} holds for every
    \[
        C>-\frac{F_{\delta^B,b,h}(0)}{F_{\delta^B,b,h}''(0)},
    \]
    so this limit is at most
    \(-F_{\delta^B,b,h}(0)/F_{\delta^B,b,h}''(0)\).
    Multiplying by \(F_{\ell,\rho^A,\delta^A}(0)=\RK{\ell}(\rho^A)>0\) gives
    \eqref{eq:second-derivative-bound}.
\end{proof}

Along exponential curves on the \(\mathcal A\) side, the curvature bound of Lemma~\ref{lem:regularity-from-Delta} becomes the following differential inequality.
\begin{lem}\label{lem:exp-diff-ineq}
    Assume \eqref{assumption}, fix a curved triple \((\delta^B,b,h)\) (Definition~\ref{def:curved-triple}) on the \(\mathcal B\) side, and let \(\rho_0^A\) be as in Lemma~\ref{lem:Delta}.
    For \(\ell\in(I^{\rho_0^A})^*\) and \(\rho_1^A,\rho_2^A\in I^{\rho_0^A}_+\) with \(\rho_1^A+\rho_2^A\in\inter I^{\rho_0^A}_+\),
    \(G_{\ell,\rho_1^A,\rho_2^A}\) is \(C^{1,1}_{\mathrm{loc}}\), and for almost every \(z\in\R\),
    \begin{equation}\label{eq:exponential-differential-inequality}
        G_{\ell,\rho_1^A,\rho_2^A}''(z)
        \geq \left(1+\frac{F_{\delta^B,b,h}(0)}{F_{\delta^B,b,h}''(0)}\right)G_{\ell,\rho_1^A,\rho_2^A}(z).
    \end{equation}
\end{lem}

\begin{proof}
    By Lemma~\ref{lem:regularity-from-Delta} and the expression of \(G\) in terms of \(F\) given after Definition~\ref{def:f-G}, \(G_{\ell,\rho_1^A,\rho_2^A}\) is
    \(C^{1,1}_{\mathrm{loc}}\);
    in particular \(G_{\ell,\rho_1^A,\rho_2^A}''(z)\) exists almost everywhere.

    Fix \(z\) at which \(G_{\ell,\rho_1^A,\rho_2^A}''(z)\) exists, and set
    \(v\coloneqq e^z\rho_1^A+e^{-z}\rho_2^A\in \inter I^{\rho^A_0}_+\) and \(u\coloneqq e^z\rho_1^A-e^{-z}\rho_2^A\in [-v,v]\).
    Applying Lemma~\ref{lem:exp-identity} with \(V=I^{\rho_0^A}\), \(F_{\ell,v,u}''(0)\) exists and
    \(F_{\ell,v,u}''(0)=G_{\ell,\rho_1^A,\rho_2^A}''(z)-G_{\ell,\rho_1^A,\rho_2^A}(z)\).
    On the other hand, Lemma~\ref{lem:regularity-from-Delta} gives
    \[
        F_{\ell,v,u}''(0)
        \geq \frac{F_{\delta^B,b,h}(0)}{F_{\delta^B,b,h}''(0)}\RK{\ell}(v)
        =\frac{F_{\delta^B,b,h}(0)}{F_{\delta^B,b,h}''(0)}G_{\ell,\rho_1^A,\rho_2^A}(z).
    \]
    Combining these gives \eqref{eq:exponential-differential-inequality}.
\end{proof}

\begin{lem}\label{lem:second-derivative-coefficient}
    Assume \eqref{assumption}.
    For \(\delta^B\in B^*\), \(b\in\inter B_+\) and \(h\in[-b,b]\) such that \(F_{\delta^B,b,h}''(0)\) exists, we have
    \begin{equation}\label{eq:sharp-second-derivative-bound}
        -F_{\delta^B,b,h}''(0)\leq F_{\delta^B,b,h}(0).
    \end{equation}
    The same holds with \(\mathcal A\) and \(\mathcal B\) exchanged.
\end{lem}

\begin{proof}
    Suppose that \(-F''>F\) at some point on the \(\mathcal B\) side.
    Then Lemma~\ref{lem:exp-diff-ineq} says that every RK modulus on the \(\mathcal A\) side satisfies \(G''\geq cG\) with \(c>0\) along exponential curves, so it is convex and grows at least linearly in one of the two directions.
    On the other hand, since \(\mathcal A\) is non-classical, some RK modulus on the \(\mathcal A\) side has a negative second derivative at some point.
    Applying Lemma~\ref{lem:two-point-decomposition} there and rescaling the functional obtained, we construct functions \(G_\varepsilon\) of this form such that \(G_\varepsilon(\pm r_\varepsilon)\) is bounded with \(r_\varepsilon\to\infty\) while \(G_\varepsilon(0)\) is bounded away from \(0\), which is impossible.

    If \(F_{\delta^B,b,h}''(0)\geq0\), the claim follows from
    \[
        -F_{\delta^B,b,h}''(0)
        \leq0\leq F_{\delta^B,b,h}(0).
    \]

    Consider the case \(F_{\delta^B,b,h}''(0)<0\).
    Then \(\delta^B\neq0\).
    Since \(b\in\inter B_+\), there is \(p>0\) with \(b\geq p\1_B\), and
    \[
        F_{\delta^B,b,h}(0)=\RK{\delta^B}(b)\geq p\RK{\delta^B}(\1_B)=p\norm{\delta^B}>0 .
    \]
    Hence \((\delta^B,b,h)\) is a curved triple.

    Take \(\rho_0^A\) as in Lemma~\ref{lem:Delta}.
    Suppose, for contradiction, that
    \[
        -F_{\delta^B,b,h}''(0)>F_{\delta^B,b,h}(0).
    \]
    Since \(F_{\delta^B,b,h}''(0)<0\), this means
    \begin{equation}\label{eq:positive-curve-coefficient}
        1+\frac{F_{\delta^B,b,h}(0)}{F_{\delta^B,b,h}''(0)}>0 .
    \end{equation}

    Next, regard \(a_0\in A\) (the element \(v_0\) of Lemma~\ref{lem:Delta} for \(\mathcal V=\mathcal A\)) as an element of
    \((I^{\rho_0^A})^*\).
    For \(\delta_0^A\) of the same lemma,
    \[
        \Delta_{a_0,\rho_0^A,\delta_0^A}(\tfrac12)>0,
    \]
    and \(\rho_0^A\pm\tfrac12\delta_0^A\geq \frac{1}{2}\rho_0^A\) gives \(\rho_0^A\pm\tfrac12\delta_0^A\in \inter I^{\rho_0^A}_+\).
    Since Lemma~\ref{lem:regularity-from-Delta} provides the
    \(C^{1,1}_{\mathrm{loc}}\) property along lines,
    Lemma~\ref{lem:negative-second-derivative} applies,
    and there are
    \[
        \rho^A\in\inter I^{\rho_0^A}_+,
        \qquad
        \delta^A\in[-\rho^A,\rho^A]
    \]
    with
    \[
        F_{a_0,\rho^A,\delta^A}(0)>0,
        \qquad
        F_{a_0,\rho^A,\delta^A}''(0)<0 .
    \]

    Apply Lemma~\ref{lem:two-point-decomposition} to the
    AOU space \(I^{\rho_0^A}\) and \(a_0,\rho^A,\delta^A\),
    and denote the three functionals obtained there by
    \(\ell_{+,\varepsilon},\ell_{-,\varepsilon},
    \ell_{0,\varepsilon}\in(I^{\rho_0^A})^*\).
    They satisfy
    \[
        a_0=\ell_{+,\varepsilon}-\ell_{-,\varepsilon},
        \qquad
        \ell_{+,\varepsilon},\ell_{-,\varepsilon}
        \geq\ell_{0,\varepsilon},-\ell_{0,\varepsilon}.
    \]
    With
    \[
        M_\varepsilon
        \coloneqq(\ell_{+,\varepsilon}+\ell_{-,\varepsilon})(\rho^A),
    \]
    Lemma~\ref{lem:two-point-decomposition} gives
    \begin{equation}\label{eq:ideal-two-point-expansions}
        \begin{aligned}
            M_\varepsilon
            &=F_{a_0,\rho^A,\delta^A}(0)
              -\tfrac12 F_{a_0,\rho^A,\delta^A}''(0)\varepsilon^2
              +o(\varepsilon^2),\\
            2\ell_{0,\varepsilon}(\delta^A)
            &=F_{a_0,\rho^A,\delta^A}''(0)\varepsilon
              +o(\varepsilon).
        \end{aligned}
    \end{equation}
    Set
    \[
        \ell_\varepsilon\coloneqq\ell_{0,\varepsilon}/\varepsilon .
    \]

    By the definition of \(\RK{a_0}(\rho^A)\), we can choose
    \(\rho_{1,\varepsilon}^A,\rho_{2,\varepsilon}^A
    \in I^{\rho_0^A}_+\) with
    \[
        \begin{aligned}
            \rho_{1,\varepsilon}^A+\rho_{2,\varepsilon}^A
            &=\rho^A,\\
            a_0(\rho_{2,\varepsilon}^A-\rho_{1,\varepsilon}^A)
            &\geq F_{a_0,\rho^A,\delta^A}(0)-\varepsilon^2,
        \end{aligned}
    \]
    using that every element of \([-\rho^A,\rho^A]\) is the difference of two positive elements with sum \(\rho^A\).
    Since \(a_0=\ell_{+,\varepsilon}-\ell_{-,\varepsilon}\),
    \[
            \ell_{+,\varepsilon}(\rho_{1,\varepsilon}^A)+\ell_{-,\varepsilon}(\rho_{2,\varepsilon}^A)
            =\tfrac12\bigl(M_\varepsilon-a_0(\rho_{2,\varepsilon}^A-\rho_{1,\varepsilon}^A)\bigr)
            =O(\varepsilon^2).
    \]
    Since \(0\leq\ell_{+,\varepsilon}(\rho_{1,\varepsilon}^A),\,\ell_{-,\varepsilon}(\rho_{2,\varepsilon}^A)\), each of them is \(O(\varepsilon^2)\).
    Moreover,
    \[
        \begin{aligned}
            0&\leq \ell_{+,\varepsilon}(\rho_{2,\varepsilon}^A)\leq \ell_{+,\varepsilon}(\rho^A)\leq M_\varepsilon=O(1),\\
            0&\leq \ell_{-,\varepsilon}(\rho_{1,\varepsilon}^A)\leq \ell_{-,\varepsilon}(\rho^A)\leq M_\varepsilon=O(1).
        \end{aligned}
    \]

    Consider the function and the length
    \[
        \begin{aligned}
            G_\varepsilon(z)
            &\coloneqq
            G_{\ell_\varepsilon,
              \rho_{1,\varepsilon}^A,\rho_{2,\varepsilon}^A}(z),\\
            r_\varepsilon&\coloneqq\log(1/\varepsilon).
        \end{aligned}
    \]
    Since \(\ell_{+,\varepsilon},\ell_{-,\varepsilon}
    \geq\pm\ell_{0,\varepsilon}\),
    for every \(\rho\in\inter I^{\rho^A_0}_+\),
    \[
        \RK{\ell_\varepsilon}(\rho)
        \leq\varepsilon^{-1}\ell_{+,\varepsilon}(\rho),
        \qquad
        \RK{\ell_\varepsilon}(\rho)
        \leq\varepsilon^{-1}\ell_{-,\varepsilon}(\rho);
    \]
    this follows from Proposition~\ref{prop:base-norm} using the positive decompositions given by
    \((\ell_{\pm,\varepsilon}+\ell_{0,\varepsilon})/(2\varepsilon)\) and
    \((\ell_{\pm,\varepsilon}-\ell_{0,\varepsilon})/(2\varepsilon)\).
    Therefore
    \begin{equation}\label{eq:bounded-curve-endpoints}
        \begin{aligned}
            G_\varepsilon(r_\varepsilon)
            &\leq
            \frac{\ell_{+,\varepsilon}(\rho_{1,\varepsilon}^A)}
                 {\varepsilon^2}
            +\ell_{+,\varepsilon}(\rho_{2,\varepsilon}^A)
            =O(1),\\
            G_\varepsilon(-r_\varepsilon)
            &\leq
            \ell_{-,\varepsilon}(\rho_{1,\varepsilon}^A)
            +\frac{\ell_{-,\varepsilon}(\rho_{2,\varepsilon}^A)}
                  {\varepsilon^2}
            =O(1).
        \end{aligned}
    \end{equation}
    Moreover, by \eqref{eq:ideal-two-point-expansions},
    \[
        \ell_\varepsilon(-\delta^A)
        \longrightarrow-\tfrac12F_{a_0,\rho^A,\delta^A}''(0)>0,
    \]
    and since
    \(-\delta^A\in[-\rho^A,\rho^A]\), for sufficiently small \(\varepsilon>0\),
    \begin{equation}\label{eq:positive-curve-center}
        G_\varepsilon(0)
        =\RK{\ell_\varepsilon}(\rho^A)
        \geq\ell_\varepsilon(-\delta^A)
        \geq-\tfrac14F_{a_0,\rho^A,\delta^A}''(0)>0 .
    \end{equation}

    Finally, since \(\rho_{1,\varepsilon}^A+\rho_{2,\varepsilon}^A=\rho^A\in \inter I^{\rho_0^A}_+\), we may apply \eqref{eq:exponential-differential-inequality} of Lemma~\ref{lem:exp-diff-ineq} to \(G_\varepsilon\).
    By \eqref{eq:positive-curve-coefficient} and \(G_\varepsilon\geq0\),
    \(G_\varepsilon''\geq0\) almost everywhere.
    Since \(G_\varepsilon'\) is locally Lipschitz continuous, it is
    absolutely continuous on each compact interval and
    nondecreasing.
    Therefore \(G_\varepsilon\) is convex.

    If \(G_\varepsilon'(0)\geq0\), convexity and
    \eqref{eq:positive-curve-center} give, for \(0\leq z\leq1\),
    \[
        G_\varepsilon(z)
        \geq G_\varepsilon(0)
        \geq-\tfrac14F_{a_0,\rho^A,\delta^A}''(0).
    \]
    Integrating \eqref{eq:exponential-differential-inequality},
    \[
            G_\varepsilon'(1)-G_\varepsilon'(0)
            =\int_0^1G_\varepsilon''(z)\,dz
            \geq
            \left(
                1+\frac{F_{\delta^B,b,h}(0)}{F_{\delta^B,b,h}''(0)}
            \right)
            \left(-\tfrac14F_{a_0,\rho^A,\delta^A}''(0)\right).
    \]
    Taking \(\varepsilon\) so small that \(r_\varepsilon>1\),
    convexity, in the form of the inequality between the function and its tangent line at \(z=1\), gives
    \[
        \begin{aligned}
            G_\varepsilon(r_\varepsilon)
            &\geq
            G_\varepsilon(1)+(r_\varepsilon-1)G_\varepsilon'(1)\\
            &\geq
            \left(
                1+\frac{F_{\delta^B,b,h}(0)}{F_{\delta^B,b,h}''(0)}
            \right)
            \left(-\tfrac14F_{a_0,\rho^A,\delta^A}''(0)\right)
            (r_\varepsilon-1).
        \end{aligned}
    \]
    If \(G_\varepsilon'(0)<0\), the same argument applied to
    \(z\mapsto G_\varepsilon(-z)\) gives the same lower bound for \(G_\varepsilon(-r_\varepsilon)\).
    Hence in either case
    \[
            \max\{G_\varepsilon(r_\varepsilon),
                    G_\varepsilon(-r_\varepsilon)\}
            \geq
            \left(
                1+\frac{F_{\delta^B,b,h}(0)}{F_{\delta^B,b,h}''(0)}
            \right)
            \left(-\tfrac14F_{a_0,\rho^A,\delta^A}''(0)\right)
            (r_\varepsilon-1).
    \]
    The left-hand side is bounded by \eqref{eq:bounded-curve-endpoints}.
    The right-hand side diverges, since both coefficients are positive and
    \(r_\varepsilon\to\infty\) as \(\varepsilon\to 0\).
    This is a contradiction, and \eqref{eq:sharp-second-derivative-bound} holds.
    By the symmetry of \eqref{assumption}, the same argument applies with \(\mathcal A\) and \(\mathcal B\) exchanged.
\end{proof}

\begin{proof}[Proof of Proposition~\ref{prop:exponential-convexity}]
    As noted after Definition~\ref{def:f-G},
    \(G_{\delta^B,b_1,b_2}\) is \(C^{1,1}_{\mathrm{loc}}\);
    in particular its second derivative exists almost everywhere.

    Fix a point \(z\) where \(G_{\delta^B,b_1,b_2}''(z)\) exists, and set
    \(v\coloneqq e^zb_1+e^{-z}b_2\) and \(u\coloneqq e^zb_1-e^{-z}b_2\in[-v,v]\).
    By Lemma~\ref{lem:exp-identity}, \(F_{\delta^B,v,u}''(0)\) exists and
    \(G_{\delta^B,b_1,b_2}''(z)-G_{\delta^B,b_1,b_2}(z)=F_{\delta^B,v,u}''(0)\), so
    Lemma~\ref{lem:second-derivative-coefficient} gives
    \[
            -\bigl(G_{\delta^B,b_1,b_2}''(z)-G_{\delta^B,b_1,b_2}(z)\bigr)
            =-F''_{\delta^B,v,u}(0)
            \leq F_{\delta^B,v,u}(0)
            =G_{\delta^B,b_1,b_2}(z),
    \]
    that is,
    \[
        G_{\delta^B,b_1,b_2}''(z)\geq0
    \]
    almost everywhere.

    Since \(G_{\delta^B,b_1,b_2}'\) is absolutely continuous on each compact interval,
    for all \(z_1<z_2\),
    \[
        G_{\delta^B,b_1,b_2}'(z_2)
        -G_{\delta^B,b_1,b_2}'(z_1)
        =\int_{z_1}^{z_2}G_{\delta^B,b_1,b_2}''(z)\,dz
        \geq0 .
    \]
    Hence the derivative is nondecreasing and
    \(G_{\delta^B,b_1,b_2}\) is convex.

    Since \eqref{assumption} is symmetric under exchanging \(\mathcal A\) and \(\mathcal B\),
    the same argument with the two exchanged gives the conclusion for \(\mathcal A\).
\end{proof}

\subsection{Completion of the proof}\label{subsec:proof-main}
This subsection carries out Step~4 of the outline.
We first show that, under \eqref{assumption} and the non-classicality of \(\mathcal A\) and \(\mathcal B\), sequences of the following kind exist on both sides.
They are used to define the state \(\omega_n\) of rank \(3\) in the proof of Theorem~\ref{thm:rank-three}, given at the end of this subsection.
\begin{lem}\label{lem:quadratic-bound}
    Assume \eqref{assumption}.
    There are \(b\in B_+\) with \(b\geq\1_B\), \(L_B>0\), and sequences
    \[
        b_{1,n},b_{2,n}\in B_+,
        \qquad b_{1,n}+b_{2,n}=b,
        \qquad \delta_n^B\in B^*,
        \qquad \rho_n^B,\sigma_n^B\in B^*_+
    \]
    such that:
    \begin{enumerate}
        \item[(i)] \(G_{\delta_n^B,b_{1,n},b_{2,n}}(z)\to L_B\) for each fixed \(z\in\R\); in particular \(\RK{\delta_n^B}(b)\to L_B\);
        \item[(ii)]
        \begin{equation}\label{eq:main-values}
            \begin{pmatrix}
                \rho_n^B(b_{1,n})&\rho_n^B(b_{2,n})&\delta_n^B(b_{1,n})\\
                \sigma_n^B(b_{1,n})&\sigma_n^B(b_{2,n})&\delta_n^B(b_{2,n})
            \end{pmatrix}
            \longrightarrow
            \begin{pmatrix}
                0&L_B/2&0\\
                L_B/2&0&0
            \end{pmatrix};
        \end{equation}
        \item[(iii)] for all \(n\) and \(b'\in B_+\),
        \begin{equation}\label{eq:quadratic-bound}
            \delta_n^B(b')^2\leq4\rho_n^B(b')\sigma_n^B(b').
        \end{equation}
    \end{enumerate}
    The same holds for \(\mathcal A\).
\end{lem}
For the qubit, the constant sequences \(\rho=\op{1}{1}\), \(\sigma=\op{0}{0}\), \(\delta=\sigma_x\), \(b_1=\op{0}{0}\) and \(b_2=\op{1}{1}\) satisfy (i)--(iii) with \(b=\1_2\) and \(L=2\).

The proof of Lemma~\ref{lem:quadratic-bound} occupies most of this subsection.
We start from a curved triple (Definition~\ref{def:curved-triple}, Lemma~\ref{cor:negative-second-derivative}), rescale it to obtain convex functions on intervals of increasing length that converge to a constant (Lemma~\ref{lem:constant-limit-curves}), and then construct \(\rho_n^B,\sigma_n^B\) from the derivatives \(S_{\delta_n^B}\) along the curves (Lemmas~\ref{lem:weighted-S-comparison} and~\ref{prop:S-decomposition}).

We first confirm the existence of a curved triple; here the non-classicality of \(\mathcal B\) is used.
\begin{lem}\label{cor:negative-second-derivative}
    Assume \eqref{assumption}.
    There is a curved triple \((\delta^B,b,h)\) with \(\delta^B\in B^*\), \(b\in\inter B_+\), \(h\in[-b,b]\) and \(b\geq\1_B\).
\end{lem}

\begin{proof}
    If \(\RK{\delta^B}\) were affine along every half-line \(\1_B+th\) (\(t\geq0\), \(h\in B_+\)), the minimizing decomposition at \(\1_B\) would be the least upper bound of \(0\) and \(\delta^B\); since there is none, \(\RK{\delta^B}\) is not affine along some such half-line, and Lemma~\ref{lem:negative-second-derivative} gives a point where the second derivative is negative.

    By the non-classicality of \(\mathcal B\), \(B^*\) is not a lattice, so there is
    \(\delta^B\in B^*\setminus\{0\}\) such that \(0\) and \(\delta^B\) have no least upper bound.
    By Proposition~\ref{lem:differentiability}, take the decomposition attaining the minimum at \(\1_B\):
    \[
        \delta^B=\rho_{\1_B}^B-\sigma_{\1_B}^B,
        \qquad
        (\rho_{\1_B}^B+\sigma_{\1_B}^B)(\1_B)
        =\RK{\delta^B}(\1_B).
    \]
    Then \(\rho_{\1_B}^B\) is an upper bound of \(0\) and \(\delta^B\).
    Since there is no least upper bound, there is another upper bound
    \(\rho^B\geq0,\delta^B\) with
    \(\rho_{\1_B}^B\not\leq\rho^B\).
    By the definition of \(B^*_+\), there is \(h_0\in B_+\) with
    \[
        \rho^B(h_0)<\rho_{\1_B}^B(h_0).
    \]
    Rescaling \(h_0\) by a positive constant if necessary, we may assume
    \(0\leq h_0\leq\1_B/2\).
    Since \(\1_B+th_0\in\inter B_+\) for \(t>-1\),
    Proposition~\ref{lem:differentiability} shows that
    \(F_{\delta^B,\1_B,h_0}\) is \(C^{1,1}_{\mathrm{loc}}\) on this range and
    \[
        F_{\delta^B,\1_B,h_0}'(0)=S_{\delta^B}(\1_B)(h_0)
             =(\rho_{\1_B}^B+\sigma_{\1_B}^B)(h_0).
    \]
    Setting \(\sigma^B\coloneqq\rho^B-\delta^B\in B^*_+\), we have
    \(\sigma^B-\sigma_{\1_B}^B=\rho^B-\rho_{\1_B}^B\), so
    \[
        F_{\delta^B,\1_B,h_0}'(0)-(\rho^B+\sigma^B)(h_0)
        =2(\rho_{\1_B}^B-\rho^B)(h_0)>0 .
    \]
    On the other hand, by Proposition~\ref{prop:base-norm}, for \(t\geq0\),
    \[
        F_{\delta^B,\1_B,h_0}(t)\leq(\rho^B+\sigma^B)(\1_B)
                  +t(\rho^B+\sigma^B)(h_0).
    \]
    The slope of the right-hand side is smaller than \(F_{\delta^B,\1_B,h_0}'(0)\), so
    for sufficiently large \(T>0\),
    \begin{equation}\label{eq:below-initial-tangent}
        F_{\delta^B,\1_B,h_0}(T)<F_{\delta^B,\1_B,h_0}(0)+TF_{\delta^B,\1_B,h_0}'(0).
    \end{equation}

    By the concavity of \(\RK{\delta^B}\), \(F_{\delta^B,\1_B,h_0}\) is concave.
    If \(F_{\delta^B,\1_B,h_0}(T/2)=(F_{\delta^B,\1_B,h_0}(0)+F_{\delta^B,\1_B,h_0}(T))/2\), then
    concavity forces \(F_{\delta^B,\1_B,h_0}\) to be affine on \([0,T]\), and
    \(F_{\delta^B,\1_B,h_0}(T)=F_{\delta^B,\1_B,h_0}(0)+TF_{\delta^B,\1_B,h_0}'(0)\),
    contradicting \eqref{eq:below-initial-tangent}. Hence
    \[
        F_{\delta^B,\1_B,h_0}(T/2)>\frac{F_{\delta^B,\1_B,h_0}(0)+F_{\delta^B,\1_B,h_0}(T)}{2}.
    \]

    Apply Lemma~\ref{lem:negative-second-derivative} with
    \(V=B\), \(\rho=\delta^B\) and
    \[
        v\coloneqq\1_B+\frac{T}{2}h_0,
        \qquad
        u\coloneqq\frac{T}{2}h_0 .
    \]
    Here \(v-u=\1_B\) and \(v+u=\1_B+Th_0\) are interior points,
    and the inequality above gives \eqref{eq:strict-midpoint}.
    Hence there are
    \[
        b\in\{\1_B+th_0:0<t<T\},
        \qquad h\in[-b,b]
    \]
    with \(F_{\delta^B,b,h}(0)>0\) and
    \[
        F_{\delta^B,b,h}''(0)<0 .
    \]
    Since \(h_0\geq0\), \(b\geq\1_B\).
    Hence \((\delta^B,b,h)\) is a curved triple with \(b\geq\1_B\).
\end{proof}

\begin{lem}\label{lem:constant-limit-curves}
    Assume \eqref{assumption}.
    There are \(b\geq\1_B\), \(L_B>0\) and sequences
    \[
        b_{1,n},b_{2,n}\in B_+,
        \qquad b_{1,n}+b_{2,n}=b,
        \qquad \delta_n^B\in B^*
    \]
    such that:
    \begin{enumerate}
        \item[(i)] for each fixed \(z\in\R\),
    \begin{equation}\label{eq:constant-curve-limit}
        G_{\delta_n^B,b_{1,n},b_{2,n}}(z)\longrightarrow L_B;
    \end{equation}
        \item[(ii)] for each fixed \(z\in\R\),
    \begin{equation}\label{eq:derivative-component-limits}
        \begin{aligned}
            S_{\delta_n^B}(e^zb_{1,n}+e^{-z}b_{2,n})(b_{1,n})
            &\longrightarrow\tfrac12L_Be^{-z},\\
            S_{\delta_n^B}(e^zb_{1,n}+e^{-z}b_{2,n})(b_{2,n})
            &\longrightarrow\tfrac12L_Be^z;
        \end{aligned}
    \end{equation}
        \item[(iii)] \(\norm{\delta_n^B}\) is bounded in \(n\).
    \end{enumerate}
    The same holds for \(\mathcal A\).
\end{lem}

\begin{proof}
    As in the proof of Lemma~\ref{lem:second-derivative-coefficient}, we rescale the functional \(\delta_\varepsilon^B\) of Lemma~\ref{lem:two-point-decomposition}, now on the \(\mathcal B\) side: the functions \(G_{\delta_\varepsilon^B/\varepsilon,b_{1,\varepsilon},b_{2,\varepsilon}}\) obtained below are bounded at \(\pm\log(1/\varepsilon)\) and bounded away from \(0\) at \(z=0\).
    Since they are convex (Proposition~\ref{prop:exponential-convexity}) and \(\log(1/\varepsilon)\to\infty\), a subsequence converges to a positive constant.

    Take \(\delta^B,b,h\) as in Lemma~\ref{cor:negative-second-derivative}.
    By Proposition~\ref{lem:differentiability},
    \(F_{\delta^B,b,h}\) is \(C^1\) near \(0\), so
    Lemma~\ref{lem:two-point-decomposition} applies.
    The resulting
    \(\rho_\varepsilon^B,\sigma_\varepsilon^B,
    \delta_\varepsilon^B,M_\varepsilon\) satisfy
    \[
        \begin{aligned}
            \rho_\varepsilon^B-\sigma_\varepsilon^B&=\delta^B,\\
            \rho_\varepsilon^B,\sigma_\varepsilon^B
             &\geq\delta_\varepsilon^B,-\delta_\varepsilon^B,\\
            M_\varepsilon
            &=(\rho_\varepsilon^B+\sigma_\varepsilon^B)(b)
              =F_{\delta^B,b,h}(0)+O(\varepsilon^2),\\
            2\delta_\varepsilon^B(h)
            &=F_{\delta^B,b,h}''(0)\varepsilon+o(\varepsilon).
        \end{aligned}
    \]

    By the definition of \(\RK{\delta^B}(b)\), choose
    \(b_{1,\varepsilon},b_{2,\varepsilon}\in B_+\) with
    \[
        b_{1,\varepsilon}+b_{2,\varepsilon}=b,
        \qquad
        \delta^B(b_{2,\varepsilon}-b_{1,\varepsilon})
        \geq F_{\delta^B,b,h}(0)-\varepsilon^2 .
    \]
    Then
    \[
        \begin{aligned}
            0\leq\rho_\varepsilon^B(b_{1,\varepsilon})+\sigma_\varepsilon^B(b_{2,\varepsilon})
            =\tfrac12\bigl(M_\varepsilon-\delta^B(b_{2,\varepsilon}-b_{1,\varepsilon})\bigr)
            =O(\varepsilon^2).
        \end{aligned}
    \]
    Since \(\rho_\varepsilon^B(b_{1,\varepsilon})\) and
    \(\sigma_\varepsilon^B(b_{2,\varepsilon})\) are both nonnegative,
    each is \(O(\varepsilon^2)\).
    Moreover,
    \[
        \begin{aligned}
            0&\leq\rho_\varepsilon^B(b_{2,\varepsilon})
               \leq\rho_\varepsilon^B(b)
               \leq M_\varepsilon=O(1),\\
            0&\leq\sigma_\varepsilon^B(b_{1,\varepsilon})
               \leq\sigma_\varepsilon^B(b)
               \leq M_\varepsilon=O(1).
        \end{aligned}
    \]

    Set \(r_\varepsilon\coloneqq\log(1/\varepsilon)\).
    By the same estimate via positive decompositions as in \eqref{eq:bounded-curve-endpoints},
    \[
        \begin{aligned}
            G_{\delta_\varepsilon^B/\varepsilon,
              b_{1,\varepsilon},b_{2,\varepsilon}}(r_\varepsilon)
            &\leq
            \frac{\rho_\varepsilon^B(b_{1,\varepsilon})}{\varepsilon^2}
            +\rho_\varepsilon^B(b_{2,\varepsilon})=O(1),\\
            G_{\delta_\varepsilon^B/\varepsilon,
              b_{1,\varepsilon},b_{2,\varepsilon}}(-r_\varepsilon)
            &\leq
            \sigma_\varepsilon^B(b_{1,\varepsilon})
            +\frac{\sigma_\varepsilon^B(b_{2,\varepsilon})}{\varepsilon^2}
            =O(1).
        \end{aligned}
    \]
    Furthermore, since \(-h\in[-b,b]\) and
    \(-\delta_\varepsilon^B(h)/\varepsilon
    \to-\tfrac12F_{\delta^B,b,h}''(0)>0\),
    for sufficiently small \(\varepsilon>0\),
    \[
            G_{\delta_\varepsilon^B/\varepsilon,
              b_{1,\varepsilon},b_{2,\varepsilon}}(0)
            =\RK{\delta_\varepsilon^B/\varepsilon}(b)
            \geq-\frac{\delta_\varepsilon^B(h)}{\varepsilon}
             \geq-\tfrac14F_{\delta^B,b,h}''(0)>0 .
    \]

    Hence, choosing sufficiently small \(\varepsilon_n\downarrow0\) and setting
    \[
        b_{i,n}\coloneqq b_{i,\varepsilon_n},
        \qquad
        \delta_n^B\coloneqq\delta_{\varepsilon_n}^B/\varepsilon_n,
        \qquad
        r_n\coloneqq r_{\varepsilon_n},
    \]
    there is \(C>0\) such that for all \(n\)
    \[
        \begin{aligned}
            G_{\delta_n^B,b_{1,n},b_{2,n}}(\pm r_n)&\leq C,\\
            G_{\delta_n^B,b_{1,n},b_{2,n}}(0)
            &\geq-\tfrac14F_{\delta^B,b,h}''(0)>0,
        \end{aligned}
    \]
    and \(r_n\to\infty\).
    By convexity (Proposition~\ref{prop:exponential-convexity}),
    \[
        G_{\delta_n^B,b_{1,n},b_{2,n}}(0)
        \leq\tfrac12\bigl(
            G_{\delta_n^B,b_{1,n},b_{2,n}}(-r_n)
            +G_{\delta_n^B,b_{1,n},b_{2,n}}(r_n)
        \bigr)
        \leq C .
    \]
    Thus the sequence \(G_{\delta_n^B,b_{1,n},b_{2,n}}(0)\) is bounded.
    Passing to a convergent subsequence (not relabelled), we get, for some \(L_B>0\),
    \[
        G_{\delta_n^B,b_{1,n},b_{2,n}}(0)\longrightarrow L_B .
    \]

    We next show, for this subsequence,
    \begin{equation}\label{eq:curve-center-difference}
        \left|
            G_{\delta_n^B,b_{1,n},b_{2,n}}(z)
            -G_{\delta_n^B,b_{1,n},b_{2,n}}(0)
        \right|
        \leq\frac{C|z|}{r_n}
        \qquad(|z|\leq r_n).
    \end{equation}
    For \(0\leq z\leq r_n\),
    \(z=(1-z/r_n)0+(z/r_n)r_n\) and convexity give
    \[
            G_{\delta_n^B,b_{1,n},b_{2,n}}(z)-G_{\delta_n^B,b_{1,n},b_{2,n}}(0)
            \leq\frac{z}{r_n}\bigl(G_{\delta_n^B,b_{1,n},b_{2,n}}(r_n)-G_{\delta_n^B,b_{1,n},b_{2,n}}(0)\bigr)
            \leq\frac{Cz}{r_n}.
    \]
    Moreover,
    \[
        0=\frac{z}{r_n+z}(-r_n)+\frac{r_n}{r_n+z}z
    \]
    and convexity give
    \[
            G_{\delta_n^B,b_{1,n},b_{2,n}}(0)
            \leq\frac{z}{r_n+z}G_{\delta_n^B,b_{1,n},b_{2,n}}(-r_n)+\frac{r_n}{r_n+z}G_{\delta_n^B,b_{1,n},b_{2,n}}(z).
    \]
    Multiplying by \(r_n+z\), rearranging and dividing by \(r_n\),
    \[
            G_{\delta_n^B,b_{1,n},b_{2,n}}(0)-G_{\delta_n^B,b_{1,n},b_{2,n}}(z)
            \leq\frac{z}{r_n}\bigl(G_{\delta_n^B,b_{1,n},b_{2,n}}(-r_n)-G_{\delta_n^B,b_{1,n},b_{2,n}}(0)\bigr)
            \leq\frac{Cz}{r_n}.
    \]
    This gives \eqref{eq:curve-center-difference} for \(0\leq z\leq r_n\).
    For \(-r_n\leq z<0\), apply the two computations above to \(z\mapsto G_{\delta_n^B,b_{1,n},b_{2,n}}(-z)\).
    Since \(r_n\to \infty\), for every \(z\) the estimate applies for all sufficiently large \(n\),
    and \(C|z|/r_n\to 0\) gives \eqref{eq:constant-curve-limit} for every \(z\).

    By Proposition~\ref{lem:differentiability}, \(\RK{\delta_n^B}\) is Fr\'echet differentiable at interior points,
    so \(G_{\delta_n^B,b_{1,n},b_{2,n}}\) is differentiable.
    Since this convex function lies above its tangent line at \(z\), evaluating at \(z-1\) and \(z+1\) gives
    \[
            G_{\delta_n^B,b_{1,n},b_{2,n}}(z)-G_{\delta_n^B,b_{1,n},b_{2,n}}(z-1)
            \leq G_{\delta_n^B,b_{1,n},b_{2,n}}'(z)
            \leq G_{\delta_n^B,b_{1,n},b_{2,n}}(z+1)-G_{\delta_n^B,b_{1,n},b_{2,n}}(z).
    \]
    Both sides tend to \(0\) by \eqref{eq:constant-curve-limit}, so
    \begin{equation}\label{eq:curve-derivative-limit}
        G_{\delta_n^B,b_{1,n},b_{2,n}}'(z)\longrightarrow0 .
    \end{equation}

    By \(d\RK{\delta_n^B}=S_{\delta_n^B}\) (Proposition~\ref{lem:differentiability}) and the chain rule,
    \[
            G_{\delta_n^B,b_{1,n},b_{2,n}}'(z)
            =e^z S_{\delta_n^B}(e^zb_{1,n}+e^{-z}b_{2,n})(b_{1,n})-e^{-z}S_{\delta_n^B}(e^zb_{1,n}+e^{-z}b_{2,n})(b_{2,n}).
    \]
    Moreover, by the definition of \(S_{\delta_n^B}\),
    \(S_{\delta_n^B}(b')(b')=\RK{\delta_n^B}(b')\), so
    \[
            G_{\delta_n^B,b_{1,n},b_{2,n}}(z)
            =e^z S_{\delta_n^B}(e^zb_{1,n}+e^{-z}b_{2,n})(b_{1,n})+e^{-z}S_{\delta_n^B}(e^zb_{1,n}+e^{-z}b_{2,n})(b_{2,n}).
    \]
    Adding and subtracting these and using
    \eqref{eq:constant-curve-limit} and \eqref{eq:curve-derivative-limit},
    \[
        \begin{aligned}
            2e^z S_{\delta_n^B}(e^zb_{1,n}+e^{-z}b_{2,n})(b_{1,n})
            &\longrightarrow L_B,\\
            2e^{-z}S_{\delta_n^B}(e^zb_{1,n}+e^{-z}b_{2,n})(b_{2,n})
            &\longrightarrow L_B,
        \end{aligned}
    \]
    which is \eqref{eq:derivative-component-limits}.

    Finally, \(b\geq\1_B\) and the monotonicity of \(\RK{\delta_n^B}\) give
    \[
        \norm{\delta_n^B}
        =\RK{\delta_n^B}(\1_B)
        \leq \RK{\delta_n^B}(b)
        =G_{\delta_n^B,b_{1,n},b_{2,n}}(0)
        \leq C .
    \]
    Exchanging \(\mathcal A\) and \(\mathcal B\) gives the same conclusion for \(\mathcal A\).
\end{proof}

\begin{lem}\label{lem:weighted-S-comparison}
    Assume \eqref{assumption} and take
    \(b,L_B,b_{1,n},b_{2,n},\delta_n^B\) as in Lemma~\ref{lem:constant-limit-curves}.
    For all \(y,z\in\R\) there is a sequence \(\sigma_n^B\in B^*_+\) with \(\norm{\sigma_n^B}\longrightarrow0\) such that,
    for all \(n\),
    \begin{equation}\label{eq:weighted-S-comparison}
        S_{\delta_n^B}(e^yb_{1,n}+e^{-y}b_{2,n})
        \leq e^{|z-y|}S_{\delta_n^B}(e^zb_{1,n}+e^{-z}b_{2,n})+\sigma_n^B .
    \end{equation}
    The same holds for \(\mathcal A\).
\end{lem}

\begin{proof}
    We perturb the curve in the direction of an arbitrary effect \(b_n'\) and use convexity of the perturbed curve between three points \(w<y<z\).
    Since the unperturbed curves are asymptotically constant, the perturbation terms, which are the values of \(S_{\delta_n^B}\) at \(b_n'\), must satisfy the claimed inequality up to errors that vanish when \(w\to-\infty\).

    We first treat the case \(y<z\).
    By Lemma~\ref{lem:positive-correction}, it suffices to show that, for every sequence
    \(b_n'\in[0,\1_B]\),
    \begin{equation}\label{eq:weighted-S-evaluation-limit}
        \limsup_{n\to\infty}\Bigl(
            e^y S_{\delta_n^B}(e^yb_{1,n}+e^{-y}b_{2,n})(b_n')
            -e^z S_{\delta_n^B}(e^zb_{1,n}+e^{-z}b_{2,n})(b_n')
        \Bigr)\leq0 .
    \end{equation}
    Indeed, once this is shown, Lemma~\ref{lem:positive-correction} applied to the sequence
    \(e^zS_{\delta_n^B}(e^zb_{1,n}+e^{-z}b_{2,n})-e^yS_{\delta_n^B}(e^yb_{1,n}+e^{-y}b_{2,n})\in B^*\) gives
    \(\sigma_n'^B\in B^*_+\) with \(\norm{\sigma_n'^B}\to0\) and
    \(e^zS_{\delta_n^B}(e^zb_{1,n}+e^{-z}b_{2,n})-e^yS_{\delta_n^B}(e^yb_{1,n}+e^{-y}b_{2,n})+\sigma_n'^B\in B^*_+\);
    setting \(\sigma_n^B\coloneqq e^{-y}\sigma_n'^B\) and using \(e^{z-y}=e^{|z-y|}\) gives \eqref{eq:weighted-S-comparison}.

    Let \(0<\tau\leq1\).
    Since \(b_{1,n}+\tau b_n'\geq0\), \(b_{2,n}\geq0\), and their sum satisfies \(b_{1,n}+\tau b_n'+b_{2,n}\geq b\geq\1_B\), hence lies in \(\inter B_+\), Proposition~\ref{prop:exponential-convexity} shows that \(G_{\delta_n^B,b_{1,n}+\tau b_n',b_{2,n}}\) is convex.

    For each fixed \(t\in\R\),
    \[
        \begin{aligned}
            e^{-|t|}\1_B
            \leq e^tb_{1,n}+e^{-t}b_{2,n}
            \leq e^t(b_{1,n}+\tau b_n')+e^{-t}b_{2,n}
            \leq e^{|t|}(\norm{b}+1)\1_B .
        \end{aligned}
    \]
    Moreover, \(\norm{\delta_n^B}\) is bounded by Lemma~\ref{lem:constant-limit-curves}.
    Hence, by \eqref{eq:F-remainder} of Lemma~\ref{lem:uniform-estimates} and \(\norm{b'_n}\leq1\), there is \(C_t>0\), independent of \(n\), \(b_n'\) and \(\tau\), with
    \begin{equation}\label{eq:uniform-perturbed-curve}
            0\leq G_{\delta_n^B,b_{1,n},b_{2,n}}(t)+\tau e^t S_{\delta_n^B}(e^tb_{1,n}+e^{-t}b_{2,n})(b_n')-G_{\delta_n^B,b_{1,n}+\tau b_n',b_{2,n}}(t)
            \leq C_t\tau^2 .
    \end{equation}

    Take \(w<\min\{y,0\}\) and set
    \[
        \lambda\coloneqq\frac{z-y}{z-w}\in(0,1),
    \]
    so that \(y=\lambda w+(1-\lambda)z\).
    By the convexity obtained above,
    \[
        G_{\delta_n^B,b_{1,n}+\tau b_n',b_{2,n}}(y)
        \leq\lambda G_{\delta_n^B,b_{1,n}+\tau b_n',b_{2,n}}(w)
        +(1-\lambda)G_{\delta_n^B,b_{1,n}+\tau b_n',b_{2,n}}(z).
    \]
    Substituting the lower estimate of \eqref{eq:uniform-perturbed-curve} on the left and the upper estimate on the right,
    \[
        \begin{aligned}
            &G_{\delta_n^B,b_{1,n},b_{2,n}}(y)+\tau e^yS_{\delta_n^B}(e^yb_{1,n}+e^{-y}b_{2,n})(b_n')-C_y\tau^2\\
            &\quad\leq\lambda G_{\delta_n^B,b_{1,n},b_{2,n}}(w)+(1-\lambda)G_{\delta_n^B,b_{1,n},b_{2,n}}(z)\\
            &\qquad\quad+\tau\lambda e^wS_{\delta_n^B}(e^wb_{1,n}+e^{-w}b_{2,n})(b_n')+\tau(1-\lambda)e^zS_{\delta_n^B}(e^zb_{1,n}+e^{-z}b_{2,n})(b_n').
        \end{aligned}
    \]
    Dividing by \(\tau\) and subtracting \(e^z S_{\delta_n^B}(e^zb_{1,n}+e^{-z}b_{2,n})(b_n')\) from both sides,
    \[
        \begin{aligned}
            &e^yS_{\delta_n^B}(e^yb_{1,n}+e^{-y}b_{2,n})(b_n')-e^zS_{\delta_n^B}(e^zb_{1,n}+e^{-z}b_{2,n})(b_n')\\
            &\quad\leq\lambda \qty(e^wS_{\delta_n^B}(e^wb_{1,n}+e^{-w}b_{2,n})(b_n')-e^zS_{\delta_n^B}(e^zb_{1,n}+e^{-z}b_{2,n})(b_n'))\\
            &\qquad\quad+\frac{1}{\tau}\qty(\lambda G_{\delta_n^B,b_{1,n},b_{2,n}}(w)+(1-\lambda)G_{\delta_n^B,b_{1,n},b_{2,n}}(z)-G_{\delta_n^B,b_{1,n},b_{2,n}}(y))+C_y\tau\\
            &\quad\leq\lambda e^wS_{\delta_n^B}(e^wb_{1,n}+e^{-w}b_{2,n})(b_n')\\
            &\qquad\quad+\frac{1}{\tau}\qty(\lambda G_{\delta_n^B,b_{1,n},b_{2,n}}(w)+(1-\lambda)G_{\delta_n^B,b_{1,n},b_{2,n}}(z)-G_{\delta_n^B,b_{1,n},b_{2,n}}(y))+C_y\tau .
        \end{aligned}
    \]
    Fixing \(w,\tau\) and letting \(n\to\infty\), \eqref{eq:constant-curve-limit} gives
    \[
        \lambda G_{\delta_n^B,b_{1,n},b_{2,n}}(w)+(1-\lambda)G_{\delta_n^B,b_{1,n},b_{2,n}}(z)-G_{\delta_n^B,b_{1,n},b_{2,n}}(y)
        \longrightarrow\lambda L_B+(1-\lambda)L_B-L_B=0,
    \]
    so
    \[
        \begin{aligned}
            &\limsup_{n\to\infty}\Bigl(
                e^y S_{\delta_n^B}(e^yb_{1,n}+e^{-y}b_{2,n})(b_n')
                -e^z S_{\delta_n^B}(e^zb_{1,n}+e^{-z}b_{2,n})(b_n')
            \Bigr)\\
            &\qquad\leq\lambda\limsup_{n\to\infty}
                e^w S_{\delta_n^B}(e^wb_{1,n}+e^{-w}b_{2,n})(b_n')+C_y\tau .
        \end{aligned}
    \]

    Since \(0\leq b_n'\leq\1_B\leq b\) and \(S_{\delta_n^B}\) is positive,
    \[
        \begin{aligned}
            0&\leq e^w S_{\delta_n^B}(e^wb_{1,n}+e^{-w}b_{2,n})(b_n')\\
            &\leq e^w S_{\delta_n^B}(e^wb_{1,n}+e^{-w}b_{2,n})(b)
            \longrightarrow\tfrac12L_B(1+e^{2w})\leq L_B,
        \end{aligned}
    \]
    where the convergence uses \(b=b_{1,n}+b_{2,n}\) and
    \eqref{eq:derivative-component-limits}.
    Therefore
    \[
        \limsup_{n\to\infty}\Bigl(
            e^y S_{\delta_n^B}(e^yb_{1,n}+e^{-y}b_{2,n})(b_n')
            -e^z S_{\delta_n^B}(e^zb_{1,n}+e^{-z}b_{2,n})(b_n')
        \Bigr)\leq\lambda L_B+C_y\tau .
    \]
    Letting first \(\tau\downarrow0\) and then \(w\to-\infty\), so that
    \(\lambda=(z-y)/(z-w)\to0\), we obtain
    \eqref{eq:weighted-S-evaluation-limit}.

    The case \(y>z\) follows by exchanging \(b_{1,n}\) and \(b_{2,n}\) and applying the case already proved to \(-y<-z\).
    For \(y=z\), take \(\sigma_n^B=0\).
    Exchanging \(\mathcal A\) and \(\mathcal B\) gives the same conclusion for \(\mathcal A\).
\end{proof}

\begin{lem}\label{prop:S-decomposition}
    Assume \eqref{assumption} and take
    \(b,L_B,b_{1,n},b_{2,n},\delta_n^B\) as in Lemma~\ref{lem:constant-limit-curves}.
    There are sequences of positive functionals \(\rho_n^B,\sigma_n^B\in B^*_+\) such that,
    for each fixed \(z\in\R\),
    \begin{equation}\label{eq:S-decomposition-limit}
        \norm{S_{\delta_n^B}(e^zb_{1,n}+e^{-z}b_{2,n})
        -e^z\rho_n^B-e^{-z}\sigma_n^B}\longrightarrow0 .
    \end{equation}
    Moreover,
    \begin{equation}\label{eq:S-decomposition-values}
        \begin{pmatrix}
            \rho_n^B(b_{1,n})&\rho_n^B(b_{2,n})&\delta_n^B(b_{1,n})\\
            \sigma_n^B(b_{1,n})&\sigma_n^B(b_{2,n})&\delta_n^B(b_{2,n})
        \end{pmatrix}
        \longrightarrow
        \begin{pmatrix}
            0&L_B/2&0\\
            L_B/2&0&0
        \end{pmatrix},
    \end{equation}
    and \(\norm{\rho_n^B}+\norm{\sigma_n^B}+\norm{\delta_n^B}\) is bounded in \(n\).
    The same holds for \(\mathcal A\).
\end{lem}

\begin{proof}
    For each \(z\neq0\), the two functionals \(S_{\delta_n^B}(b)\) and \(S_{\delta_n^B}(e^zb_{1,n}+e^{-z}b_{2,n})\) determine unique coefficients \(\rho_n^B(z),\sigma_n^B(z)\) as in \eqref{eq:S-coefficients} below.
    Lemma~\ref{lem:weighted-S-comparison} shows that they are almost positive, and Lemma~\ref{cor:norm-bound}, applied with a small RK infimum, shows that they are almost independent of \(z\).

    For \(z\neq0\), set
    \begin{equation}\label{eq:S-coefficients}
        \begin{aligned}
            \rho_n^B(z)
            &\coloneqq
            \frac{S_{\delta_n^B}(e^zb_{1,n}+e^{-z}b_{2,n})
            -e^{-z}S_{\delta_n^B}(b)}{e^z-e^{-z}},\\
            \sigma_n^B(z)
            &\coloneqq\frac{e^zS_{\delta_n^B}(b)
            -S_{\delta_n^B}(e^zb_{1,n}+e^{-z}b_{2,n})}{e^z-e^{-z}}.
        \end{aligned}
    \end{equation}
    By definition,
    \begin{equation}\label{eq:S-coefficients-identity}
        \rho_n^B(z)+\sigma_n^B(z)=S_{\delta_n^B}(b),
        \qquad
        e^z\rho_n^B(z)+e^{-z}\sigma_n^B(z)
        =S_{\delta_n^B}(e^zb_{1,n}+e^{-z}b_{2,n}).
    \end{equation}

    For fixed \(z\neq0\), apply Lemma~\ref{lem:weighted-S-comparison} to the pairs
    \((0,z)\) and \((z,0)\),
    and denote the resulting positive functionals by \(\xi_{1,n}^B(z),\xi_{2,n}^B(z)\in B^*_+\):
    \[
        \begin{aligned}
            S_{\delta_n^B}(b)
            &\leq e^{|z|}S_{\delta_n^B}(e^zb_{1,n}+e^{-z}b_{2,n})+\xi_{1,n}^B(z),\\
            S_{\delta_n^B}(e^zb_{1,n}+e^{-z}b_{2,n})
            &\leq e^{|z|}S_{\delta_n^B}(b)+\xi_{2,n}^B(z),
        \end{aligned}
    \]
    with \(\norm{\xi_{1,n}^B(z)},\,\norm{\xi_{2,n}^B(z)}\to0\).
    For \(z>0\), substituting these into \eqref{eq:S-coefficients} gives
    \[
        \rho_n^B(z)\geq-\frac{e^{-z}\xi_{1,n}^B(z)}{e^z-e^{-z}},
        \qquad
        \sigma_n^B(z)\geq-\frac{\xi_{2,n}^B(z)}{e^z-e^{-z}}.
    \]
    For \(z<0\), taking the sign of the denominator into account,
    \[
        \rho_n^B(z)\geq-\frac{\xi_{2,n}^B(z)}{e^{-z}-e^z},
        \qquad
        \sigma_n^B(z)\geq-\frac{e^z\xi_{1,n}^B(z)}{e^{-z}-e^z}.
    \]
    Hence, setting
    \[
        \xi_n^B(z)\coloneqq
        \frac{e^{-|z|}\xi_{1,n}^B(z)+\xi_{2,n}^B(z)}{|e^z-e^{-z}|},
    \]
    we have
    \begin{equation}\label{eq:S-coefficients-positive}
        \xi_n^B(z)\in B^*_+,
        \qquad\norm{\xi_n^B(z)}\to0,
        \qquad
        \rho_n^B(z)+\xi_n^B(z),\ \sigma_n^B(z)+\xi_n^B(z)\in B^*_+ .
    \end{equation}

    Next, substituting \eqref{eq:derivative-component-limits} of Lemma~\ref{lem:constant-limit-curves} into \eqref{eq:S-coefficients},
    \[
        \begin{aligned}
            \rho_n^B(z)(b_{1,n})
            &\longrightarrow
            \frac{(L_B/2)e^{-z}-e^{-z}(L_B/2)}{e^z-e^{-z}}=0,\\
            \rho_n^B(z)(b_{2,n})
            &\longrightarrow
            \frac{(L_B/2)e^z-e^{-z}(L_B/2)}{e^z-e^{-z}}=L_B/2 .
        \end{aligned}
    \]
    Since \(S_{\delta_n^B}(b)(b_{i,n})\to L_B/2\) and
    \(\sigma_n^B(z)=S_{\delta_n^B}(b)-\rho_n^B(z)\),
    \[
        \sigma_n^B(z)(b_{1,n})\to L_B/2,
        \qquad
        \sigma_n^B(z)(b_{2,n})\to0 .
    \]

    For fixed \(z,w\neq0\), set
    \[
        \begin{aligned}
            \rho_{n,z,w}^B
            &\coloneqq\rho_n^B(z)+\rho_n^B(w)+2\xi_n^B(z)+2\xi_n^B(w),\\
            \sigma_{n,z,w}^B
            &\coloneqq\sigma_n^B(z)+\sigma_n^B(w)+2\xi_n^B(z)+2\xi_n^B(w).
        \end{aligned}
    \]
    By \eqref{eq:S-coefficients-positive} and
    \[
        \rho_n^B(z)-\rho_n^B(w)=\sigma_n^B(w)-\sigma_n^B(z),
    \]
    we have
    \[
        \rho_{n,z,w}^B,\sigma_{n,z,w}^B
        \geq\pm\qty(\rho_n^B(z)-\rho_n^B(w)).
    \]

    Since \(0\leq b_{i,n}\leq b\) gives \(\norm{b_{i,n}}\leq\norm{b}\),
    we have \(\xi_n^B(z)(b_{i,n}),\xi_n^B(w)(b_{i,n})\to0\).
    Together with the limits of the coefficients obtained above,
    \[
        \rho_{n,z,w}^B(b_{1,n})\to0,
        \qquad
        \sigma_{n,z,w}^B(b_{2,n})\to0 .
    \]
    Since \(b_{1,n}+b_{2,n}=b\), the definition of the RK infimum gives
    \[
        0\leq\RKinf{\rho_{n,z,w}^B}{\sigma_{n,z,w}^B}(b)
        \leq\rho_{n,z,w}^B(b_{1,n})+\sigma_{n,z,w}^B(b_{2,n})\longrightarrow0 .
    \]
    On the other hand, by \eqref{eq:S-coefficients-identity},
    \[
            (\rho_{n,z,w}^B+\sigma_{n,z,w}^B)(b)
            =2S_{\delta_n^B}(b)(b)+4\bigl(\xi_n^B(z)+\xi_n^B(w)\bigr)(b)
            \longrightarrow2L_B .
    \]
    Hence, applying Lemma~\ref{cor:norm-bound} with
    \(p=1\), \(\rho^B=\rho_{n,z,w}^B\), \(\sigma^B=\sigma_{n,z,w}^B\) and \(\delta^B=\rho_n^B(z)-\rho_n^B(w)\),
    \[
        \norm{\rho_n^B(z)-\rho_n^B(w)}^2
        \leq K(\rho_{n,z,w}^B+\sigma_{n,z,w}^B)(b)
        \RKinf{\rho_{n,z,w}^B}{\sigma_{n,z,w}^B}(b)\longrightarrow0 .
    \]
    Therefore
    \begin{equation}\label{eq:S-coefficient-comparison}
        \norm{\rho_n^B(z)-\rho_n^B(w)}=\norm{\sigma_n^B(z)-\sigma_n^B(w)}
        \longrightarrow0 .
    \end{equation}

    Now define
    \[
        \rho_n^B\coloneqq\rho_n^B(1)+\xi_n^B(1),
        \qquad
        \sigma_n^B\coloneqq\sigma_n^B(1)+\xi_n^B(1),
    \]
    which are positive functionals by \eqref{eq:S-coefficients-positive}.
    For every fixed \(z\neq0\), \eqref{eq:S-coefficients-identity} gives
    \[
            S_{\delta_n^B}(e^zb_{1,n}+e^{-z}b_{2,n})-e^z\rho_n^B-e^{-z}\sigma_n^B
            =(e^z-e^{-z})\bigl(\rho_n^B(z)-\rho_n^B(1)\bigr)-(e^z+e^{-z})\xi_n^B(1).
    \]
    By \eqref{eq:S-coefficient-comparison} and \(\norm{\xi_n^B(1)}\to0\), the norm of the right-hand side tends to \(0\).
    For \(z=0\), the same conclusion follows from
    \[
        \rho_n^B+\sigma_n^B=S_{\delta_n^B}(b)+2\xi_n^B(1).
    \]
    This proves \eqref{eq:S-decomposition-limit}.

    Moreover, the limits of \(\rho_n^B(1),\sigma_n^B(1)\) obtained above and \(\xi_n^B(1)(b_{i,n})\to0\) give
    \[
        \rho_n^B(b_{1,n})\to0,
        \qquad\rho_n^B(b_{2,n})\to L_B/2,
        \qquad\sigma_n^B(b_{1,n})\to L_B/2,
        \qquad\sigma_n^B(b_{2,n})\to0 .
    \]
    For the remaining entries involving \(\delta_n^B\), the definition of \(S_{\delta_n^B}\) gives, for every \(z\in\R\),
    \[
        S_{\delta_n^B}(e^zb_{1,n}+e^{-z}b_{2,n})\geq\pm\delta_n^B .
    \]
    Evaluating at \(b_{1,n},b_{2,n}\geq0\) and using
    \eqref{eq:derivative-component-limits},
    \[
        \limsup_{n\to\infty}|\delta_n^B(b_{1,n})|\leq\tfrac12L_Be^{-z},
        \qquad
        \limsup_{n\to\infty}|\delta_n^B(b_{2,n})|\leq\tfrac12L_Be^z .
    \]
    Letting \(z\to+\infty\) in the first and \(z\to-\infty\) in the second gives
    \(\delta_n^B(b_{1,n}),\delta_n^B(b_{2,n})\to0\).
    This proves \eqref{eq:S-decomposition-values}.

    Finally, since \(\rho_n^B,\sigma_n^B\geq0\) and \(b\geq\1_B\),
    \[
        \norm{\rho_n^B}+\norm{\sigma_n^B}
        =(\rho_n^B+\sigma_n^B)(\1_B)
        \leq(\rho_n^B+\sigma_n^B)(b)
        =S_{\delta_n^B}(b)(b)+2\xi_n^B(1)(b)\longrightarrow L_B .
    \]
    Hence this sum of norms is bounded, and the boundedness of \(\norm{\delta_n^B}\) follows from
    Lemma~\ref{lem:constant-limit-curves}.
    Exchanging \(\mathcal A\) and \(\mathcal B\) gives the same conclusion for \(\mathcal A\).
\end{proof}

\begin{proof}[Proof of Lemma~\ref{lem:quadratic-bound}]
    It remains to prove (iii).
    Condition (iii) is equivalent to the positivity of the functional \(T_n^B(\theta)\) defined below for all \(\theta\).
    For each \(\theta\), it is, up to a positive factor, close to \(S_{\delta_n^B}\pm\delta_n^B\geq0\) at a point of the curve, hence positive up to a small error.
    A finite net of angles and a diagonal argument give a positive functional that bounds this error for all \(\theta\), and we add it to \(\rho_n^B\) and \(\sigma_n^B\).

    Take \(b,L_B,b_{1,n},b_{2,n},\delta_n^B\) as in Lemma~\ref{lem:constant-limit-curves} and
    \(\rho_n^B,\sigma_n^B\in B^*_+\) as in Lemma~\ref{prop:S-decomposition}.
    We construct a sequence of positive functionals \(\xi_n^B\in B^*_+\) with \(\norm{\xi_n^B}\to0\) such that,
    for all \(n\) and \(b'\in B_+\),
    \begin{equation}\label{eq:quadratic-bound-proof}
        \delta_n^B(b')^2
        \leq4(\rho_n^B+\xi_n^B)(b')(\sigma_n^B+\xi_n^B)(b').
    \end{equation}

    Applying Proposition~\ref{prop:base-norm} at \(\1_B\), choose
    \(\delta_{+,n}^B,\delta_{-,n}^B\in B^*_+\) with
    \[
        \delta_n^B=\delta_{+,n}^B-\delta_{-,n}^B,
        \qquad
        (\delta_{+,n}^B+\delta_{-,n}^B)(\1_B)=\norm{\delta_n^B}.
    \]
    Then
    \[
        \delta_{+,n}^B+\delta_{-,n}^B\geq\pm\delta_n^B,
        \qquad
        \norm{\delta_{+,n}^B+\delta_{-,n}^B}=\norm{\delta_n^B}.
    \]

    For \(0\leq\theta\leq2\pi\), set
    \[
        T_n^B(\theta)\coloneqq
        (1+\cos\theta)\rho_n^B+(1-\cos\theta)\sigma_n^B
        +\sin\theta\,\delta_n^B .
    \]
    We first show that for each fixed \(\theta\) there are positive functionals
    \(\xi_n^B(\theta)\in B^*_+\) with
    \begin{equation}\label{eq:fixed-angle-positive}
        T_n^B(\theta)+\xi_n^B(\theta)\in B^*_+,
        \qquad\norm{\xi_n^B(\theta)}\longrightarrow0 .
    \end{equation}

    If \(\sin\theta=0\), \(T_n^B(\theta)\) is
    \(2\rho_n^B\) or \(2\sigma_n^B\), and we take \(\xi_n^B(\theta)=0\).
    If \(\sin\theta\neq0\), take \(z\in\R\) with
    \[
        e^z=\frac{1+\cos\theta}{|\sin\theta|},
        \qquad
        e^{-z}=\frac{1-\cos\theta}{|\sin\theta|};
    \]
    such \(z\) exists because both right-hand sides are positive and their product is
    \((1-\cos^2\theta)/\sin^2\theta=1\).
    Then
    \[
        T_n^B(\theta)
        =|\sin\theta|\bigl(e^z\rho_n^B+e^{-z}\sigma_n^B\pm\delta_n^B\bigr),
    \]
    with \(+\) if \(\sin\theta>0\) and \(-\) if \(\sin\theta<0\).
    For \(b'\in[0,\1_B]\), \(\norm{b'}\leq 1\) and \(S_{\delta_n^B}(e^zb_{1,n}+e^{-z}b_{2,n})\geq\pm\delta_n^B\) give
    \[
        -T_n^B(\theta)(b')
        \leq|\sin\theta|\,
        \norm{e^z\rho_n^B+e^{-z}\sigma_n^B
        -S_{\delta_n^B}(e^zb_{1,n}+e^{-z}b_{2,n})},
    \]
    and the right-hand side tends to \(0\) by \eqref{eq:S-decomposition-limit}.
    By Lemma~\ref{lem:positive-correction}, there is a positive functional \(\xi_n^B(\theta)\) with
    \[
        \norm{\xi_n^B(\theta)}
        =\sup_{0\leq b'\leq\1_B}\bigl(-T_n^B(\theta)(b')\bigr)
    \]
    and \(T_n^B(\theta)+\xi_n^B(\theta)\in B^*_+\).
    This gives \eqref{eq:fixed-angle-positive}.

    Next, for \(\theta,\phi\in[0,2\pi]\) and \(b'\in B_+\),
    \[
        \begin{aligned}
            T_n^B(\theta)(b')-T_n^B(\phi)(b')
            &=(\cos\theta-\cos\phi)(\rho_n^B-\sigma_n^B)(b')
            +(\sin\theta-\sin\phi)\delta_n^B(b').
        \end{aligned}
    \]
    By \(\rho_n^B,\sigma_n^B\geq0\) and the choice of the positive decomposition,
    \[
        |(\rho_n^B-\sigma_n^B)(b')|\leq(\rho_n^B+\sigma_n^B)(b'),
        \qquad
        |\delta_n^B(b')|\leq(\delta_{+,n}^B+\delta_{-,n}^B)(b').
    \]
    Since \(|\cos\theta-\cos\phi|,|\sin\theta-\sin\phi|\leq|\theta-\phi|\),
    \begin{equation}\label{eq:angle-variation-bound}
        |T_n^B(\theta)(b')-T_n^B(\phi)(b')|
        \leq|\theta-\phi|
        (\rho_n^B+\sigma_n^B+\delta_{+,n}^B+\delta_{-,n}^B)(b').
    \end{equation}

    For each integer \(m\geq1\), take a finite set \(\Theta_m\subset[0,2\pi]\) such that
    every \(\theta\in[0,2\pi]\) has some \(\phi\in\Theta_m\) with
    \(|\theta-\phi|\leq1/m\).
    Set
    \[
        \xi_{n,m}^B\coloneqq\sum_{\phi\in\Theta_m}\xi_n^B(\phi);
    \]
    for fixed \(m\), \(\xi_{n,m}^B\geq0\) and \(\norm{\xi_{n,m}^B}\to0\).
    For any \(\theta\), take \(\phi\in\Theta_m\) with \(|\theta-\phi|\leq1/m\).
    By \eqref{eq:angle-variation-bound}, \eqref{eq:fixed-angle-positive} and
    \(\xi_{n,m}^B\geq\xi_n^B(\phi)\),
    \[
        \begin{aligned}
            T_n^B(\theta)
            &\geq T_n^B(\phi)
            -\frac{\rho_n^B+\sigma_n^B+\delta_{+,n}^B+\delta_{-,n}^B}{m}\\
            &\geq-\xi_n^B(\phi)
            -\frac{\rho_n^B+\sigma_n^B+\delta_{+,n}^B+\delta_{-,n}^B}{m}\\
            &\geq-\xi_{n,m}^B
            -\frac{\rho_n^B+\sigma_n^B+\delta_{+,n}^B+\delta_{-,n}^B}{m}.
        \end{aligned}
    \]
    Therefore, for all \(n,m,\theta\),
    \begin{equation}\label{eq:finite-angle-positive}
        T_n^B(\theta)+\xi_{n,m}^B
        +\frac{\rho_n^B+\sigma_n^B+\delta_{+,n}^B+\delta_{-,n}^B}{m}
        \in B^*_+ .
    \end{equation}

    Since \(\norm{\xi_{n,m}^B}\to0\) as \(n\to\infty\) for each fixed \(m\), a diagonal argument gives integers \(l(n)\geq1\) with \(l(n)\to\infty\) and \(\norm{\xi_{n,l(n)}^B}\leq1/l(n)\) for all sufficiently large \(n\).
    Define
    \[
        \xi_n^B\coloneqq\frac12\left(
            \xi_{n,l(n)}^B
            +\frac{\rho_n^B+\sigma_n^B+\delta_{+,n}^B+\delta_{-,n}^B}{l(n)}
        \right)\in B^*_+ .
    \]
    Then, for all sufficiently large \(n\),
    \[
        \norm{\xi_n^B}
        \leq\frac{1+\norm{\rho_n^B}+\norm{\sigma_n^B}+\norm{\delta_n^B}}{2l(n)}
        \longrightarrow0,
    \]
    where the boundedness of the numerator follows from Lemma~\ref{prop:S-decomposition}.
    Substituting \(m=l(n)\) into \eqref{eq:finite-angle-positive},
    for all \(n\) and \(\theta\in[0,2\pi]\),
    \[
        T_n^B(\theta)+2\xi_n^B\in B^*_+ .
    \]
    Hence, for \(b'\in B_+\),
    \[
        (T_n^B(\theta)+2\xi_n^B)(b')
        =(\rho_n^B+\sigma_n^B+2\xi_n^B)(b')+\cos\theta\,(\rho_n^B-\sigma_n^B)(b')+\sin\theta\,\delta_n^B(b')\geq0 .
    \]
    Minimizing over \(\theta\),
    \[
        (\rho_n^B+\sigma_n^B+2\xi_n^B)(b')
        \geq\sqrt{\bigl((\rho_n^B-\sigma_n^B)(b')\bigr)^2+\delta_n^B(b')^2}.
    \]
    Both sides are nonnegative; squaring and rearranging,
    \[
        \begin{aligned}
            \delta_n^B(b')^2
            &\leq\bigl((\rho_n^B+\sigma_n^B+2\xi_n^B)(b')\bigr)^2
            -\bigl((\rho_n^B-\sigma_n^B)(b')\bigr)^2\\
            &=4(\rho_n^B+\xi_n^B)(b')(\sigma_n^B+\xi_n^B)(b').
        \end{aligned}
    \]
    This proves \eqref{eq:quadratic-bound-proof}.

    Finally, \(0\leq b_{i,n}\leq b\) gives
    \[
        0\leq\xi_n^B(b_{i,n})\leq\norm{\xi_n^B}\norm{b}\longrightarrow0,
    \]
    so \eqref{eq:S-decomposition-values} also holds with \(\rho_n^B+\xi_n^B\) and \(\sigma_n^B+\xi_n^B\) in place of \(\rho_n^B\) and \(\sigma_n^B\).
    Renaming \(\rho_n^B+\xi_n^B\) and \(\sigma_n^B+\xi_n^B\) as \(\rho_n^B\) and \(\sigma_n^B\),
    (i) follows from Lemma~\ref{lem:constant-limit-curves},
    (ii) from \eqref{eq:S-decomposition-values} of Lemma~\ref{prop:S-decomposition},
    and (iii) from \eqref{eq:quadratic-bound-proof}.
    Exchanging \(\mathcal A\) and \(\mathcal B\) gives the same conclusion for \(\mathcal A\).
\end{proof}

We now prove Theorem~\ref{thm:rank-three}.
Before giving the details, we outline the argument.
From the sequences of Lemma~\ref{lem:quadratic-bound} we form the state \(\omega_n=\rho_n^A\otimes\rho_n^B+\sigma_n^A\otimes\sigma_n^B+\frac12\delta_n^A\otimes\delta_n^B\) of rank at most \(3\).
We apply \eqref{assumption} to \(\omega_n\) and the two decompositions \(b=b_{1,n}+b_{2,n}\) of Lemma~\ref{lem:quadratic-bound} and \(b=b'_{1,n}+b'_{2,n}\), where the latter is chosen so that \(\delta_n^B(b'_{1,n}-b'_{2,n})\) is close to its maximum \(\RK{\delta_n^B}(b)\).
With \(\gamma_n=\frac12\delta_n^B(b'_{1,n}-b'_{2,n})\), compatibility gives a decomposition \(\gamma_n\delta_n^A=\delta_{1,n}^A+\delta_{2,n}^A\) such that, along the exponential curve on the \(\mathcal A\) side, the RK moduli of \(\delta_{1,n}^A\) and \(\delta_{2,n}^A\) are bounded in the limit by constant multiples of \(e^{-z}\) and \(e^{z}\), respectively.
Since \(\gamma_nG_{\delta_n^A}\) converges to a positive constant, this contradicts the convexity of \(G_{\delta_{1,n}^A}\) at three suitably chosen points.

\begin{proof}[Proof of Theorem~\ref{thm:rank-three}]
    Suppose that the statement of Theorem~\ref{thm:rank-three} fails.
    Then \eqref{assumption} holds by Propositions~\ref{prop:rank-two-decomposition} and~\ref{lem:compatibility}.
    We derive a contradiction.

    Apply Lemma~\ref{lem:quadratic-bound} to \(\mathcal B\) and \(\mathcal A\), and denote
    the resulting sequences by \(\rho_n^A,\sigma_n^A,\delta_n^A\) and
    \(\rho_n^B,\sigma_n^B,\delta_n^B\).
    For the positive elements and the constant on the \(\mathcal A\) side we use the symbols
    \(a,a_{1,n},a_{2,n},L_A\).
    Thus
    \[
        a_{1,n}+a_{2,n}=a\geq\1_A,
        \qquad b_{1,n}+b_{2,n}=b\geq\1_B,
        \qquad L_A,L_B>0,
    \]
    the limits of the entries in Lemma~\ref{lem:quadratic-bound}~(ii) hold, and,
    for all \(a'\in A_+\) and \(b'\in B_+\),
    \[
        \delta_n^A(a')^2\leq4\rho_n^A(a')\sigma_n^A(a'),
        \qquad
        \delta_n^B(b')^2\leq4\rho_n^B(b')\sigma_n^B(b').
    \]

    Define \(\omega_n\in(A\otimes_{\mathrm{alg}}B)^{\mathrm{alg}*}\) by
    \begin{equation}\label{eq:rank-three-form}
        \omega_n\coloneqq
        \rho_n^A\otimes\rho_n^B+\sigma_n^A\otimes\sigma_n^B
        +\tfrac12\delta_n^A\otimes\delta_n^B .
    \end{equation}
    For \(a'\in A_+\) and \(b'\in B_+\),
    \[
        \begin{aligned}
            \left|\tfrac12\delta_n^A(a')\delta_n^B(b')\right|
            &\leq2\sqrt{\rho_n^A(a')\sigma_n^A(a')\rho_n^B(b')\sigma_n^B(b')}\\
            &\leq\rho_n^A(a')\rho_n^B(b')+\sigma_n^A(a')\sigma_n^B(b'),
        \end{aligned}
    \]
    so \(\omega_n(a'\otimes b')\geq0\).
    Hence \(\omega_n\in\Cmax^*\), and since the image of
    \[
        \hat\omega_n(b')
        =\rho_n^B(b')\rho_n^A+\sigma_n^B(b')\sigma_n^A
        +\tfrac12\delta_n^B(b')\delta_n^A
    \]
    is contained in \(\vspan\{\rho_n^A,\sigma_n^A,\delta_n^A\}\),
    \(\rank\omega_n\leq3\).

    By the definition of \(\RK{\delta_n^B}(b)\), choose \(b_n'\in[-b,b]\) with
    \[
        \RK{\delta_n^B}(b)-\frac1{n+1}\leq\delta_n^B(b_n')\leq \RK{\delta_n^B}(b),
    \]
    and set
    \[
        b_{1,n}'\coloneqq\frac{b+b_n'}2,
        \qquad b_{2,n}'\coloneqq\frac{b-b_n'}2,
        \qquad
        \gamma_n\coloneqq\tfrac12\delta_n^B(b_{1,n}'-b_{2,n}')=\tfrac12\delta_n^B(b_{n}').
    \]
    Then \(b_{1,n}',b_{2,n}'\geq0\), \(b_{1,n}'+b_{2,n}'=b\), and
    \(\RK{\delta_n^B}(b)\to L_B\) gives
    \begin{equation}\label{eq:gamma-limit}
        \gamma_n\longrightarrow L_B/2>0 .
    \end{equation}

    Since \(\rank\omega_n\leq3\), we apply \eqref{assumption} to \(\omega_n\) and the decompositions
    \((b_{1,n},b_{2,n})\) and \((b_{1,n}',b_{2,n}')\).
    By the definition of compatibility, there are \(\omega_{ij,n}^A\in A^*_+\)
    \((i,j\in\{1,2\})\) with
    \begin{equation}\label{eq:refinement-marginals}
        \begin{aligned}
            \omega_{11,n}^A+\omega_{12,n}^A&=\hat\omega_n(b_{1,n}),&
            \omega_{21,n}^A+\omega_{22,n}^A&=\hat\omega_n(b_{2,n}),\\
            \omega_{11,n}^A+\omega_{21,n}^A&=\hat\omega_n(b_{1,n}'),&
            \omega_{12,n}^A+\omega_{22,n}^A&=\hat\omega_n(b_{2,n}').
        \end{aligned}
    \end{equation}
    Define
    \[
        \begin{aligned}
            \delta_{1,n}^A
            &\coloneqq\omega_{21,n}^A-\omega_{22,n}^A
            -\rho_n^B(b_{1,n}'-b_{2,n}')\rho_n^A,\\
            \delta_{2,n}^A
            &\coloneqq\omega_{11,n}^A-\omega_{12,n}^A
            -\sigma_n^B(b_{1,n}'-b_{2,n}')\sigma_n^A .
        \end{aligned}
    \]
    Using the difference of the column sums,
    \begin{equation}\label{eq:split-delta}
        \begin{aligned}
            \delta_{1,n}^A+\delta_{2,n}^A
            &=\hat\omega_n(b_{1,n}')-\hat\omega_n(b_{2,n}')
            -\rho_n^B(b_{1,n}'-b_{2,n}')\rho_n^A
            -\sigma_n^B(b_{1,n}'-b_{2,n}')\sigma_n^A\\
            &=\tfrac12\delta_n^B(b_{1,n}'-b_{2,n}')\delta_n^A
            =\gamma_n\delta_n^A .
        \end{aligned}
    \end{equation}

    Next, since \(b_{1,n}'-b_{2,n}'\in[-b,b]\),
    \[
        |\rho_n^B(b_{1,n}'-b_{2,n}')|\leq\rho_n^B(b),
        \qquad
        |\sigma_n^B(b_{1,n}'-b_{2,n}')|\leq\sigma_n^B(b).
    \]
    Moreover, the row sums in \eqref{eq:refinement-marginals} give \(\hat\omega_n(b_{2,n})\geq\pm(\omega_{21,n}^A-\omega_{22,n}^A)\) and \(\hat\omega_n(b_{1,n})\geq\pm(\omega_{11,n}^A-\omega_{12,n}^A)\), so by the definition of \(\delta^A_{i,n}\),
    \[
        \hat\omega_n(b_{2,n})+\rho_n^B(b)\rho_n^A\geq\pm\delta_{1,n}^A,
        \qquad
        \hat\omega_n(b_{1,n})+\sigma_n^B(b)\sigma_n^A\geq\pm\delta_{2,n}^A .
    \]
    Using these upper bounds by positive functionals in the definition of the RK modulus, we get, for each \(z\in\R\),
    \begin{equation}\label{eq:split-G-bounds}
        \begin{aligned}
            G_{\delta_{1,n}^A,a_{1,n},a_{2,n}}(z)
            &\leq\omega_n\bigl((e^za_{1,n}+e^{-z}a_{2,n})\otimes b_{2,n}\bigr)
            +\rho_n^B(b)\rho_n^A(e^za_{1,n}+e^{-z}a_{2,n}),\\
            G_{\delta_{2,n}^A,a_{1,n},a_{2,n}}(z)
            &\leq\omega_n\bigl((e^za_{1,n}+e^{-z}a_{2,n})\otimes b_{1,n}\bigr)
            +\sigma_n^B(b)\sigma_n^A(e^za_{1,n}+e^{-z}a_{2,n}).
        \end{aligned}
    \end{equation}

    By the limits of the entries in Lemma~\ref{lem:quadratic-bound}~(ii), for each fixed \(z\),
    \[
        \begin{aligned}
            \rho_n^A(e^za_{1,n}+e^{-z}a_{2,n})&\longrightarrow\tfrac12L_Ae^{-z},
            \qquad \sigma_n^A(e^za_{1,n}+e^{-z}a_{2,n})\longrightarrow\tfrac12L_Ae^z,\\
            \delta_n^A(e^za_{1,n}+e^{-z}a_{2,n})&\longrightarrow0,
            \qquad \rho_n^B(b_{1,n}),\sigma_n^B(b_{2,n})\longrightarrow 0,\\
            \rho_n^B(b_{2,n}),\sigma_n^B(b_{1,n})&\longrightarrow L_B/2 .
        \end{aligned}
    \]
    Substituting into \eqref{eq:rank-three-form},
    \[
        \begin{aligned}
            \omega_n\bigl((e^za_{1,n}+e^{-z}a_{2,n})\otimes b_{2,n}\bigr)
            &\longrightarrow\frac{L_AL_B}{4}e^{-z},\\
            \omega_n\bigl((e^za_{1,n}+e^{-z}a_{2,n})\otimes b_{1,n}\bigr)
            &\longrightarrow\frac{L_AL_B}{4}e^z .
        \end{aligned}
    \]
    The additional terms in \eqref{eq:split-G-bounds} tend to
    \(L_AL_Be^{-z}/4\) and \(L_AL_Be^z/4\), respectively.
    Hence, together with \eqref{eq:gamma-limit} and
    \(G_{\delta_n^A,a_{1,n},a_{2,n}}(z)\to L_A\),
    \begin{equation}\label{eq:split-G-limits}
        \begin{aligned}
            \gamma_nG_{\delta_n^A,a_{1,n},a_{2,n}}(z)
            &\longrightarrow L_AL_B/2,\\
            \limsup_{n\to\infty}G_{\delta_{1,n}^A,a_{1,n},a_{2,n}}(z)
            &\leq\tfrac12L_AL_Be^{-z},\\
            \limsup_{n\to\infty}G_{\delta_{2,n}^A,a_{1,n},a_{2,n}}(z)
            &\leq\tfrac12L_AL_Be^z .
        \end{aligned}
    \end{equation}

    In what follows, \(n\) is so large that \(\gamma_n>0\).
    By \eqref{eq:split-delta} and the subadditivity, symmetry and homogeneity of \(\ell\mapsto\RK{\ell}\) noted after Definition~\ref{def:RK},
    \[
        \begin{aligned}
            \gamma_nG_{\delta_n^A,a_{1,n},a_{2,n}}(z)
            &\leq G_{\delta_{1,n}^A,a_{1,n},a_{2,n}}(z)
            +G_{\delta_{2,n}^A,a_{1,n},a_{2,n}}(z),\\
            G_{\delta_{1,n}^A,a_{1,n},a_{2,n}}(z)
            &\leq\gamma_nG_{\delta_n^A,a_{1,n},a_{2,n}}(z)
            +G_{\delta_{2,n}^A,a_{1,n},a_{2,n}}(z).
        \end{aligned}
    \]

    Since \(a_{1,n}+a_{2,n}=a\geq\1_A\), Proposition~\ref{prop:exponential-convexity} shows that
    \(G_{\delta_{1,n}^A,a_{1,n},a_{2,n}}\) is convex.
    Since
    \[
        -\log8=\tfrac23(-2\log8)+\tfrac13\log8,
    \]
    using the two inequalities above and convexity in turn,
    \[
        \begin{aligned}
            \gamma_nG_{\delta_n^A,a_{1,n},a_{2,n}}(-\log8)
            &\leq G_{\delta_{1,n}^A,a_{1,n},a_{2,n}}(-\log8)
            +G_{\delta_{2,n}^A,a_{1,n},a_{2,n}}(-\log8)\\
            &\leq\tfrac23G_{\delta_{1,n}^A,a_{1,n},a_{2,n}}(-2\log8)
            +\tfrac13G_{\delta_{1,n}^A,a_{1,n},a_{2,n}}(\log8)\\
            &\qquad+G_{\delta_{2,n}^A,a_{1,n},a_{2,n}}(-\log8)\\
            &\leq\tfrac23\Bigl(
                \gamma_nG_{\delta_n^A,a_{1,n},a_{2,n}}(-2\log8)
                +G_{\delta_{2,n}^A,a_{1,n},a_{2,n}}(-2\log8)
            \Bigr)\\
            &\qquad+\tfrac13G_{\delta_{1,n}^A,a_{1,n},a_{2,n}}(\log8)
            +G_{\delta_{2,n}^A,a_{1,n},a_{2,n}}(-\log8).
        \end{aligned}
    \]
    Taking the limit of the left-hand side and the limit superior of the right-hand side and using \eqref{eq:split-G-limits},
    \[
        \frac{L_AL_B}{2}
        \leq\frac{L_AL_B}{2}\left(
            \frac23+\frac23\cdot\frac1{64}+\frac13\cdot\frac18+\frac18
        \right)
        =\frac{L_AL_B}{2}\cdot\frac{27}{32}.
    \]
    Dividing by \(L_AL_B/2>0\) gives \(1\leq27/32\), a contradiction.
    Therefore Theorem~\ref{thm:rank-three} holds.
\end{proof}

\begin{proof}[Proof of Theorem~\ref{thm:Barker}]
    If \(S(\mathcal A)\) or \(S(\mathcal B)\) is a Choquet simplex, then \(\mathcal A,\mathcal B\) are not entangleable by~\cite{Namioka1969}.
    Conversely, suppose neither is a Choquet simplex, and take \(c,\omega\) as in Theorem~\ref{thm:rank-three}.
    Since \(\omega\in\Cmax^*\), \(c\notin\Cmax\), so \(c\) is an entangled effect.
    If \(\omega(\1_A\otimes\1_B)=0\), then for \(a\in A_+\) and \(b\in B_+\),
    \(0\leq\omega(a\otimes b)\leq\norm{a}\norm{b}\omega(\1_A\otimes\1_B)=0\), and
    \(A=A_+-A_+\), \(B=B_+-B_+\) give \(\omega=0\), contradicting \(\omega(c)<0\).
    Hence \(\omega(\1_A\otimes\1_B)>0\), and \(\omega/\omega(\1_A\otimes\1_B)\in\Smax\setminus\Smin\) is an entangled state.
\end{proof}

\section{OMIN and OMAX}\label{sec:omin-omax}
In this section we apply Theorem~\ref{thm:Barker} to the OMIN--OMAX problem for operator systems.

We first recall the background.
By the Choi--Effros theorem~\cite{Choi1977}, an operator system is the complexification of an AOU space \(A\) together with a sequence of cones of Hermitian matrices over it, one for each matrix size \(n\), that satisfies certain compatibility axioms and whose first cone is \(A_+\); such a sequence is called an operator system structure on \(A\).
Paulsen, Todorov and Tomforde showed that among these structures there are a minimal one \(\mathrm{OMIN}(A)\) and a maximal one \(\mathrm{OMAX}(A)\)~\cite{Paulsen2011}, in the sense that the cones \(C_n\) of every operator system structure on \(A\) satisfy \(C_n^{\mathrm{max}}\subseteq C_n\subseteq C_n^{\mathrm{min}}\); thus the names refer to the order opposite to inclusion of cones, as for the minimal and maximal tensor products.
In \(\mathrm{OMIN}(A)\), a matrix is positive if it becomes positive semidefinite when every state of \(A\) is applied entrywise; as a consequence, every positive map from an operator system into \(\mathrm{OMIN}(A)\) is completely positive.
In \(\mathrm{OMAX}(A)\), the positive cone is generated by tensor products of positive semidefinite matrices and elements of \(A_+\) (after Archimedeanization); as a consequence, every unital positive map from \(\mathrm{OMAX}(A)\) into an operator system is completely positive.
Thus \(\mathrm{OMIN}(A)=\mathrm{OMAX}(A)\) means exactly that \(A\) admits only one operator system structure.

For an AOU space \(\mathcal A=(A,A_+,\1)\), let \(A_\C\coloneqq A\oplus iA\) be its complexification with involution \((a+ia')^*\coloneqq a-ia'\) (\(a,a'\in A\)).
Then \(A\) is the set of self-adjoint elements of \(A_\C\).
Let \(M_n(A_\C)\) be the set of \(n\times n\) matrices with entries in \(A_\C\), and for \(X=(x_{ij})\in M_n(A_\C)\) set \(X^*\coloneqq(x_{ji}^*)\).
We write \(M_n(A_\C)_h\) for the set of \(X\) with \(X^*=X\).
For a complex \(n\times n\) matrix \(P=(p_{ij})\) and \(a\in A_\C\) we write \(P\otimes a\coloneqq(p_{ij}a)\in M_n(A_\C)\);
in particular, \(\1_n\otimes\1\) is the matrix whose diagonal entries are all \(\1\).

Recall that \(M_n(\C)_h\) is the space of complex Hermitian \(n\times n\) matrices and \(M_n(\C)_+\) the cone of positive semidefinite matrices (Example~\ref{ex:systems}).
\((M_n(\C)_h,M_n(\C)_+,\1_n)\) is an AOU space representing the \(n\)-level quantum system, whose states are \(H\mapsto\operatorname{tr}(\rho H)\) with density matrices \(\rho\) (\(\rho\in M_n(\C)_+\), \(\operatorname{tr}\rho=1\)).
We abbreviate this AOU space as \(M_n(\C)_h\) and consider the minimal and maximal tensor products of \(M_n(\C)_h\) and \(\mathcal A\) (Definition~\ref{def:composite}).

\begin{dfn}[OMIN and OMAX~\cite{Paulsen2011}]\label{def:omin-omax}
    For an AOU space \(\mathcal A=(A,A_+,\1)\) and \(n\in\N\), set
    \begin{align}
        C_n^{\mathrm{min}}(\mathcal A)
        &\coloneqq\qty{(x_{ij})\in M_n(A_\C)\;\middle|\;\sum_{i,j=1}^n\bar\lambda_i\lambda_jx_{ij}\in A_+\quad(\forall\lambda\in\C^n)},\\
        C_n^{\mathrm{max},0}(\mathcal A)
        &\coloneqq\qty{\sum_{k=1}^mP_k\otimes a_k\;\middle|\;P_k\in M_n(\C)_+,\;a_k\in A_+,\;m\in\N},\\
        C_n^{\mathrm{max}}(\mathcal A)
        &\coloneqq\qty{X\in M_n(A_\C)\;\middle|\;\forall\varepsilon>0,\;X+\varepsilon \1_n\otimes\1\in C_n^{\mathrm{max},0}(\mathcal A)}.
    \end{align}
    For \(n=1\), \(C_1^{\mathrm{min}}(\mathcal A)=C_1^{\mathrm{max}}(\mathcal A)=A_+\).
    Then \(\mathrm{OMIN}(\mathcal A)\coloneqq(A_\C,\{C_n^{\mathrm{min}}(\mathcal A)\}_{n},\1)\) and
    \(\mathrm{OMAX}(\mathcal A)\coloneqq(A_\C,\{C_n^{\mathrm{max}}(\mathcal A)\}_{n},\1)\)
    are operator systems, and they are, respectively, the minimal and the maximal operator system structures on \(A_\C\) whose first-level cone is \(A_+\)~\cite{Paulsen2011}.
    We write \(\mathrm{OMIN}(\mathcal A)=\mathrm{OMAX}(\mathcal A)\) if \(C_n^{\mathrm{min}}(\mathcal A)=C_n^{\mathrm{max}}(\mathcal A)\) for all \(n\).
\end{dfn}

The key point for applying Theorem~\ref{thm:Barker} is that the space of Hermitian \(n\times n\) matrices with entries in \(A_\C\) can be identified with the real tensor product \(M_n(\C)_h\otimes_{\mathrm{alg}}A\), and that under this identification the OMIN and OMAX cones coincide with the positive cones of the minimal and maximal tensor products.
Precisely, under the natural real linear isomorphism
\[
    \Psi_n:M_n(\C)_h\otimes_{\mathrm{alg}}A\xrightarrow{\ \cong\ }M_n(A_\C)_h,
    \qquad
    H\otimes a\mapsto(h_{ij}a),
\]
we have
\begin{equation}\label{eq:omin-omax-tensor}
    \Psi_n\bigl(M_n(\C)_+\otimes_{\mathrm{min}}A_+\bigr)=C_n^{\mathrm{min}}(\mathcal A),
    \qquad
    \Psi_n\bigl(M_n(\C)_+\otimes_{\mathrm{max}}A_+\bigr)=C_n^{\mathrm{max}}(\mathcal A).
\end{equation}

The following is Corollary~\ref{cor:main-omin-omax} of the Introduction, with an additional statement on witnesses of rank \(3\).
\begin{cor}\label{cor:omin-omax}
    For an AOU space \(\mathcal A=(A,A_+,\1)\), the following are equivalent.
    \begin{enumerate}
        \item[(i)] \(S(\mathcal A)\) is a Choquet simplex.
        \item[(ii)] \(\mathrm{OMIN}(\mathcal A)=\mathrm{OMAX}(\mathcal A)\).
        \item[(iii)] \(C_n^{\mathrm{min}}(\mathcal A)=C_n^{\mathrm{max}}(\mathcal A)\) for some \(n\geq2\).
    \end{enumerate}
    Moreover, if these fail, then for each \(n\geq2\) there is \(X\in C_n^{\mathrm{min}}(\mathcal A)\setminus C_n^{\mathrm{max}}(\mathcal A)\) that can be written with three terms as \(X=\sum_{k=1}^3H_k\otimes a_k\) (\(H_k\in M_n(\C)_h\), \(a_k\in A\)).
\end{cor}

\begin{proof}
    By \eqref{eq:omin-omax-tensor}, for each \(n\),
    \[
        C_n^{\mathrm{min}}(\mathcal A)=C_n^{\mathrm{max}}(\mathcal A)
        \iff M_n(\C)_+\otimes_{\mathrm{min}}A_+=M_n(\C)_+\otimes_{\mathrm{max}}A_+,
    \]
    and the right-hand side says exactly that \(M_n(\C)_h\) and \(\mathcal A\) are not entangleable (the negation of (i) in Definition~\ref{def:entangleable}).

    (i)\(\Rightarrow\)(ii):
    If \(S(\mathcal A)\) is a Choquet simplex, then by Theorem~\ref{thm:Barker}, \(M_n(\C)_h\) and \(\mathcal A\) are not entangleable for any \(n\).
    By the equivalence above, \(C_n^{\mathrm{min}}(\mathcal A)=C_n^{\mathrm{max}}(\mathcal A)\) for all \(n\).

    (ii)\(\Rightarrow\)(iii): Obvious.

    (iii)\(\Rightarrow\)(i):
    If \(C_n^{\mathrm{min}}(\mathcal A)=C_n^{\mathrm{max}}(\mathcal A)\) for some \(n\geq2\), then \(M_n(\C)_h\) and \(\mathcal A\) are not entangleable.
    Since \(M_n(\C)_h\) is non-classical for \(n\geq2\), Theorem~\ref{thm:Barker} shows that \(S(\mathcal A)\) is a Choquet simplex.

    For the last statement:
    if (i) fails, then \(\mathcal A\) and \(M_n(\C)_h\) (\(n\geq2\)) are both non-classical, so by Theorem~\ref{thm:rank-three} there is \(c\in M_n(\C)_+\otimes_{\mathrm{min}}A_+\setminus M_n(\C)_+\otimes_{\mathrm{max}}A_+\) with \(\rank c=3\).
    Since \(\rank c\) equals the tensor rank, \(c=\sum_{k=1}^3H_k\otimes a_k\), and by \eqref{eq:omin-omax-tensor}, \(X\coloneqq\Psi_n(c)\) is the desired element.
\end{proof}

In finite dimensions, (i)\(\iff\)(ii) was shown in~\cite{Passer2018}, and the equivalence with (iii) (the characterization of simplices by the second level alone) in~\cite{Aubrun2021}.
Corollary~\ref{cor:omin-omax} extends these to general AOU spaces, including the infinite-dimensional case, and thereby resolves the open problem mentioned in~\cite{Davidson2024}: a compact convex set \(K\) for which \(A(K)\) carries a unique operator system structure is a Choquet simplex.
In physical terms, every non-classical system, however large, is entangleable with a single qubit.

\section{Conclusion}\label{sec:conclusion}
We have shown that two GPT systems, described by arbitrary AOU spaces, admit entanglement if and only if both are non-classical, and that entanglement is then detected by an effect and a state of rank \(3\), the smallest possible rank.
As a special case in which one of the systems is a finite-dimensional quantum system, the minimal and maximal operator system structures OMIN and OMAX on an AOU space coincide if and only if its state space is a Choquet simplex.
The finite-dimensional geometry of cones used in~\cite{Aubrun2021} is not available in infinite dimensions, and our proof is based instead on the RK modulus and generalized steering.
The non-classicality of a system is reflected in the curvature of a suitable RK modulus.
If no state of rank \(3\) on two non-classical systems caused generalized steering, the curvature of the RK moduli of both systems would be bounded from above, and we could then construct a state of rank \(3\) that does cause generalized steering, a contradiction.

We mention some questions that our approach leaves open.
First, the generalized steering used in the proof involves post-selection by an effect \(b\), which need not be the unit.
It would be interesting to know whether every pair of non-classical systems also exhibits steering in the usual sense, without post-selection.
Second, since our proof is by contradiction, it remains to find an explicit construction of witnesses.
Third, it would be interesting to find a way to quantify the non-classicality of systems in terms of the amount of entanglement they admit, that is, the size of the gap between the minimal and maximal tensor products.

Beyond the results of this paper, we expect the RK modulus to be a useful tool for studying non-classical features of GPTs other than entanglement.

\backmatter

\bmhead{Acknowledgements}
S.U. was supported by the Forefront Physics and Mathematics Program to Drive Transformation, a World-leading Innovative Graduate Study Program, the University of Tokyo. 
K.O. was supported by the Advanced Basic Science Course, a World-leading Innovative Graduate Study Program, the University of Tokyo. 
J.W. was supported by the Materials Education program for the future leaders in Research, Industry, and Technology, a World-leading Innovative Graduate Study Program, the University of Tokyo. 

\section*{Declarations}
The authors have no competing interests to declare that are relevant to the content of this article.
Data sharing is not applicable to this article as no datasets were generated or analysed during the current study.
The authors used GPT-6.1 Sol and GPT-6.2 Astra (OpenAI) to assist in the development and verification of mathematical arguments and Claude Opus 5.5 and 5.6 (Anthropic) to improve the clarity and readability of the manuscript.
All results and proofs were independently verified by the authors, who take full responsibility for the content of this work.

\bibliography{Entangleability}

\end{document}